\documentclass[a4paper,12pt,reqno]{amsart}

\usepackage{amsthm}
\usepackage{amsmath}
\usepackage{amssymb}
\usepackage{latexsym}
\usepackage{enumerate}
\usepackage{cite}
\usepackage{color}

\newtheorem{theorem}{Theorem}[section]
\newtheorem{rem}[theorem]{Remark}

\newtheorem{prop}[theorem]{Proposition}
\newtheorem{lem}[theorem]{Lemma} 
\makeatletter
\@addtoreset{equation}{section}

\makeatother
\newcommand{\N}{\mathbb{N}}
\newcommand{\Z}{\mathbb{N}_0}
\newcommand{\R}{\mathbb{R}}
\newcommand{\C}{\mathbb{C}}    
\newcommand{\Sc}{\mathcal{S}}         
\newcommand{\Scp}{\mathcal{S}^\prime} 
\newcommand{\F}{\mathcal{F}}         
   
\newcommand{\tp}{t^\prime}
\newcommand{\Pa}{\partial}
\newcommand{\Pt}{\partial_t}
\newcommand{\Pj}{\partial_j}

\newcommand{\bra}[1]{ \left<  #1 \right>  }
\newcommand{\braa}[1]{\left(  #1 \right)  }
\newcommand{\brab}[1]{\left\{ #1 \right\} }
\newcommand{\brac}[1]{\left[  #1 \right]  }
\newcommand{\abs}[1]{ \left|  #1 \right|  }
\newcommand{\nr}[1]{  \left\| #1 \right\| }
\renewcommand{\Re}{\mathrm{Re}\,}

\newcommand{\D}{{\mathsf{D}}}

\newcommand{\Gs}{\Gamma}
\newcommand{\PP}{\mathcal{P}}
\newcommand{\fh}{\mathfrak h}
\newcommand{\one}{{\mathbf 1}}
\newcommand{\w}{\mathcal{W}}
\newcommand{\s}{{\mbox{\boldmath $S$}}}
\newcommand{\W}{{\mbox{\boldmath $W_-$}}}
\newcommand{\V}{{\mbox{\boldmath $V_+$}}}

\newcommand{\mh}{\mathcal{H}}
\newcommand{\oi}{\omega^{-1}}
\makeatletter 
\newcommand{\bbb}[1]{\bBigg@{#1}} 
\makeatother

\newcommand{\Miijj}[4]{
\begin{pmatrix}
   #1 & #2 \\
   #3 & #4
\end{pmatrix}}
\DeclareMathOperator*{\supp}{supp}
\DeclareMathOperator*{\esup}{ess\ sup}
\newcommand{\bib}{%

}

\begin{document}
\title[%
]{%
Small data scattering for the three-dimensional 
nonlinear Klein-Gordon equation with power $5/3 <p \le 9/5$}

\author[H. Sasaki]{%
Hironobu Sasaki$^*$\\
Department of Mathematics and Informatics, 
Chiba University, 263--8522, Japan.}

\thanks{$^*$Supported by 
JSPS KAKENHI Grant Number 22K03367.}

\thanks{$^*$email:
\texttt{sasaki@math.s.chiba-u.ac.jp}} 


\begin{abstract}
We study small data scattering 
for the three-dimensional nonlinear
Klein-Gordon equation
\[
u_{tt}-\Delta u+u=\lambda |u|^{p-1}u.
\]
Here, 
$u$ is real-valued 
and $\lambda$ is a non-zero real constant. 
The scattering operator is known to be well-defined 
on a neighborhood of the origin 
in a Banach space for $p>9/5$, 
while the nonlinearity is long range at $p=5/3$. 
We fill this gap 
by establishing small data scattering 
for $5/3<p\le 9/5$. 
More precisely, 
we construct the scattering operator
$\s$ as a mapping from a neighborhood of the origin in 
the weighted Sobolev space 
\[
\mathcal H^{5h/3,h}
:=H^{5h/3,h}(\mathbb{R}^3)\oplus H^{5h/3-1,h}(\mathbb{R}^3) 
\quad 
\left( h=\frac{2}{p-1}-\frac{3}{2} \right) 
\]
into the same space.
The profile $U(-t)\,{}^t(u(t),u_t(t))$, 
where $U(t)$ is the free Klein-Gordon group, 
converges in $\mathcal H^{5h/3,c}$ 
to the corresponding scattering state as $t\to\pm\infty$
for any $c\in [0, h]$ with $c<3(p-1)/2$.
On the other hand, 
if $c=3(p-1)/2\le h$ and the input data is non-zero, 
then convergence in $\mathcal H^{5h/3,c}$ fails. 
Consequently, 
for $5/3<p\le 9/5$ and non-zero input data,
the profile converges in the common space $\mathcal H^{5h/3,h}$
of the input and output data 
if and only if
$p>(3+\sqrt{57})/6$.
\end{abstract}

\maketitle

\section{Introduction}
We consider the scattering problem 
for the three-dimensional nonlinear
Klein-Gordon equation 
\begin{align}\label{NLKG}
\Pt^2 u-\Delta u + u= \lambda |u|^{p-1}u.
\end{align} 
Here, 
$u=u(t,x)$ is a real-valued unknown function on $\R \times \R^3$, 
$\Pt=\Pa/\Pa t$, 
$\Delta=\Pa_1^2+\Pa_2^2+\Pa_3^2$ is the Laplacian in $x$, 
$\Pj=\Pa/\Pa x_j$ ($j=1,2,3$), 
$\lambda$ is a non-zero real constant, 
and $p>1$ is the exponent of the nonlinearity.  
\\

There is a large literature on the scattering problem
for nonlinear Klein-Gordon equations
(see, e.g., \cite{%
Brenner1982,
Brenner1985,
ChengGuoMasaki2023,
GinibreVelo1985,
HayashiNaumkin2008a,
HayashiNaumkin2009a,
IbrahimMasmoudiNakanishi2011,
IbrahimMasmoudiNakanishi2016,
IkedaInuiOkamoto2020,
MasakiSegata2018a,
MasakiSegata2018b,
NakamuraOzawa2001,
NakamuraOzawa2002,
Sasaki2020,
Sasaki2024,
SimonTaflin1993,
Wang1999}
and references therein).
We briefly review known results on small data scattering
for the Klein-Gordon equation 
with the power nonlinearity $\lambda |u|^{p-1}u$
in dimensions $d=1,2,3$.

A free solution with suitable data decays like $t^{-d/2}$
in $L^\infty(\R^d)$ as $t\to\infty$
(see, e.g., \cite{MarshallStraussWainger1980}).
This decay rate suggests that small nonlinear solutions scatter
to free solutions for $p>p_c:=1+2/d$.
For $p\ge p_m:=1+4/d$,
the scattering operator is well-defined
on a neighborhood of the origin in a suitable Sobolev space
(see, e.g., \cite{Wang1999}).

We now consider the mass-subcritical exponents 
satisfying $p_c\le p<p_m$.
For $d=1,2$, 
the existence of the scattering operator
for $p_c<p<p_m$ was established in
\cite{HayashiNaumkin2009a}.
At $p=p_c$, 
modified scattering for the initial value problem 
in one space dimension was proved in \cite{HayashiNaumkin2008b}.
For the final state problem at this exponent, 
modified wave operators
were constructed in one and two space dimensions
in \cite{HayashiNaumkin2009b} and \cite{MasakiSegata2018a}, 
respectively.

Let $d=3$.
For $9/5<p<p_m$, 
Hayashi and Naumkin \cite{HayashiNaumkin2008a}
showed that the scattering operator is well-defined
on a neighborhood of the origin in a suitable weighted Sobolev space.
On the other hand, 
at $p=p_c=5/3$, 
Masaki and Segata \cite{MasakiSegata2018b} constructed 
a modified wave operator.
We fill this gap by constructing the scattering operator 
on a neighborhood of the origin in a weighted Sobolev space 
for $5/3<p\le 9/5$.

\subsection{Main results}
We introduce the notation needed 
to state our main results precisely. 
For $r\in[1,\infty]$, 
we denote by $L^r$ the Lebesgue space
on $\R^3$ with norm $\nr{\cdot}_r$.
Unless otherwise stated, 
functions are real-valued.
We use the same notation 
for complex-valued functions
when no confusion arises.
Set 
$\bra{y}=\sqrt{1+|y|^2}$ ($y\in \R$ or $\R^3$) 
and 
$\omega=\sqrt{1-\Delta}$.
For $s,\sigma \in \R$, 
we define the weighted Sobolev space 
$H^{s,\sigma}=\omega^{-s}\bra{\cdot}^{-\sigma}L^2$ 
equipped with the norm 
$\nr{f}_{H^{s,\sigma}}=\nr{\bra{x}^\sigma \omega^s f}_2$. 
We also define 
$\mh^{s,\sigma}=H^{s,\sigma}\oplus H^{s-1,\sigma}$ 
and 
\begin{align*}
\nr{\Phi}_{\mh^{s,\sigma}}
=
\nr{f}_{H^{s,\sigma}} + \nr{g}_{H^{s-1,\sigma}},
\quad
\Phi=\binom{f}{g} \in \mh^{s,\sigma}.
\end{align*} 
We write $H^s=H^{s,0}$ and $\mh^s=\mh^{s,0}$. 
We denote the Schwartz space 
(resp. the set of all tempered distributions) on $\R^3$   
by $\Sc$ (resp. $\Scp$). 
Put 
\begin{align*}
U(t)=
\Miijj{\cos(t\omega)}{\oi\sin(t\omega)
}{-\omega\sin(t\omega)}{\cos(t\omega)},
\quad
t\in \R.
\end{align*} 
For any $s\in\R$, $(U(t))_{t\in\R}$ is
a strongly continuous group on $\mh^s$.
For $\Phi={}^t(f,g)\in \Scp \oplus \Scp$, 
we define 
\begin{align*}
w[\Phi](t)=\cos(t\omega)f+\oi\sin(t\omega)g,
\quad
t\in \R, 
\end{align*} 
which solves the free Klein-Gordon equation
$\Pt^2u-\Delta u+u=0$
with initial conditions $u(0)=f$ and $\Pt u(0)=g$
in the sense of distributions.
The operator $\D$ is given by $\D={}^t(1,\Pt)$.
Then we have 
\begin{align*}
U(t)\Phi=
\D w[\Phi](t)
=
\binom{
w[\Phi](t)
}{
\partial_t w[\Phi](t)
},
\quad
t\in \R.
\end{align*} 
We call 
$(U(t))_{t\in\R}$ 
the free Klein-Gordon evolution group.
For $v\in C^1(\R;\Scp)$ and $T\in \R$, 
set
\[
  \PP_Tv=U(-T)\D v(T).
\]
For a solution $v$ to \eqref{NLKG}, 
we call the mapping 
$T\mapsto\PP_Tv$ its profile.
For $t_0\in\R$, 
we define the Duhamel operator $\Gs_{t_0}$ by
\[
  (\Gs_{t_0}F)(t)
  =\int_{t_0}^t \oi\sin((t-\tp)\omega)F(\tp)\,d\tp
\]
whenever the integral exists in $\Scp$.
We also write
\[
  (\Gs_-F)(t)
  =\lim_{t_0\to-\infty}(\Gs_{t_0}F)(t)
\]
whenever the limit exists in $\Scp$.
For $p>1$, 
define 
\begin{align*}
h(p)=\frac{2}{p-1}-\frac{3}{2}
\quad\text{and}\quad 
a(p)=\frac{3(p-1)}{2}. 
\end{align*} 
For a Banach space $X$ equipped with the norm $\nr{\cdot}$ 
and $\rho>0$,  
we denote the closed ball 
$\{ f\in X \,;\, \nr{f}\le \rho \}$
by $B_\rho X$. 
Furthermore, for $q\in [1,\infty]$, 
we write
$L^qX=L^q(\R;X)$ and define
\[
C_bX=C(\R;X)\cap L^\infty X
\quad\text{and}\quad
C_b^1X=
\brab{u\in C^1(\R;X)\,;\,u, \Pt u \in C_bX}.
\]
For $5/3<p\le 9/5$, 
we define $\widetilde{p}$ and $r(p)$ by 
\[
\widetilde{p}=\frac{7p-5}{3p-1}
\quad\text{and}\quad
\frac{1}{r(p)}=\frac{1}{2}-\frac{h(p)}{3}.
\]
Note that $5/3< \widetilde{p} <p$ and 
$2r(p)=r(\widetilde{p})$.
Furthermore, 
let $M(p)$ be the space of all measurable functions $v$ 
on $(-\infty,0] \times \R^3$ 
satisfying 
\[
\nr{v}_{M(p)}
:=
\esup_{t \le 0}\bra{t}^{h(p)} \nr{v(t)}_{r(p)}<\infty. 
\]
We define
\[
  Z(p)=
  \left\{
    u\in C_bH^1\cap C_b^1L^2
    \,\middle|\,
    u|_{(-\infty,0]}\in
    \overline{M(p)\cap M(\widetilde{p})}^{\,M(p)}
  \right\}.
\]
Equipped with the norm
\[
  \nr{u}_{Z(p)}
  =\sup_{t\in\R}\nr{\D u(t)}_{\mh^1}
   +\nr{u|_{(-\infty,0]}}_{M(p)},
\]
$Z(p)$ is a Banach space. 
For nonnegative quantities $A$ and $B$,
we write $A\lesssim B$ if $A\le CB$
for some positive constant $C$
depending only on $p$ and $\lambda$.
We write $A\lesssim_{a_1,\ldots,a_n}B$
if $C$ may additionally depend on $a_1,\ldots,a_n$.
For nonnegative quantities $A$ and $B$,
we write $A\sim B$
if $A\lesssim B$ and $B\lesssim A$.
Similarly, we write $A\sim_{a_1,\ldots,a_n}B$
if $A\lesssim_{a_1,\ldots,a_n}B$
and $B\lesssim_{a_1,\ldots,a_n}A$.
For $t,\tp \in \R$, 
we define 
$t \vee   \tp=\max\{ t,\tp\}$, 
$t \wedge \tp=\min\{ t,\tp\}$ and $t_+=t \vee 0$.
We denote the indicator function 
of a set $A$ by $\one_A$.

\begin{theorem}\label{thm:main:1}
Let $p\in(5/3,9/5]$ 
and set $h=h(p)$, 
$a=a(p)$, and $Z=Z(p)$.
Then there exist $\eta,C>0$ such that 
the following properties hold.
\begin{enumerate}[(1)]
\item
For any $\Phi_-\in B_\eta\mh^{5h/3,h}$, 
there exists a unique
$u\in Z$ satisfying
\begin{align}\label{Ieq:1}
u=w[\Phi_-]+\lambda\Gs_-\braa{|u|^{p-1}u}
\quad \text{on $\mathbb R$}.
\end{align} 
For any $c\in[0,h]$ with $c<a$, 
this solution satisfies 
\begin{align*} 
\lim_{t\to-\infty}\PP_t u=\Phi_-
\quad \text{in $\mh^{5h/3,c}$}.
\end{align*}
Moreover, 
the initial data $\Phi_0:=\PP_0u$ belongs to
$B_{2\eta}\mh^{5h/3,h}$ and satisfies 
\begin{align*}
\nr{\Phi_0-\Phi_-}_{\mh^{5h/3,h}}
\le C\nr{\Phi_-}_{\mh^{5h/3,h}}^p.
\end{align*}
Therefore, 
the (incoming) wave operator 
\begin{align*} 
\W:B_\eta \mh^{5h/3,h}\ni \Phi_- 
\mapsto \Phi_0 \in B_{2\eta}\mh^{5h/3,h}
\end{align*} 
for (\ref{NLKG}) is well-defined.  
  \item 
For any $\Phi_0\in B_{2\eta}\mh^{5h/3,h}$,
there exists a unique 
$u\in C_b H^1 \cap C_b^1 L^2$ 
satisfying
\begin{align}\label{Ieq:2}
u=w[\Phi_0]+\lambda\Gs_0\braa{|u|^{p-1}u}
\quad \text{on $\mathbb R$}.
\end{align}
There exists a unique $\Phi_+\in B_{4\eta}\mh^{5h/3,h}$ such that 
for any $c\in[0,h]$ with $c<a$,
\begin{align*}
\lim_{t\to+\infty}\PP_t u=\Phi_+
\quad \text{in $\mh^{5h/3,c}$}.
\end{align*}
Moreover,
\begin{align*}
\nr{\Phi_+ -\Phi_0}_{\mh^{5h/3,h}}
\le C\nr{\Phi_0}_{\mh^{5h/3,h}}^p.
\end{align*}
Therefore, 
the (outgoing) inverse wave operator 
\begin{align*} 
\V:B_{2\eta} \mh^{5h/3,h}\ni \Phi_0 
\mapsto \Phi_+ \in B_{4\eta}\mh^{5h/3,h}
\end{align*} 
for (\ref{NLKG}) is well-defined.  
  \item
The scattering operator 
\begin{align*} 
\s:B_{\eta} \mh^{5h/3,h}\ni \Phi_- 
\mapsto (\V \circ \W) (\Phi_-) \in B_{4\eta}\mh^{5h/3,h}
\end{align*} 
for (\ref{NLKG}) is well-defined and satisfies 
\begin{align}\label{p}
\nr{\s(\Phi_-) -\Phi_-}_{\mh^{5h/3,h}}
\le C\nr{\Phi_-}_{\mh^{5h/3,h}}^p.
\end{align} 
\end{enumerate}
\end{theorem}

Let $p_\ast$ be the unique solution of $h(p)=a(p)$
in $(5/3,9/5]$, that is,
\[
 p_\ast=\frac{3+\sqrt{57}}{6}.
\]
For $p_\ast<p\le 9/5$, 
we have $h(p)<a(p)$.
Thus we can take $c=h(p)$ in Theorem \ref{thm:main:1}.
In this case, the input and output data lie in small balls
in $\mh^{5h(p)/3,h(p)}$,
and the profile converges strongly in the same space
to the corresponding scattering state as $t\to\pm\infty$.

For $5/3<p\le p_\ast$, 
we have $a(p)\le h(p)$,
so the condition $c<a(p)$ excludes $c=h(p)$.
Since the input and output data still belong to
$\mh^{5h(p)/3,h(p)}$,
one might expect the profile to converge strongly
in this space as well.

In this connection, 
for the three-dimensional cubic Klein-Gordon equation,
the author showed in \cite[Theorem 1.2]{Sasaki2026}
that even when both the input and output data
are rapidly decreasing,
the profile fails to converge strongly to the output data
in $\mh^{1,3}$ as $t\to+\infty$
for any nonzero, 
sufficiently small input data.

The following theorem shows that a similar phenomenon occurs
for $5/3<p\le p_\ast$.
More precisely, strong convergence fails already
at the weight $a(p)$ for every nonzero solution
appearing in Theorem \ref{thm:main:1}.

\begin{theorem}\label{thm:main:2}
Assume $5/3<p\le p_\ast$.
Set $h=h(p)$ and $a=a(p)$.
Then every nonzero solution $u$ appearing in
Theorem \ref{thm:main:1}, 
with scattering states $\Phi_\pm$,
satisfies
\[
  \PP_tu\rightharpoonup\Phi_\pm
  \quad\text{in $\mh^{5h/3,a}$ as $t\to\pm\infty$}
  \quad\text{and}\quad
  \liminf_{t\to\pm\infty}
  \nr{\PP_{t+1}u-\PP_tu}_{\mh^{5h/3,a}}>0.
\]
Consequently, 
for any $c\ge a$, 
the profile $\PP_t u$ fails to converge strongly 
in $\mh^{5h/3,c}$
as $t\to\pm\infty$.
\end{theorem}

For $5/3<p\le p_\ast$, 
Theorems \ref{thm:main:1} and
\ref{thm:main:2} identify $a(p)$ as the threshold for strong
profile convergence.
\\

We now turn to the weight exponent $h(p)$
in the order-$p$ estimate \eqref{p} for the scattering operator.
For $5/3<p\le 9/5$, 
set $h=h(p)$.
Proposition \ref{prop:critical-decay:free} gives
\[
  \sup_{t\in\R}\bra{t}^h \nr{e^{it\omega}f}_{r(p)}
  \lesssim \nr{f}_{H^{5h/3,h}}
  \quad (f\in H^{5h/3,h}).
\]
Suppose that the nonlinear solution $u$
exhibits the same $L^{r(p)}$ decay as a free solution.
The factor $|u|^{p-1}$ then contributes
the time decay $\bra{t}^{-(p-1)h(p)}$.
Observe that
\[
  (p-1)h(p)=2-\frac{3}{2}(p-1)
\]
decreases from $1$ to $0$ as $p$ increases
from $5/3$ to $7/3$.
This suggests relying mainly on fixed-time decay estimates
when $p$ is close to $5/3$
and increasingly on Strichartz estimates
as $p$ approaches the mass-critical exponent $7/3$
from below.
Since the free solution with data $\Phi={}^t(f,g)$
is a linear combination of half-waves applied to $f$ and $\oi g$,
the estimate above suggests $\mh^{5h/3,h}$ 
as the natural data space
for this approach.
The following theorem shows that, 
for $5/3<p\le 9/5$,
the weight $h$ in \eqref{p} cannot be lowered 
on both sides
while keeping the regularity index $5h/3$ fixed.

\begin{theorem}\label{thm:main:3}
Let $5/3<p\le 9/5$, set $h=h(p)$, 
and assume $0\le\sigma<h$.
Let $\eta$ be the positive number appearing in Theorem \ref{thm:main:1}.
For any $C>0$ and any $0<\rho\le\eta$, 
there exists
$\Phi\in B_\rho\mh^{5h/3,h}$ such that
\[
  \nr{\s(\Phi)-\Phi}_{\mh^{5h/3,\sigma}}
  > C\nr{\Phi}_{\mh^{5h/3,\sigma}}^p.
\]
\end{theorem}

\subsection{Outline of the proof of Theorem \ref{thm:main:1}}
Let $5/3<p\le 9/5$ and put
$h=h(p)$, $s=5h/3$, 
$a=a(p)$ and $F(z)=\lambda|z|^{p-1}z$.
The main step is Lemma \ref{lem:construct:cauchy}.
For small initial data in $\mh^{s,h}$, 
we construct a global solution
and prove two decay estimates.
The first gives scattering in the energy space.
The second controls the solution far outside the light cone.
It is this exterior estimate that allows us to recover the full
weight $h$ of the output data and to study the convergence
of the profile.

\smallskip\noindent
\emph{The exponent $9/5$.}
Suppose that $\|u(t)\|_{r_b}\lesssim\bra{t}^{-b}$,
where $1/r_b=1/2-b/3$ and $0<b<3/2$.
To estimate $|u|^{p-1}v$ in a dual Strichartz space,
we choose $\mu$ and $\nu$ so that
\[
 \frac{2}{\mu}=3\braa{\frac{1}{2}-\frac{1}{\nu}}
 \quad\text{and}\quad
 \frac{1}{\nu'}=\frac{p-1}{r_b}+\frac{1}{\nu}.
\]
By H\"older's inequality in space, we have
\[
 \||u(t)|^{p-1}v(t)\|_{\nu'}
 \lesssim\bra{t}^{-(p-1)b}\|v(t)\|_\nu.
\]
To pass from $L^\mu$ to $L^{\mu'}$ in time
by H\"older's inequality, we need
\[
 (p-1)b-\braa{\frac{1}{\mu'}-\frac{1}{\mu}}
 =\frac{p-1}{2}(b-h)>0.
\]
For $b=1$ the difference is $(5p-9)/4$.
Thus the decay furnished by one spatial moment is insufficient
for this argument when $p<9/5$.
At $p=9/5$, the time factor $\bra{t}^{-4/5}$ belongs to
weak $L^{5/4}$ but does not belong to $L^{5/4}$.

We take $b=h$ throughout the range $5/3<p\le 9/5$.
Then $r_b=r(p)$ and $(p-1)h=1/\mu'-1/\mu$.
Thus $\bra{t}^{-(p-1)h}$ belongs to weak $L^{1/((p-1)h)}$.
H\"older's inequality for Lorentz spaces gives
\[
 \||u|^{p-1}v\|_{L^{\mu',2}L^{\nu'}}
 \lesssim
 \braa{\sup_{t\in\R}\bra{t}^h\|u(t)\|_{r(p)}}^{p-1}
 \|v\|_{L^{\mu,2}L^\nu}.
\]
This explains the use of Lorentz spaces at $p=9/5$.
Below $9/5$ we must also obtain the faster decay
$\bra{t}^{-h}$ corresponding to the fractional weight $1<h<3/2$.

\smallskip\noindent
\emph{Two decay estimates.}
For the related nonlinearity $\pm|u|^p$,
Georgiev and Lucente
\cite{GeorgievLucente1999,GeorgievLucente2004}
obtained pointwise decay by a hyperboloidal method
for small, 
sufficiently 
regular, 
compactly supported initial data.
If the initial data are supported in $\{|x|\le R\}$,
finite propagation speed gives $u(t,x)=0$ for $|x|>R+|t|$.
In particular, we can estimate a factor $|x|$ on the support
of the solution by $R+|t|$.
When we approximate general data in $\mh^{s,h}$ by smooth
compactly supported data, the radii $R$ may tend to infinity.
We therefore need an estimate independent of $R$.

Let $\Phi\in\mh^{s,h}$ be the initial data at $t=0$ and let
$E\sim\|\Phi\|_{\mh^{s,h}}$ be as in
Proposition \ref{prop:dyadic-approximation}.
For sufficiently small $E$, 
Lemma \ref{lem:construct:cauchy}(1)
gives a solution $u=u_\Phi\in Z(p)$ satisfying
$\sup_{t\in\R}\|\D u(t)\|_{\mh^1}\lesssim E$ and
\[
 M_{\R}(u):=\sup_{t\in\R}\bra{t}^h\|u(t)\|_{r(p)}
 \lesssim E
 \quad\text{and}\quad
 \sup_{t\in\R,\ \rho\ge 4\bra{t}}
 \rho^h\|\one_{\{|x|>\rho\}}u(t)\|_{r(p)}
 \lesssim E.
\]
The first estimate and interpolation in space give
\[
 \|F(u(t))\|_2
 \lesssim \|u(t)\|_2^{p-a/h}\|u(t)\|_{r(p)}^{a/h}
 \lesssim E^p\bra{t}^{-a}.
\]
Since $a>1$, we have $F(u)\in L^1(\R;L^2)$.
The Duhamel formula then gives the input data $\Phi_-$
and the output data $\Phi_+$ in $\mh^1$.

\smallskip\noindent
\emph{Where the exterior estimate enters.}
Put $\mathcal J\Psi=(\bra{\xi}\widehat f-i\widehat g)/2$
for $\Psi={}^t(f,g)$.
For $t\ge 0$, the half-wave representation in Section \ref{new:tail}
gives
\[
 \mathcal J(\PP_tu-\Phi_+)=\frac{i}{2}B_t(F(u))
 \quad\text{and}\quad
 B_t(G)=\int_t^\infty e^{-i\tp\bra{\xi}}
              \widehat{G(\tp)}\,d\tp.
\]
One spatial moment corresponds to one derivative in $\xi$.
For the solutions $u_n$ with smooth compactly supported
initial data $\Phi_n$ approximating $\Phi$,
the Lorentz boost $L_j=t\partial_j+x_j\Pt$ gives the identity
\[
 \bra{\xi}\partial_{\xi_j}B_t(F(u_n))
 =-B_t(L_jF(u_n))-e^{-it\bra{\xi}}\widehat{x_jF(u_n(t))}.
\]
This identity allows us 
to compare the integrals containing a boost
without differentiating $F(u)-F(u_n)$.
In Proposition \ref{prop:tail:face} 
we combine the stability estimate
in Lemma \ref{lem:construct:cauchy}(2) with the bounds for up to
two vector fields in part (3).
Real interpolation gives the required estimates for the integral
terms and their decay as $t\to\infty$.

The boundary term requires an estimate for $x_jF(u(t))$.
On $|x|\le 4\bra{t}$, the bound for $\|F(u(t))\|_2$ suffices.
Outside this region we use the second decay estimate.
Summing over dyadic annuli, we obtain
\[
 \|(\bra{t}+|x|)^b u(t)\|_{r(p)}
 \lesssim_b E\bra{t}^{b-h}
 \quad (0\le b<h).
\]
Here, 
the condition $a>1$ enters a second time.
Since the exponent of the $L^{r(p)}$ norm in the estimate
for $\|F(u(t))\|_2$ is $a/h$, we need only the weight $h/a<h$
to recover one power of $|x|$.
Indeed, 
H\"older's inequality gives
\[
 \|x_jF(u(t))\|_2
 \lesssim \|u(t)\|_2^{p-a/h}
 \|(\bra{t}+|x|)^{h/a}u(t)\|_{r(p)}^{a/h}
 \lesssim E^p\bra{t}^{1-a}.
\]

We can now recover one spatial moment of the profile
without assuming any spatial weight on $\Phi_+$.
Indeed, subtracting the two tails gives
\[
 \mathcal J(\PP_tu-\Phi)
 =\frac{i}{2}\bigl(B_t(F(u))-B_0(F(u))\bigr).
\]
Estimating one derivative in $\xi$ on the right-hand side
yields $\|\PP_tu-\Phi\|_{\mh^{2-\gamma,1}}\lesssim E^p$,
where $\gamma=5(3p-5)/12$.
In particular, $\|\PP_tu\|_{\mh^{5/3,1}}\lesssim E$.
We can now apply the free estimates to
$u(t)=w[\PP_tu](t)$ and its spatial derivatives.
This gives the additional control of the boundary term
needed to recover weights up to $h$.

Proposition \ref{prop:weighted-tails} treats negative times by time
reversal. For any $1\le c\le h$ and $\pm t\ge 0$, we obtain
\[
 \|\PP_tu-\Phi_\pm\|_{\mh^{1+h-\gamma,c}}
 \lesssim A_\pm(t)+E^p\bra{t}^{c-a},
\]
where $A_\pm(t)\lesssim E^p$ and $A_\pm(t)\to 0$
as $t\to\pm\infty$.
At $t=0$ we can take $c=h$ even when $a\le h$.
Since $1+h-\gamma>s$, this gives
\[
 \|\Phi_\pm-\Phi\|_{\mh^{1+h-\gamma,h}}\lesssim E^p
 \quad\text{and hence}\quad \Phi_\pm\in\mh^{s,h}.
\]
As $t\to\pm\infty$, the boundary contribution tends to zero
for $c<a$. 
Thus we obtain strong convergence in $\mh^{s,c}$ for $1\le c\le h$
with $c<a$, and hence also for $0\le c<1$.
If $a\le h$, boundedness at $c=a$ and convergence in the energy
space give weak convergence in $\mh^{s,a}$.

\smallskip\noindent
\emph{From energy flux to the two decay estimates.}
We now explain how we obtain the two estimates
in Lemma \ref{lem:construct:cauchy}(1).
Proposition \ref{prop:construct:free-weighted} gives both estimates
for the free solutions $w[\Phi_n]$.
For the Duhamel term we estimate the energy flux
through a spacelike graph passing through the observation point.

The key observation 
in Proposition \ref{prop:graph-flux}
is that we can compute this flux on a horizontal slice.
Consider a graph $t=\fh(x)$ with $0\le\fh\le T_0$
and a solution $w$ of the linear equation with forcing $G$.
Let $z$ solve the same equation with the same initial data
and with $G$ replaced by $\one_{\{0<t<\fh(x)\}}G$.
By finite propagation speed, 
$z=w$ for $0<t<\fh(x)$.
Thus the energy identity 
identifies the flux of $w$ through the graph
with the energy of $z$ at time $T_0$.
For the graphs used here, 
the set $\{x:t<\fh(x)\}$ is the exterior
of a ball, the whole space or the empty set.
We can therefore estimate 
the truncated forcing uniformly in the graph
and apply the dual Strichartz estimate to $z$.

To see how the flux controls spatial decay, 
suppose that $t\ge 0$.
On the curved part of a translated, truncated hyperboloid
we have $\fh(x)=\tau+\sqrt{\rho^2+|x|^2}$ and
\[
 \partial_j\bigl(v(\fh(x),x)\bigr)
 =\frac{(L_jv-\tau\partial_jv)(\fh(x),x)}{\fh(x)-\tau}.
\]
We choose the graph so that the denominator is comparable
to $\bra{t}+|x|$ near the observation point $(t,x)$
and the translation $|\tau|$ 
is controlled by the exterior weight
$\w(t,x)\sim 1+(|x|-|t|)_+$.
Far outside the light cone we use a horizontal slice,
where the exterior weight itself is comparable to $\bra{t}+|x|$.
Thus the weighted flux estimates 
in Proposition \ref{prop:weighted-linear}
allow us to use a local Sobolev inequality on either graph.

To see how both decay estimates arise from this argument,
consider one stage of the iteration.
To apply the flux estimate, we smooth the Duhamel terms
by $\omega^{-\delta}$, where $\delta=(3p-5)/2$.
For $n\ge 1$, let $z_n$ 
be the difference of the smoothed terms
corresponding to $\Phi_n$ and $\Phi_{n-1}$.
Let $z_0$ be the first smoothed term.
Under the inductive flux bounds,
Proposition \ref{prop:core:pointwise} gives
\[
 \|z_n(t)\|_{H^1}\lesssim E^{p-1}m_n
 \quad\text{and}\quad
 |z_n(t,x)|\lesssim E^{p-1}m_n 2^{3n/4}
                    (\bra{t}+|x|)^{-3/2}.
\]
The factor $2^{3n/4}$ comes 
from applying the Sobolev inequality
on a ball of radius comparable to $2^{-n/2}(\bra{t}+|x|)$.
At this radius the bounds 
for the zeroth and second derivatives balance.
Here, $m_n$ measures the approximation error in $\mh^{2/3}$
in Proposition \ref{prop:dyadic-approximation}, and
$\sum_{n=0}^\infty 2^{nh}m_n^2=E^2$.
Interpolating each difference separately and then summing
would require $\sum_n 2^{nh/2}m_n<\infty$.
Instead, we interpolate the sum at each dyadic frequency
with parameter $2h/3$, which requires only the square sum above.
The factor $(\bra{t}+|x|)^{-3/2}$ gives $\bra{t}^{-h}$
on the whole space and $\rho^{-h}$ on $|x|>\rho\ge 4\bra{t}$.
At frequency $N$, the $H^1$ estimate contributes $N^{-2/r(p)}$
after interpolation. Removing the smoothing costs $N^\delta$,
and $\delta<2/r(p)$ allows us to sum over dyadic $N\ge 1$.

\smallskip\noindent
\emph{The second derivative of the nonlinearity.}
The flux argument requires estimates for two vector fields.
Formally,
\[
 L_j^2F(v)=F'(v)L_j^2v+F''(v)(L_jv)^2.
\]
Since $p<2$, the second term is singular at the zeros of $v$.
In Proposition \ref{prop:core:nonlin} we regularize $F$
and use the inequality $(2-p)\nu'<1$ for the choice $b=h$.
It implies that
\[
 \frac{d}{dz}\bigl[z(z^2+\epsilon^2)^{-(2-p)\nu'/2}\bigr]
 \gtrsim (z^2+\epsilon^2)^{-(2-p)\nu'/2}
 \quad (\epsilon>0).
\]
Integration by parts along $L_j$ on dyadic time intervals
reduces the estimate to products of $|v|^{p-1}$
with first or second derivatives of $v$ along the vector fields.
The decay estimate for $v$ again supplies the time factor
$\bra{t}^{-(p-1)h}$ in the Lorentz space estimate.
This closes the induction uniformly in $\epsilon$.

\smallskip\noindent
\emph{Recovery of the initial data.}
Write $\Phi_\pm=\Phi+\mathcal N_\pm(\Phi)$.
Given $\Phi_-$, we recover $\Phi$ in Section \ref{new:inverse}
as a fixed point of $\Phi\mapsto\Phi_--\mathcal N_-(\Phi)$.
The weighted estimate at $t=0$ allows us to work on a closed ball
in $\mh^{s,h}$.
Using Lemma \ref{lem:construct:cauchy}(2), 
we show in
Proposition \ref{prop:states:low} that this map is a contraction
in the $\mh^{2/3}$ distance for sufficiently small data.
For uniqueness in $Z(p)$, we use the closure condition
in its definition to deduce
\[
 \bra{t}^h\|u(t)-w[\Phi_-](t)\|_{r(p)}\to 0
 \quad\text{as }t\to-\infty
\]
from convergence in $L^2$.
In Section \ref{new:uniq} 
we use this decay to compare two solutions
with the same small input data on a past half-line.

We outline the proofs of Theorems \ref{thm:main:2}
and \ref{thm:main:3} at the beginning of
Sections \ref{sec:third-harmonic} 
and \ref{sec:weight-necessity},
respectively.

\section{Free decay estimates and real interpolation}\label{sec:decay}
In this section, 
we first establish a dyadic interpolation estimate
and then prove a decay estimate for the free Klein-Gordon evolution.
Finally, 
we use real interpolation to construct dyadic approximations
of the initial data in weighted Sobolev spaces.

We begin by introducing some notation.
For $f\in\Scp$, 
we denote its Fourier transform by $\F f$ or $\widehat{f}$, 
with the normalization
\[
  (\F f)(\xi)
  =(2\pi)^{-3/2}\int_{\R^3}e^{-ix\cdot\xi}f(x)\,dx
  \quad (f\in L^1).
\]
We write $f^\vee=\F^{-1}f$ 
for the inverse Fourier transform of $f$.
The notation $H^b_\xi$ refers 
to the usual inhomogeneous Sobolev space in $\xi$.
Let $\Z=\N\cup\{0\}$.
Throughout the paper, 
in sums such as $\sum_N$ and sequences such as $(a_N)_N$,
the indices $N$, $M$, $R$ and $T$
range over the dyadic numbers $1,2,4,\cdots$ 
unless otherwise specified.
Fix a smooth radial cutoff $\chi$ 
equal to one on the unit ball $B_1 \R^3$ 
and supported in the ball $B_2 \R^3$. 
Set $\psi_0=\chi$.
For $j\in\N$, 
set
$\psi_j(\xi)=\chi(\xi/2^j)-\chi(2\xi/2^j)$. 
Let $P_{1/2}$ be the zero operator. 
For $N=2^j$ with $j\in\Z$, 
define
$P_N=\F^{-1}\psi_j\F$ and 
$\widetilde P_N=P_{N/2}+P_N+P_{2N}$. 
Note that $P_N\widetilde P_N=P_N$ and $\sum_N P_N=I$ on $\Scp$.
For $1<q<\infty$ and $1\le r\le\infty$, 
we denote by $L^{q,r}$
the Lorentz space equipped with the quasinorm
\[
  \|f\|_{L^{q,r}}
  =\|s^{1/q}f^*(s)\|_{L^r((0,\infty),ds/s)},
\]
where $f^*$ is the nonincreasing rearrangement of $|f|$.
For a Banach couple $(X_0,X_1)$ and $f\in X_0+X_1$, 
we set
\[
  K(t,f)=K(t,f;X_0,X_1)
  =\inf_{\substack{f=f_0+f_1\\ f_0\in X_0,\ f_1\in X_1}}
  \braa{\|f_0\|_{X_0}+t\|f_1\|_{X_1}},
  \quad t>0.
\]
For $\theta\in(0,1)$, 
the real interpolation norm is given by
\[
  \|f\|_{(X_0,X_1)_{\theta,2}}
  =\left(\int_0^\infty [t^{-\theta}K(t,f)]^2
  \frac{dt}{t}\right)^{1/2}.
\]

\begin{prop}[Dyadic interpolation]\label{prop:dyadic-interpolation}
Let $(X_0,X_1)$ be a Banach couple and let $0<\theta<1$.
\begin{enumerate}[(1)]
\item 
Let $I\subset\mathbb Z$ be finite and let $A,B,\beta>0$.
Suppose that, 
for any $j\in I$, 
$a_j\ge 0$ and $v_j\in X_0\cap X_1$ satisfy
\[
  \|v_j\|_{X_0}\le A a_j
  \quad\text{and}\quad
  \|v_j\|_{X_1}\le B2^{\beta j}a_j.
\]
Then we have 
\begin{equation}\label{S}
 \nr{\sum_{j\in I}v_j }_{(X_0,X_1)_{\theta,2}}
 \lesssim_{\theta,\beta} A^{1-\theta}B^\theta
 \left(\sum_{j\in I}2^{2\beta\theta j}a_j^2\right)^{1/2}.
\end{equation}
\item 
Assume that $X_1\hookrightarrow X_0$.
Then, 
for any $f\in X_0$, 
we have
\[
  \|f\|_{(X_0,X_1)_{\theta,2}}
  \sim_{X_0,X_1,\theta}
  \|(2^{n\theta}K(2^{-n},f))_{n\in\Z}\|_{\ell^2}.
\]
In particular, 
fix $t_\ast\in [-\infty,\infty]$ and suppose that
$z(t)\to 0$ in $X_0$ as $t\to t_\ast$.
Suppose also that there exists a sequence $(b_n)_{n\in\Z}$
such that
\[
  K(2^{-n},z(t))\le b_n \quad (n\in\Z)
  \quad\text{and}\quad
  \braa{2^{n\theta}b_n}_{n\in\Z}\in\ell^2,
\]
where the bound holds uniformly in $t$.
Then $z(t)\to 0$ in $(X_0,X_1)_{\theta,2}$ as $t\to t_\ast$.
\end{enumerate}
\end{prop}

\begin{proof}
For $d>0$ and $k\in \mathbb Z$, 
define $t_k=2^{-\beta k} d$. 
Since $t_k/t_{k+1}=2^\beta$, the argument in the proof of
\cite[Lemma 3.1.3]{BerghLofstrom1976} gives
\[
  \|f\|_{(X_0,X_1)_{\theta,2}}
  \sim_{\theta,\beta}
  \nr{
  \braa{ t_k^{-\theta}K(t_k,f) }_{k\in\mathbb Z}
  }_{\ell^2}
\]
uniformly in $d>0$.
Take $d=A/B$. 
By subadditivity, 
we have 
\[
 K\braa{ t_k,\sum_{j\in I} v_j}
 \le A \sum_{j\in I} 
 \braa{ 1 \wedge 2^{\beta(j-k)}} a_j,
 \quad k\in \mathbb Z,
\]
which implies that 
\begin{align*}
\nr{\sum_{j\in I}v_j }_{(X_0,X_1)_{\theta,2}}
\lesssim_{\theta,\beta}
A^{1-\theta}B^\theta \nr{
\braa{
\sum_{j\in I} 
2^{-\beta \theta (j-k)}
\braa{ 1 \wedge 2^{\beta(j-k)}} 
2^{\beta\theta j} a_j
}_{k\in\mathbb Z}
}_{\ell^2}.
\end{align*} 
Since 
\[
\braa{
2^{\beta \theta k}
\braa{ 1 \wedge 2^{-\beta k}} 
}_{k\in\mathbb Z} \in \ell^1,
\]
we see from Young's inequality that (\ref{S}) holds.

For (2), 
take $d=\beta=1$.
The embedding $X_1\hookrightarrow X_0$ implies
$K(1,f)\sim_{X_0,X_1}\|f\|_{X_0}$. 
Hence we have 
\[
  \sum_{k<0}2^{2k\theta}K(2^{-k},f)^2
  \le \|f\|_{X_0}^2\sum_{k<0}2^{2k\theta}
  \lesssim_{X_0,X_1,\theta} K(1,f)^2.
\]
Since $K(1,f)^2$ is the term with $k=0$,
the sum over $k\ge 0$ gives the desired norm equivalence.
Finally, 
for any $n\in\Z$, 
we obtain 
$K(2^{-n},z(t))\le\|z(t)\|_{X_0}\to 0$.
Since $K(2^{-n},z(t))\le b_n$ and
$\sum_{n\ge 0}2^{2n\theta}b_n^2<\infty$,
the dominated convergence theorem gives
\[
  \sum_{n\ge 0}2^{2n\theta}K(2^{-n},z(t))^2\to 0 
  \quad\text{as $t\to t_\ast$}.
\]
Thus $z(t)\to 0$ in $(X_0,X_1)_{\theta,2}$ as $t\to t_\ast$.
\end{proof}

\begin{prop}\label{prop:critical-decay:free}
Let $0<b<3/2$ and define $r_b$ by $1/r_b=1/2-b/3$.
Then we have 
\[
  \sup_{t\in\R}\bra{t}^b \nr{e^{it\omega}f}_{r_b}
  \lesssim_b \nr{f}_{H^{5b/3,b}}
  \quad (f\in H^{5b/3,b}) 
\]
and 
\[
  \sup_{t\in\R}\bra{t}^b \nr{w[\Phi](t)}_{r_b}
  \lesssim_b \nr{\Phi}_{\mh^{5b/3,b}}
  \quad (\Phi\in \mh^{5b/3,b}) .
\]
\end{prop}

\begin{proof}
Let $N=2^j$ with $j=0,1,2,\ldots$, 
and let $t\ne 0$.
By the frequency-localized dispersive estimates
in the proof of Proposition 2(i) 
of \cite{GuoPengWang2008},
we have
\begin{align}\label{decay:L1Linfty}
  \nr{e^{it\omega}P_N}_{L^1\to L^\infty}
  \lesssim N^{5/2}|t|^{-3/2}.
\end{align} 
We also obtain 
$\nr{e^{it\omega}P_N}_{L^2\to L^2}\lesssim 1$
uniformly in $N$ and $t$.
Real interpolation between these two bounds
with fine index $2$ gives
\[
  \nr{e^{it\omega}P_N}_{L^{r_b',2}\to L^{r_b,2}}
  \lesssim_b N^{5b/3}|t|^{-b}.
\] 
Put $f_N=\widetilde{P}_N f$.
Since $1/r_b'=1/2+b/3$ and $\bra{x}^{-b}\in L^{3/b,\infty}$,
H\"older's inequality for Lorentz spaces 
(see, e.g., \cite[Theorem 4.5]{Hunt1966})
implies that 
\[
  \nr{f_N}_{L^{r_b',2}}
  \lesssim_b \nr{\bra{x}^b f_N}_2.
\]
Put $u_N=e^{it\omega}P_N f_N$. 
By the identity $P_N f_N=P_N f$ 
and the Littlewood--Paley square function estimate, 
we have 
\[
  \nr{e^{it\omega}f}_{r_b}
  \lesssim_b
  \nr{\left(\sum_N |u_N|^2\right)^{1/2}}_{r_b}.
\]
Since $r_b/2>1$, 
Minkowski's inequality in $L^{r_b/2}$ gives
\[
  \nr{\left(\sum_N |u_N|^2\right)^{1/2}}_{r_b}^2
  =\nr{\sum_N |u_N|^2}_{r_b/2}
  \le \sum_N \nr{|u_N|^2}_{r_b/2}
  =\sum_N \nr{u_N}_{r_b}^2.
\]
Combining these inequalities with the embedding
$L^{r_b,2}\hookrightarrow L^{r_b}$ and the preceding estimates
for $e^{it\omega}P_N$ and $f_N$, we obtain
\[
  \nr{e^{it\omega}f}_{r_b}
  \lesssim_b
  |t|^{-b}
  \left(\sum_N N^{10b/3}\nr{\bra{x}^b f_N}_2^2\right)^{1/2}.
\] 
Let $\widetilde{\psi}_j$ denote the symbol 
of $\widetilde P_{2^j}$ and set
\[
  m_j(\xi)
  =2^{5jb/3}\bra{\xi}^{-5b/3}\widetilde{\psi}_j(\xi).
\]
By the bounded overlap of the supports 
and
the uniform bounds on the derivatives of $m_j$ up to order two, 
we have 
\[
  \sup_{\xi\in\R^3}
  \sum_{|\alpha|\le 2}\sum_{j=0}^\infty
  \abs{\Pa_\xi^\alpha m_j(\xi)}^2
  \lesssim_b 1.
\]
It follows from this bound and the Leibniz rule that the map
\[
  H^k_\xi\ni g\mapsto \brab{m_jg}_{j=0}^\infty
  \in \ell^2 H^k_\xi
\]
is bounded for $k=0,2$. 
By complex interpolation with parameter
$b/2$, 
the same map is bounded from $H^b_\xi$ to $\ell^2 H^b_\xi$.
Applying this bound to 
$g(\xi)=\bra{\xi}^{5b/3}\widehat{f}(\xi)$
and using Plancherel's theorem, 
we obtain
\begin{align*}
\braa{
\sum_{N} N^{10b/3}
\nr{\bra{x}^b f_N}_2^2
}^{1/2}
\lesssim_b 
\nr{f}_{H^{5b/3,b}},
\end{align*} 
which implies that 
\begin{align*}
\nr{e^{it\omega}f}_{r_b} \lesssim _b 
|t|^{-b} \nr{f}_{H^{5b/3,b}}.
\end{align*} 
For $|t|\le 1$, 
the Sobolev embedding $H^b\hookrightarrow L^{r_b}$
and the unitarity of $e^{it\omega}$ on $H^b$ give
\[
  \nr{e^{it\omega}f}_{r_b}
  \lesssim_b \nr{f}_{H^b}
  \le \nr{f}_{H^{5b/3,b}}.
\]
Combining this with the preceding estimate for $|t|\ge 1$
proves the first assertion.

For any $\Phi={}^t(f,g)$, 
we have
\begin{align*}
  w[\Phi](t)
  =\frac{1}{2} e^{it\omega}(f-i\oi g)
   +\frac{1}{2} e^{-it\omega}(f+i\oi g).
\end{align*} 
The second assertion now follows from the first one and the identity
$\nr{\oi g}_{H^{5b/3,b}}=\nr{g}_{H^{5b/3-1,b}}$.
\end{proof}

\begin{prop}\label{prop:WS-K}
Let $k_0,k_1,b_0,b_1$ satisfy 
$k_0\le k_1$ and $-1\le b_0 \le b_1 \le 2$. 
For $\theta \in (0,1)$, 
define 
$k_\theta=(1-\theta)k_0 + \theta k_1$ 
and 
$b_\theta=(1-\theta)b_0 + \theta b_1$. 
Then $f\in H^{k_0,b_0}$ belongs to $H^{k_\theta,b_\theta}$
if and only if 
the series on the right-hand side below is finite.
In this case,
\[
  \nr{f}_{H^{k_\theta,b_\theta}}^2
  \sim_{k_0,k_1,b_0,b_1,\theta}
  \sum_{j=0}^\infty
  2^{2j\theta}K\braa{
    2^{-j},f; H^{k_0,b_0},H^{k_1,b_1}
  }^2.
\]
In particular, 
if $s_0\le s_1$, 
then 
\begin{align*}
\nr{\Phi}_{\mh^{(1-\theta)s_0+\theta s_1,2\theta}}^2
\sim_{s_0,s_1,\theta}
\sum_{j=0}^\infty
2^{2j\theta}K\braa{
2^{-j},\Phi; \mh^{s_0},\mh^{s_1,2}
}^2,
\quad
\Phi \in \mh^{(1-\theta)s_0+\theta s_1,2\theta}.
\end{align*} 
\end{prop}

\begin{proof}
By the real interpolation formula for weighted Sobolev spaces
\cite[Theorem 4 and its corollary]{Lofstrom1982}, 
we have
\[
  \braa{H^{k_0,b_0},H^{k_1,b_1}}_{\theta,2}
  = H^{k_\theta,b_\theta}
\]
with equivalent norms. 
Since $H^{k_1,b_1}\hookrightarrow H^{k_0,b_0}$,
Proposition \ref{prop:dyadic-interpolation}(2)
gives the first assertion.
By applying the first assertion to each component 
and using the additivity of the $K$-functional 
for the sum norm, 
we obtain the second assertion.
\end{proof}

\begin{prop}\label{prop:K-method}
Let $X_0,X_1$ be Banach spaces with $X_1\hookrightarrow X_0$.
Let $0<\theta<1$ and $f\in(X_0,X_1)_{\theta,2}$.
For $n\in\Z$, 
choose $f_n\in X_1$ so that
\[
  \nr{f-f_n}_{X_0}+2^{-n}\nr{f_n}_{X_1}
  \le 2K(2^{-n},f).
\]
Then we have 
\begin{align*}
K(\tau,f_n) \le 3K(\tau,f), \quad \tau>0
\end{align*} 
and 
\begin{align*}
f_n \to f \quad 
\text{in $(X_0,X_1)_{\theta,2}$ as $n\to \infty$.}
\end{align*} 
\end{prop}

\begin{proof}
The first assertion follows from a standard property
of the $K$-functional
(see, e.g., the proof of Proposition 2 
in \cite{BonaScott1976}).
By Proposition \ref{prop:dyadic-interpolation}(2),
we have $(2^{j\theta}K(2^{-j},f))_{j\in\Z}\in\ell^2$.
In particular,
\[
  \nr{f-f_n}_{X_0}\le 2K(2^{-n},f)\to 0 
  \quad\text{as $n\to\infty$}.
\]
Moreover, 
by subadditivity and the first assertion, 
we have 
\[
  K(2^{-j},f-f_n)
  \le K(2^{-j},f)+K(2^{-j},f_n)
  \le 4K(2^{-j},f)
  \quad (j\in\Z).
\]
Applying the convergence criterion in
Proposition \ref{prop:dyadic-interpolation}(2)
with $b_j=4K(2^{-j},f)$ gives
$f_n\to f$ in $(X_0,X_1)_{\theta,2}$ as $n\to\infty$.
\end{proof}

\begin{prop}\label{prop:dyadic-approximation}
Let $1\le h<3/2$ and $s=5h/3$. 
Let $\Phi\in\mh^{s,h}$ be real-valued data.
Set $s_2=4-4/(3h)$ and 
\[
m_n=K(2^{-n},\Phi;\mh^{2/3},\mh^{s_2,2}), 
\quad n\in \Z.
\] 
Then we have 
\begin{align*}
E:=\braa{
\sum_{n=0}^\infty 2^{nh}m_n^2
}^{1/2} 
\sim_h 
\nr{\Phi}_{\mh^{s,h}}.
\end{align*} 
Moreover, for any $n\in\Z$,
there exists
$\Phi_n\in C_c^\infty(\R^3;\R)\oplus C_c^\infty(\R^3;\R)$
such that 
\[
  \nr{\Phi-\Phi_n}_{\mh^{2/3}}
  +2^{-n}\nr{\Phi_n}_{\mh^{s_2,2}}
  \le 2m_n, 
\]
which implies that 
\[
  \nr{\Phi-\Phi_n}_{\mh^{2/3}} \le 2m_n
  \quad\text{and}\quad
  \nr{\Phi_n}_{\mh^{s_2,2}} \le 2^{n+1}m_n 
  \quad (n\in \Z).
\]
The sequence $(\Phi_n)_{n\in \Z}$ also satisfies
\[
  \sup_{n\in\Z}\nr{\Phi_n}_{\mh^{s,h}}
  \lesssim_h \nr{\Phi}_{\mh^{s,h}}
\]
and
\[
  \Phi_n\to\Phi \quad \text{in $\mh^{s,h}$ as $n\to\infty$}.
\]
\end{prop}

\begin{proof}
The desired equivalence follows from 
Proposition \ref{prop:WS-K} 
with $s_0=2/3$, $s_1=s_2$ and $\theta=h/2$. 
Since 
$C_c^\infty(\R^3;\R)\oplus C_c^\infty(\R^3;\R)$ 
is dense in $\mh^{s_2,2}$, 
for any $n\in \Z$ 
we can choose  
$\Phi_n \in C_c^\infty(\R^3;\R)\oplus C_c^\infty(\R^3;\R)$ 
such that 
\[
\nr{\Phi-\Phi_n}_{\mh^{2/3}}+2^{-n}\nr{\Phi_n}_{\mh^{s_2,2}}
\le 2 m_n. 
\]
When $\Phi=0$, 
we choose $\Phi_n=0$ for any $n\in \Z$.
By Proposition \ref{prop:K-method}, 
we have
\[
  K(2^{-j},\Phi_n)
  \le 3K(2^{-j},\Phi)=3m_j
  \quad (j,n\in\Z).
\]
Hence Proposition \ref{prop:WS-K} gives
\[
  \nr{\Phi_n}_{\mh^{s,h}}^2
  \lesssim_h
  \sum_{j=0}^\infty 2^{jh}m_j^2
  =E^2
  \lesssim_h \nr{\Phi}_{\mh^{s,h}}^2
\]
uniformly in $n$.
The convergence follows from
Propositions \ref{prop:WS-K} and \ref{prop:K-method}.
\end{proof}

\section{Energy flux on spacelike graphs and time 
decay}\label{sec:core-linear}
To obtain decay at an observation point, 
we shall choose a translated
hyperboloid through that point. 
On a translated hyperboloid, 
the tangential derivatives involve 
both Lorentz boosts and spatial translations. 
We first obtain a flux estimate with an exterior weight
which controls the coefficients of these translations.

\subsection{Space-time norms and linear estimates}
Throughout the remainder of the paper,
fix $5/3<p\le 9/5$ and put
$h=h(p)$, $a=a(p)$ and $s=5h/3$. 
Define
\[
 \frac{1}{\mu}=\frac{3p-5}{4},\quad
 \frac{1}{\nu}=\frac{1}{2}-\frac{3p-5}{6},\quad
 \delta=\frac{2}{\mu}=\frac{3p-5}{2},\quad
 \gamma=\frac{5}{3\mu} \quad\text{and}\quad 
 \kappa=1-\frac{2h}{3}.
\]
Note that $0<\gamma<\delta<\kappa=2/r(p)$,
$\gamma<1/\nu'$, and $2\gamma\le 1/3$.
The identities used for the nonlinearity are
\[
 (p-1)h+\frac{1}{\mu}=\frac{1}{\mu'}
 \quad\text{and}\quad
 \frac{p-1}{r(p)}+\frac{1}{\nu}=\frac{1}{\nu'}.
\]
The pair $(\mu,\nu)$ is Schr\"odinger admissible, 
since
\[
  \frac{2}{\mu}+\frac{3}{\nu}=\frac{3}{2},
  \quad
  10\le\mu<\infty
 \quad\text{and}\quad
  2<\nu\le\frac{30}{13}.
\]
For an interval $I\subset\R$, 
put
\[
 Y(I)=L^{\mu,2}(I;L^\nu),\quad
 Y'(I)=L^{\mu',2}(I;L^{\nu'}),\quad
 Y=Y(\R) \quad\text{and}\quad Y'=Y'(\R).
\]
For $1<q<\infty$ and $b\ge 0$, 
we write $H^b_q=\omega^{-b}L^q$
and use the inhomogeneous Besov norm
$\|f\|_{B^b_{q,1}}=\sum_N N^b\|P_N f\|_q$.
For $1<q<\infty$, 
$1 \le r \le \infty$, 
and a Banach space $X$, 
we define $L^{q,r}X=L^{q,r}(\R;X)$.
The following square function estimates hold
for finite families: 
\begin{equation}\label{eq:square-Y-dual}
  \left(\sum_j\|F_j\|_{Y'}^2\right)^{1/2}
  \lesssim
  \left\|\left(\sum_j|F_j|^2\right)^{1/2}\right\|_{Y'}
\end{equation}
and
\begin{equation}\label{eq:square-Y}
  \left\|\left(\sum_j|G_j|^2\right)^{1/2}\right\|_Y
  \lesssim
  \left(\sum_j\|G_j\|_Y^2\right)^{1/2}.
\end{equation}
Squaring both sides of \eqref{eq:square-Y} reduces the estimate
to the triangle inequality in $L^{\mu/2,1}L^{\nu/2}$
equipped with an equivalent norm.
To prove \eqref{eq:square-Y-dual}, 
pair $(F_j)$ with $(G_j)$ in the unit ball of $\ell^2(Y)$ 
and apply the Cauchy--Schwarz
inequality in $j$ at each $(t,x)$.
Lorentz duality and \eqref{eq:square-Y} 
then give the desired bound.
Both estimates hold on any interval $I\subset\R$
by extending the functions by zero outside $I$.

\begin{prop}\label{prop:St:Lorentz}
Let $N=1,2,4,\cdots$ and let $I\subset\R$ be an interval.
Then the following estimates hold, 
where $t_0$ in the third
estimate may be any finite endpoint of $I$:
\begin{align*}
 \|e^{\pm it\omega}P_N f\|_{Y(I)}&\lesssim N^\gamma\|P_N f\|_2,\\
 \left\|\int_Ie^{\mp it\omega}P_NG(t)\,dt\right\|_2
 &\lesssim N^\gamma\|P_NG\|_{Y'(I)},\\
 \|\Gs_{t_0}P_NG\|_{Y(I)}&\lesssim N^{-1+2\gamma}\|P_NG\|_{Y'(I)}.
\end{align*}
Moreover,
\begin{align*}
 \left\|\omega^{-\gamma}\int_Ie^{\mp it\omega}G(t)\,dt\right\|_2
 &\lesssim\|G\|_{Y'(I)},\\
 \|\Gs_0G\|_Y
 &\lesssim\|G\|_{Y'},\\
 \sup_{t\in \R}\|\D\Gs_0G(t)\|_{\mh^1}
 &\lesssim \|G\|_{L^{\mu',2}H^\gamma_{\nu'}}
 \lesssim \|G\|_{L^{\mu',2}B^\gamma_{\nu',1}} .
\end{align*}
\end{prop}

\begin{proof}
Starting from \eqref{decay:L1Linfty} and the uniform $L^2$ bound,
we obtain the first two estimates by the $TT^*$ argument
in time Lorentz spaces, 
as in \cite{NakanishiOzawa2002}.
As for the third estimate, 
the same dispersive and $L^2$ estimates, 
together with the factor $N^{-1}$
contributed by $\oi$ on the support of $P_N$, 
give
\[
  \|\Gs_{t_0}P_NG(t)\|_\nu
  \lesssim
  N^{-1+2\gamma}
  \int_I |t-\tp|^{-\delta}
  \|P_NG(\tp)\|_{\nu'}\,d\tp,
  \quad t\in I.
\]
The desired estimate follows from the same
time convolution estimate as in the $TT^*$ argument.

By almost orthogonality in $L^2$ and the frequency-localized
adjoint estimate, we have
\begin{align*}
  \nr{\omega^{-\gamma}\int_I e^{\mp it\omega}G(t)\,dt}_2
  &\lesssim
  \braa{
  \sum_N N^{-2\gamma}\nr{
  \int_I e^{\mp it\omega}P_N G(t)\,dt
  }_2^2
  }^{1/2} 
   \lesssim
  \left(\sum_N\|P_NG\|_{Y'(I)}^2\right)^{1/2} \\
  &\lesssim
  \left\|\left(\sum_N|P_NG|^2\right)^{1/2}\right\|_{Y'(I)}
  \lesssim \|G\|_{Y'(I)}.
\end{align*}
In the last line, we used \eqref{eq:square-Y-dual}
and applied the spatial Littlewood--Paley inequality
at each fixed time.
We first considered finite sums and then passed
to the limit by monotone convergence.

Next, apply the frequency-localized Duhamel estimate with $t_0=0$
on each of the two half-lines. Summing over $N$, we obtain
\[
  \|\Gs_0G\|_Y
  \lesssim
  \sum_N N^{-1+2\gamma}\|P_NG\|_{Y'}
  \lesssim \|G\|_{Y'}.
\]
Indeed, 
$P_N$ is uniformly bounded on $L^{\nu'}$, 
and the dyadic
sum converges since $2\gamma\le 1/3$.

Finally, 
put $z=\Gs_0G$. 
The Duhamel formula gives
\[
  (\Pt\pm i\omega)z(t)
  =e^{\pm it\omega}\int_0^t e^{\mp i\tp \omega}G(\tp)\,d\tp.
\]
Applying the full-frequency adjoint estimate to $\omega^\gamma G$
on the interval between $0$ and $t$, 
and using unitarity on $L^2$,
we obtain
\[
  \sup_{t\in\R}\|(\Pt\pm i\omega)z(t)\|_2
  \lesssim \|\omega^\gamma G\|_{Y'}.
\]
Taking the sum and difference of the two expressions yields the
bounds for $\Pt z$ and $\omega z$, 
respectively. 
Hence
\[
  \sup_{t\in\R}\|\D z(t)\|_{\mh^1}
  \lesssim \|G\|_{L^{\mu',2}H^\gamma_{\nu'}}
  \lesssim \|G\|_{L^{\mu',2}B^\gamma_{\nu',1}},
\]
where the last inequality follows from
$B^\gamma_{\nu',1}\hookrightarrow H^\gamma_{\nu'}$.
\end{proof}

\subsection{Energy flux through a graph}
For real data $\Phi\in\mh^{2/3}$
and a real-valued function $F\in Y'$,
write
\[
  w=w[\Phi,F]=w[\Phi]+\Gs_0 F.
\]
If $\Phi\in\mh^1$ and
$F\in L^{\mu',2}B^\gamma_{\nu',1}$,
then the free energy estimate
and Proposition \ref{prop:St:Lorentz} imply that 
\begin{equation}\label{eq:end-shell-flat}
 \sup_{t\in\R}
 \|\D w(t)\|_{\mh^1}
 \lesssim \|\Phi\|_{\mh^1}
 +\|F\|_{L^{\mu',2}B^\gamma_{\nu',1}}.
\end{equation}
Let $\fh=\fh(x)$ be either a constant function $\fh\equiv T$ 
($T\in\R$),
or a function of the form
\[
 \fh(x)=\pm
 \braa{ T_0 \wedge \braa{\tau+\sqrt{\rho^2+|x|^2}} }_+,
 \quad \rho,T_0>0,\quad \tau\in\R.
\]
All these functions are $1$-Lipschitz.
The notation $\sup_{\fh}$ denotes the supremum 
over all such functions.
For smooth $w$, 
set
\[
 V_{\fh}(w)(x)=
 \left.(\nabla_x w+(\nabla\fh)w_t,\,
       (1-|\nabla\fh|^2)^{1/2}w_t,\,w)\right|_{t=\fh(x)} .
\]
The first component agrees almost everywhere 
with the gradient of $x\mapsto w(\fh(x),x)$.
The quantity $\|V_\fh(w)\|_2^2/2$ is 
the energy flux through the graph. 
On a horizontal slice $t=T$, 
it equals the usual Klein-Gordon energy at time $T$.
That is, 
if $\fh\equiv T$, 
then
\[
  \frac{1}{2}\|V_{\fh}(w)\|_2^2
  =\frac{1}{2}\int_{\R^3}
    \bigl(|w_t(T,x)|^2+|\nabla_x w(T,x)|^2+|w(T,x)|^2\bigr)\,dx.
\]

For related energy estimates on truncated hyperboloids
for non-compactly supported initial data,
see Zhang \cite{Zhang2024}.
In the following proposition, 
we estimate the energy flux through the graphs defined above
in terms of the same norms of the initial data and the forcing
as in \eqref{eq:end-shell-flat}.

\begin{prop}\label{prop:graph-flux}
For any real data $\Phi\in\mh^1$ and any real-valued
$F\in L^{\mu',2}B^\gamma_{\nu',1}$, 
the solution
$w=w[\Phi,F]$ satisfies
\begin{equation}\label{eq:end-shell-graph}
  \sup_{\fh}\|V_\fh(w)\|_2
  \lesssim \|\Phi\|_{\mh^1}
  +\|F\|_{L^{\mu',2}B^\gamma_{\nu',1}}.
\end{equation}
For general $\Phi$ and $F$, 
the trace $V_\fh(w)$ is defined
as the $L^2$ limit obtained by smooth approximation
of $\Phi$ and $F$ in their respective spaces.
\end{prop}

\begin{proof}
First assume that both components of $\Phi$ 
and the forcing $F$ are
smooth and compactly supported. 
Constant heights are covered by
\eqref{eq:end-shell-flat}. 
If $\fh\le 0$, 
time reflection replaces $\fh$ by $-\fh\ge 0$.
It changes the sign of the initial
velocity and of the second component of $V_\fh$, 
and replaces $F(t,x)$ by $F(-t,x)$. 
All the relevant norms are preserved. 
We may therefore
assume that $0\le\fh\le T_0$.

\smallskip\noindent
\emph{(Step 1: Energy identity on the graph)}
Multiplying the equation by $w_t$ gives
\[
 \Pt e_w-\operatorname{div}_x J=Fw_t,\quad
 e_w=\frac{1}{2}(|w_t|^2+|\nabla_x w|^2+|w|^2) \quad\text{and}\quad J=w_t\nabla_x w.
\]
By the chain rule at the variable upper endpoint, 
we have almost everywhere
\[
 \operatorname{div}_x\int_0^{\fh(x)}J(\tp,x)\,d\tp
 =\int_0^{\fh(x)}\operatorname{div}_x J(\tp,x)\,d\tp
    +J(\fh(x),x)\cdot\nabla\fh(x).
\]
By finite propagation speed on $[0,T_0]$, 
the vector field
$K(x)=\int_0^{\fh(x)}J(\tp,x)\,d\tp$ 
is supported inside some ball $B$. 
We see from 
the divergence theorem that 
$\int_{\R^3}\operatorname{div}K\,dx=\int_{\partial B}K\cdot n\,dS=0$,
since $K$ vanishes near $\partial B$.
Write 
\[
\Omega=\{(\tp,x):0<\tp<\fh(x)\}
\quad\text{and}\quad 
E_w(t)=\int e_w(t,x)\,dx.
\]
By integrating the local identity and completing the square, 
we have 
\begin{align*}
 E_w(0)+\iint_\Omega Fw_t\,dx\,d\tp
 &=\int_{\R^3}[e_w+J\cdot\nabla\fh]_{t=\fh(x)}\,dx
 =\frac{1}{2}\|V_\fh(w)\|_2^2.
\end{align*}
Indeed, 
$2(e_w+J\cdot\nabla\fh)$ equals
$|\nabla_x w+w_t\nabla\fh|^2+(1-|\nabla\fh|^2)|w_t|^2+|w|^2$.

\smallskip\noindent
\emph{(Step 2: Reduction to a horizontal slice)}
Set $F_\fh=\one_\Omega F$ and $z=w[\Phi,F_\fh]$.
If $(t,x)\in\Omega$, 
every point $(\tp,y)$ in its backward light cone
with $0<\tp\le t$ satisfies
\[
 \tp\le t-|x-y|<\fh(x)-|x-y|\le\fh(y).
\]
Thus the two forcings $F$ and $F_\fh$ agree 
in the part of the cone above the initial slice. 
Since the initial data agree, 
finite propagation speed gives
$z=w$ in $\Omega$, 
and $z_t=w_t$ there almost everywhere.
The truncated forcing $F_\fh$ belongs to $L^1([0,T_0];L^2)$, 
for which 
the ordinary energy identity follows by approximation in that norm.
Consequently
\[
 E_z(T_0)=E_z(0)+\int_0^{T_0}\!\!\int_{\R^3} F_\fh z_t\,dx\,d\tp
         =E_w(0)+\iint_\Omega Fw_t\,dx\,d\tp
         =\frac{1}{2}\|V_\fh(w)\|_2^2.
\]

\smallskip\noindent
\emph{(Step 3: Estimate for the truncated forcing)}
For any $\tp\in(0,T_0)$, the spatial section of $\Omega$ is given by
$\sqrt{\rho^2+|x|^2}>\tp-\tau$. 
It is all of $\R^3$ if $\tp-\tau<\rho$,
and otherwise the exterior of the closed ball of radius
$\sqrt{(\tp-\tau)^2-\rho^2}$. The possible omission of the origin
has no effect on the norms. 
Put $b=\nu'$. 
Since $0<\gamma<1/b$ and
the unit ball meets each line in at most one interval, 
we see from 
\cite[Lemma 21]{RafeiroSamko2009} that 
$\|\one_{B_1}v\|_{\dot H_b^\gamma}\lesssim\|v\|_{\dot H_b^\gamma}$,
where 
$\|v\|_{\dot H_b^\gamma}=\|(-\Delta)^{\gamma/2}v\|_b$.
Translation and dilation give the same bound for any ball 
with the same constant. 
By adding the $L^b$ estimate and using $\one_{B^c}=1-\one_B$, 
we obtain 
\begin{equation*}
 \|\one_{B^c}v\|_{H_b^\gamma}
 \lesssim\|v\|_{H_b^\gamma}\lesssim\|v\|_{B^\gamma_{b,1}} .
\end{equation*}
Taking the time Lorentz norm, 
we have 
$
\|F_\fh\|_{L^{\mu',2}H^\gamma_b}
 \lesssim\|F\|_{L^{\mu',2}B^\gamma_{b,1}}
$.
It follows from 
Step 2 and the energy estimate 
of Proposition \ref{prop:St:Lorentz} that 
\eqref{eq:end-shell-graph} holds for smooth inputs.

\smallskip\noindent
\emph{(Step 4: Approximation argument)}
Fix real data $\Phi\in\mh^1$ and 
a real-valued function
$F\in L^{\mu',2}B^\gamma_{\nu',1}$.
Choose real-valued smooth compactly supported approximations
$\Phi_n$ and $F_n$ 
such that
\[
  \Phi_n\to\Phi \quad\text{in }\mh^1
 \quad\text{and}\quad
  F_n\to F \quad\text{in }L^{\mu',2}B^\gamma_{\nu',1}
  \quad\text{as }n\to\infty.
\]
Put $w_n=w[\Phi_n,F_n]$.
By linearity,
we have 
\[
V_{\fh}(w_n)-V_{\fh}(w_m)
=
V_{\fh}\braa{
w[\Phi_n-\Phi_m,F_n-F_m]
}.
\]
Applying the estimate for smooth data to 
$w[\Phi_n-\Phi_m,F_n-F_m]$, 
we obtain 
\[
  \sup_{\fh}\|V_{\fh}(w_n)-V_{\fh}(w_m)\|_2
  \lesssim
  \|\Phi_n-\Phi_m\|_{\mh^1}
  +\|F_n-F_m\|_{L^{\mu',2}B^\gamma_{\nu',1}}.
\]
Since the right-hand side tends to zero as $n,m\to\infty$,
we may define $V_{\fh}(w)$ as the $L^2$ limit of $V_{\fh}(w_n)$
for any $\fh$ in the family.
Applying the same estimate to the difference of two approximating
sequences shows that this limit is independent of the approximation.
For any fixed $\fh$, 
passing to the limit as $n\to\infty$
in the estimate for $V_{\fh}(w_n)$
and subsequently taking the supremum over $\fh$
yield \eqref{eq:end-shell-graph}.
\end{proof}

\begin{rem}\label{rem:graph-restriction}
If $w$ is smooth,
the last component of $V_{\fh}(w)$
agrees with $w(\fh(\cdot),\cdot)$.
Indeed, let $w_n$ be as in Step 4 of the proof of
Proposition \ref{prop:graph-flux}.
Choosing $T_0>0$ such that $|\fh|\le T_0$,
we have
\begin{align*}
 &\|w_n(\fh(\cdot),\cdot)-w(\fh(\cdot),\cdot)\|_2
 \le \|w_n(0)-w(0)\|_2
 +\int_{-T_0}^{T_0}\|\Pt(w_n-w)(\tp)\|_2\,d\tp
 \to 0
\end{align*}
by \eqref{eq:end-shell-flat}.
\end{rem}

\subsection{Localization in the exterior region}
Fix a non-negative and nondecreasing function 
$\varphi\in C^\infty(\R)$
such that $\varphi(z)=0$ 
for $z\le 0$ and $\varphi(z)=z$ for $z\ge 1$.
Define the weight function
$\w(t,x)=1+\varphi(\bra{x}-\bra{t})$
for $(t,x)\in\R\times\R^3$.
Then $\w(t,x)=1$ for $|x|\le |t|$, 
and
$\w(t,x)\sim 1+(|x|-|t|)_+$ on $\R\times\R^3$. 
For a space-time function $F$ and $y\in\R^3$,  
we define the spatial forward difference operator
$\varDelta_y$ by
\[
  \varDelta_y F(t,x)=F(t,x+y)-F(t,x)
\]
and set 
\[
  A_\delta(F)
  =\| F\|_{Y'}
  +\sup_{0<|y|\le 1}|y|^{-\delta}\|\varDelta_y F\|_{Y'}.
\]
For any family $(F_R)_{R=1,2,4,\cdots}$ of space-time functions,
the following estimate holds
whenever the right-hand side is finite:
\begin{align}
  \left(\sum_R
    \|F_R\|_{L^{\mu',2}B^\gamma_{\nu',1}}^2
  \right)^{1/2}
  \lesssim \|(F_R)_R\|_{\ell^2(Y')} 
  +
  \sup_{0<|y|\le 1}|y|^{-\delta}
  \|(\varDelta_y F_R)_R\|_{\ell^2(Y')}.
  \label{eq:family-besov}
\end{align}
Indeed, 
by the definition of the Besov norm,
\begin{align*}
  \left(\sum_R
    \|F_R\|_{L^{\mu',2}B^\gamma_{\nu',1}}^2
  \right)^{1/2}
  &=
  \left(\sum_R
    \left\|\sum_N N^\gamma\|P_N F_R(t)\|_{\nu'}
    \right\|_{L_t^{\mu',2}}^2
  \right)^{1/2} \\
  &\lesssim
  \left(\sum_R
    \left(\sum_N N^\gamma\|P_N F_R\|_{Y'}\right)^2
  \right)^{1/2} 
   \le
  \sum_N N^\gamma\|(P_N F_R)_R\|_{\ell^2(Y')}.
\end{align*}
Here we used the triangle inequality first 
in an equivalent Banach norm 
on $L_t^{\mu',2}$ and then in $\ell^2$ over $R$.
Let $A$ denote the right-hand side of \eqref{eq:family-besov}
without the implicit constant. 
Since $P_1$ has an integrable kernel,
\[
  \|(P_1F_R)_R\|_{\ell^2(Y')}
  \lesssim \|(F_R)_R\|_{\ell^2(Y')}
  \le A.
\]
For $N=2^j\ge 2$, 
the symbol $\psi_j$ vanishes at the origin.
Hence the convolution kernel $k_N(y)=N^3k(Ny)$ of $P_N$
has integral zero, 
where $k\in\Sc$ is independent of $N$.
It follows that
\[
  P_NF_R(t,x)
  =\int_{\R^3}k_N(y)
    \bigl(F_R(t,x-y)-F_R(t,x)\bigr)\,dy
  =\int_{\R^3}k_N(y)\varDelta_{-y}F_R(t,x)\,dy.
\]
For any $y$ with $0<|y|\le 1$, the definition of $A$ gives
$\|(\varDelta_{-y}F_R)_R\|_{\ell^2(Y')}\le A|y|^\delta$.
For $|y|>1$, spatial translation invariance gives
$\|(\varDelta_{-y}F_R)_R\|_{\ell^2(Y')}\lesssim A$.
Thus, 
by Minkowski's inequality and the change of variables $z=Ny$,
we obtain 
\begin{align*}
  \|(P_NF_R)_R\|_{\ell^2(Y')}
  &\lesssim
  \int_{\R^3}|k_N(y)|
    \|(\varDelta_{-y}F_R)_R\|_{\ell^2(Y')}\,dy \\
  &\lesssim
  A\int_{\R^3}|k_N(y)|\,|y|^\delta\,dy 
  = A N^{-\delta}\int_{\R^3}|k(z)|\,|z|^\delta\,dz
  \lesssim A N^{-\delta}.
\end{align*}
Combining the low- and high-frequency bounds, 
we obtain
\[
  \sum_N N^\gamma\|(P_NF_R)_R\|_{\ell^2(Y')}
  \lesssim A\left(1+\sum_{j=1}^\infty
    2^{-j(\delta-\gamma)}\right)
  \lesssim A,
\]
since $\gamma<\delta$. 
This proves \eqref{eq:family-besov}.

Fix a family $(\eta_R)_R$ of non-negative
functions in $C_c^\infty(\R)$ such that
\[
  \sum_R \eta_R(z)=1 \quad (z\ge 1),
  \quad
  \supp\eta_1\subset[0,2]
 \quad\text{and}\quad
  \supp\eta_R\subset[R/2,2R] \quad (R>1),
\]
and $\|\eta_R'\|_\infty\lesssim R^{-1}$ for all $R$.

\begin{prop}\label{prop:exterior-source}
For any $m=0,1,2$ and measurable function $F=F(t,x)$, 
we have 
\begin{equation}\label{eq:end-shell-source}
\braa{
\sum_R \nr{
R^m\eta_R(\w)F
}_{L^{\mu',2}B^\gamma_{\nu',1}}^2
}^{1/2}
 \lesssim A_{\delta}(\w^m F).
\end{equation}
\end{prop}

\begin{proof}
Put $G=\w^m F$ and $a_R=R^m\w^{-m}\eta_R(\w)$. 
On the support of $\eta_R(\w)$,
we have $\w\sim R$ even for $R=1$.
Since the supports of $\eta_R(\w)$ have bounded overlap,
$|\nabla_x\w|\lesssim 1$ and
$\|\eta_R'\|_\infty\lesssim R^{-1}$,
we have
\[
  \|(a_R)_R\|_{\ell^2}
  +\|(\nabla_x a_R)_R\|_{\ell^2}
  \lesssim 1
\]
uniformly in $(t,x)$.
By integrating the latter bound along the line segment
from $x$ to $x+y$,
we obtain
$\|(\varDelta_y a_R)_R\|_{\ell^2}\lesssim|y|$.
It follows that
\[
 \|(a_R G)_R\|_{\ell^2}\lesssim|G|
 \quad\text{and}\quad
 \|(\varDelta_y(a_R G))_R\|_{\ell^2}\lesssim
 |\varDelta_y G|+|y|\,|G|,
\]
where we used the product rule for differences
in the second estimate.

Let $I$ be a finite set of dyadic scales.
We see from 
\eqref{eq:square-Y-dual} and 
the first pointwise estimate above 
that 
\[
  \|(a_R G)_{R\in I}\|_{\ell^2(Y')}
  \lesssim
  \nr{ 
  \nr{(a_R G)_{R\in I}}_{\ell^2}
  }_{Y'}
  \lesssim \|G\|_{Y'}.
\]
Similarly, 
for any $y$ with $0<|y|\le 1$,
applying \eqref{eq:square-Y-dual} and using
the second pointwise estimate above, 
we obtain
\[
  \|(\varDelta_y(a_R G))_{R\in I}\|_{\ell^2(Y')}
  \lesssim
  \nr{
  \nr{(\varDelta_y(a_R G))_{R\in I}
  }_{\ell^2}
  }_{Y'}
  \lesssim \|\varDelta_y G\|_{Y'}+|y|\|G\|_{Y'}.
\]
Multiplying by $|y|^{-\delta}$,
using $|y|^{1-\delta}\le 1$ and taking the supremum
over $0<|y|\le 1$, 
we have
\[
  \sup_{0<|y|\le 1}|y|^{-\delta}
  \|(\varDelta_y(a_R G))_{R\in I}\|_{\ell^2(Y')}
  \lesssim A_\delta(G).
\]
Together with the bound for $(a_R G)_{R\in I}$, 
Estimate \eqref{eq:family-besov} implies that 
\[
  \left(\sum_{R\in I}
    \|R^m\eta_R(\w)F\|_{L^{\mu',2}B^\gamma_{\nu',1}}^2
  \right)^{1/2}
  \lesssim A_\delta(\w^mF).
\]
Taking $I=\{2^j:0\le j\le J\}$ and letting
$J\to\infty$, 
we obtain \eqref{eq:end-shell-source}
by monotone convergence.
\end{proof}

\begin{prop}\label{prop:weighted-linear}
Let $m=0,1,2$.
Let $\Phi={}^t(f,g)$ and set
$w=w[\Phi,F]$.
Then the following estimates hold whenever their respective
right-hand sides are finite:
\begin{align}\label{core:ret}
  \nr{\w^m w}_Y
  &\lesssim
  \nr{\bra{x}^m\Phi}_{\mh^{2/3}}
  +\nr{\w^m F}_{Y'}
\end{align}
and
\begin{equation}\label{core:flux}
  \sup_{\fh}
  \nr{\w(\fh(\cdot),\cdot)^m V_{\fh}(w)}_2
  \lesssim
  \nr{\bra{x}^m(f,\nabla_x f,g)}_2
  +A_\delta(\w^m F).
\end{equation}
Here the supremum is taken over the same family of graphs
as in Proposition \ref{prop:graph-flux}.
\end{prop}

\begin{proof}
\smallskip\noindent
\emph{(Step 1: Unweighted estimates)}
We consider the case $m=0$. 
By duality in the full-frequency adjoint estimate of
Proposition \ref{prop:St:Lorentz}, 
we have 
$\|e^{\pm it\omega}f\|_Y\lesssim\|f\|_{H^\gamma}$, 
which implies that 
$
\|w[\Phi]\|_Y\lesssim\|\Phi\|_{\mh^\gamma}
\lesssim\|\Phi\|_{\mh^{2/3}}
$. 
Combining this with the Duhamel estimate
in the same proposition,
we obtain \eqref{core:ret}. 
We see from 
Proposition \ref{prop:graph-flux}
and the one-term case of \eqref{eq:family-besov} 
that \eqref{core:flux} holds.

\smallskip\noindent
\emph{(Step 2: Localization of the initial data)}
We now fix $m\in\{1,2\}$. 
For any dyadic $M=1,2,4,\ldots$, 
set
\[
  \Phi_M=\eta_M(\w(0,\cdot))\Phi,
  \quad F_M=\eta_M(\w)F
 \quad\text{and}\quad w_M=w[\Phi_M,F_M].
\]
We first estimate the localized initial data. 
Put
\[
  a_M(x)=M^m\bra{x}^{-m}\eta_M(\w(0,x)),
\]
so that $M^m\Phi_M=a_M\bra{x}^m\Phi$.
Since $\w(0,x)\sim\bra{x}$, 
we have $\bra{x}\sim M$ on
the support of $a_M$. 
These supports have bounded overlap.
Moreover, 
$\nr{\eta_M'}_\infty\lesssim M^{-1}$ and
$\nabla_x\w(0,\cdot)$ is bounded. 
Hence we have 
\[
  \sup_{x\in\R^3}
  \sum_M\braa{ |a_M(x)|^2+|\nabla a_M(x)|^2} 
  \lesssim 1.
\]
By this bound, 
the product rule and
the Cauchy--Schwarz inequality,
the mappings
\[
  v\mapsto(a_M v)_M 
  \quad\text{and}\quad 
  (v_M)_M\mapsto\sum_M a_M v_M
\]
are bounded from $H^k$ to $\ell^2(H^k)$ 
and from $\ell^2(H^k)$ to $H^k$, 
respectively, 
for $k=0,1$.
By complex interpolation, 
we obtain the first bound
for $k=2/3$ and the second for $k=1/3$.
Since the two maps are adjoint under the $L^2$ pairing,
the latter bound gives the first one for $k=-1/3$ by duality.
Applying these bounds to the two components of $\bra{x}^m\Phi$,
we obtain
\[
  \left(\sum_M M^{2m}\nr{\Phi_M}_X^2\right)^{1/2}
  \lesssim \nr{\bra{x}^m\Phi}_X,
  \quad X=\mh^{2/3},\ \mh^1.
\]

\smallskip\noindent
\emph{(Step 3: Finite propagation and support on the graph)}
We first show that
\[
  \supp w_M
  \subset\{(t,x):\w(t,x)\le C_0M\}
\]
for some $C_0>0$ independent of $M$.
To this end, 
we examine the supports of
$\Phi_M$ and $F_M$.
Since $\w(\tp,y)\sim 1+(|y|-|\tp|)_+$ and
$\w\le 2M$ on the support of $\eta_M(\w)$,
we have
\[
  \supp\Phi_M\subset\{y:|y|\le CM\}
  \quad\text{and}\quad
  \supp F_M(\tp,\cdot)\subset\{y:|y|\le|\tp|+CM\}
\]
for some $C$ independent of $M$, 
with the second inclusion
holding for almost every $\tp\in\R$.
By finite propagation speed, 
$w[\Phi_M](t)$ is supported
in the ball of radius $|t|+CM$ centered at the origin.
For the Duhamel term,
the integrand
$\oi\sin((t-\tp)\omega)F_M(\tp)$
is supported in the ball of radius
\[
  |\tp|+CM+|t-\tp|=|t|+CM,
\]
since $\tp$ lies between $0$ and $t$.
Thus
\[
  \supp w_M
  \subset\{(t,x):|x|\le |t|+CM\}
  \subset\{(t,x):\w(t,x)\le C_0M\},
\]
where the last inclusion follows from
$\w(t,x)\lesssim 1+(|x|-|t|)_+$ and $M\ge 1$.

For smooth compactly supported $\Phi_M$ and $F_M$, 
the corresponding solution $w_M$ and its first derivatives vanish
on the open set $\{\w>C_0M\}$. 
Hence, 
for any $\fh$,
\[
  V_\fh(w_M)(x)=0
  \quad\text{for almost every $x$ such that }
  \w(\fh(x),x)>C_0M.
\]

For general inputs in the flux estimate, 
we prove this
by smooth approximation. 
For fixed $M$, 
set
\[
  q_M(t,x)=\sum_{R\le 4M}\eta_R(\w(t,x)).
\]
Suppose that $\w(t,x)\le 2M$.
If $R>4M$, then $\w(t,x)<R/2$
and hence $\eta_R(\w(t,x))=0$.
Since $\w(t,x)\ge 1$,
we obtain
\[
  q_M(t,x)=\sum_{R\le 4M}\eta_R(\w(t,x))
          =\sum_R\eta_R(\w(t,x))=1.
\]
Hence we see that  
\[
  q_M(0,\cdot)\Phi_M=\Phi_M
  \quad\text{and}\quad
  q_M F_M=F_M.
\]
Also, 
we have 
$0\le q_M\le 1$ and $\supp q_M\subset\{\w\le 8M\}$. 
Note that 
the gradient of $q_M$ vanishes on $\{ \w<2M \}$.
On $\{ \w \ge 2M \}$, 
only scales $M\le R\le 4M$ can contribute
to the gradient, 
so we obtain 
\[
  |\nabla_x q_M|
  \le |\nabla_x\w|\sum_{M\le R\le 4M}\|\eta_R'\|_\infty
  \lesssim M^{-1}.
\]
By the product rule,
multiplication by $q_M(0,\cdot)$
is bounded on $\mh^1$ uniformly in $M$.

To see that multiplication by $q_M$ is also bounded on
$L^{\mu',2}B^\gamma_{\nu',1}$, 
write
\[
  \varDelta_y(q_M G)(t,x)
  =q_M(t,x+y)\varDelta_y G(t,x)
   +\varDelta_y q_M(t,x)\,G(t,x).
\]
For any $y$ with $0<|y|\le 1$, 
the bounds on $q_M$ and $\nabla_x q_M$ give
\begin{equation}\label{eq:qM-product-difference}
  \|\varDelta_y(q_M G)(t)\|_{\nu'}
  \lesssim
  \|\varDelta_y G(t)\|_{\nu'}
  +M^{-1}|y|\,\|G(t)\|_{\nu'}.
\end{equation}
Since $0<\gamma<1$, 
the first-difference characterization of
$B^\gamma_{\nu',1}$ 
(see, e.g., \cite[Section 2.5.12, Theorem 1]{Triebel1983})
implies that 
\begin{align*}
  \|q_M G(t)\|_{B^\gamma_{\nu',1}}
  &\lesssim \|q_M G(t)\|_{\nu'}
  +\int_{0<|y|\le 1}
    \frac{\|\varDelta_y(q_M G)(t)\|_{\nu'}}
         {|y|^{3+\gamma}}\,dy.
\end{align*}
Using $\|q_M\|_\infty\le 1$ in the first term and
\eqref{eq:qM-product-difference} in the integral, 
we obtain
\begin{align*}
  \|q_M G(t)\|_{B^\gamma_{\nu',1}}
  &\lesssim
  \|G(t)\|_{\nu'}
  +\int_{0<|y|\le 1}
    \frac{\|\varDelta_y G(t)\|_{\nu'}}{|y|^{3+\gamma}}\,dy 
  +M^{-1}\|G(t)\|_{\nu'}
   \int_{0<|y|\le 1}\frac{|y|}{|y|^{3+\gamma}}\,dy
  \\
  &\lesssim 
  \|G(t)\|_{B^\gamma_{\nu',1}}
\end{align*}
uniformly in $t$ and $M$. 
Taking the time Lorentz norm gives the desired
multiplier bound.

Choose smooth compactly supported approximations
$\Psi_n\to\Phi_M$ in $\mh^1$ and
$G_n\to F_M$ in $L^{\mu',2}B^\gamma_{\nu',1}$, and set
\[
  w_{M,n}=w[q_M(0,\cdot)\Psi_n,q_M G_n].
\]
Since multiplication by the cutoffs fixes $\Phi_M$ and $F_M$,
Proposition \ref{prop:graph-flux} and the multiplier bounds give
\begin{align*}
  \sup_\fh\|V_\fh(w_{M,n})-V_\fh(w_M)\|_2
  &\lesssim
    \|q_M(0,\cdot)(\Psi_n-\Phi_M)\|_{\mh^1}
    +\|q_M(G_n-F_M)\|_{L^{\mu',2}B^\gamma_{\nu',1}}\\
  &\lesssim
    \|\Psi_n-\Phi_M\|_{\mh^1}
    +\|G_n-F_M\|_{L^{\mu',2}B^\gamma_{\nu',1}}
    \to 0 
    \quad\text{as $n\to\infty$.}
\end{align*}
The approximating initial data $q_M(0,\cdot)\Psi_n$
and forcing $q_M G_n$
are supported in $\{\w(0,\cdot)\le 8M\}$
and $\{\w\le 8M\}$, 
respectively.
Applying the same finite propagation argument with $8M$ in place
of $2M$ and enlarging $C_0$ independently of $M$ and $n$, 
we get
\[
  \supp w_{M,n}\subset\{(t,x):\w(t,x)\le C_0M\}.
\]

For any fixed $\fh$, put
\[
  E_{M,\fh}=\{x\in\R^3:\w(\fh(x),x)>C_0M\}.
\]
As before, 
for $x\in E_{M,\fh}$,
the smooth solution $w_{M,n}$ vanishes
in a neighborhood of $(\fh(x),x)$,
so
$\one_{E_{M,\fh}}V_\fh(w_{M,n})=0$ almost everywhere.
Hence
\[
  \|\one_{E_{M,\fh}}V_\fh(w_M)\|_2
  \le \|V_\fh(w_M)-V_\fh(w_{M,n})\|_2
  \to 0.
\]
Thus $V_\fh(w_M)$ vanishes almost everywhere on $E_{M,\fh}$.

\smallskip\noindent
\emph{(Step 4: Weighted estimates for finite sums)}
We first record a pointwise estimate 
that applies to both outputs.
For the space-time estimate \eqref{core:ret}, 
fix $(t,x)$ and put
\[
  d=\w(t,x) \quad\text{and}\quad U_M=w_M(t,x).
\]
For the flux estimate \eqref{core:flux}, 
fix $\fh$ and $x$, 
and put
\[
  d=\w(\fh(x),x) \quad\text{and}\quad U_M=V_{\fh}(w_M)(x).
\]
By Step 3, 
in both cases $U_M=0$ almost everywhere on
$\{d>C_0M\}$. 
Thus only the scales $M\ge d/C_0$ can contribute.

Let $I$ be a finite set of dyadic scales. 
Writing
$d^m=(d/M)^m M^m$ for the contributing scales 
and applying Cauchy--Schwarz, 
we obtain
\begin{align*}
  d^m\left|\sum_{M\in I}U_M\right|
  &\le
  \sum_{\substack{M\in I\\M\ge d/C_0}}
    (d/M)^m M^m|U_M| 
  \le
  \left(\sum_{M\ge d/C_0}(d/M)^{2m}\right)^{1/2}
  \left(\sum_{M\in I}M^{2m}|U_M|^2\right)^{1/2}.
\end{align*}
To bound the first factor, 
let $M_0$ be the smallest dyadic
scale in $\{1,2,4,\ldots\}$ satisfying $M_0\ge d/C_0$.
Since $d/M_0\le C_0$ and $m>0$, 
we have
\[
  \sum_{M\ge d/C_0}(d/M)^{2m}
  =(d/M_0)^{2m}\sum_{j=0}^\infty 2^{-2mj}
  \lesssim 1
\]
uniformly in $d$, 
which implies that 
\begin{equation}\label{eq:weighted-linear-pointwise}
  d^m\left|\sum_{M\in I}U_M\right|
  \lesssim
  \left(\sum_{M\in I}M^{2m}|U_M|^2\right)^{1/2}.
\end{equation}

We now prove the space-time estimate. 
Applying 
\eqref{eq:weighted-linear-pointwise} with $U_M=w_M(t,x)$,
taking the $Y$ norm, and using \eqref{eq:square-Y}, we obtain
\begin{align*}
  \left\|\w^m\sum_{M\in I}w_M\right\|_Y
  &\lesssim
  \left\|\left(\sum_{M\in I}M^{2m}|w_M|^2\right)^{1/2}\right\|_Y 
  \lesssim
  \left(\sum_{M\in I}M^{2m}\|w_M\|_Y^2\right)^{1/2}.
\end{align*}
Since $w_M=w[\Phi_M,F_M]$,
the unweighted estimate in Step 1 gives
\[
  \|w_M\|_Y
  \lesssim \|\Phi_M\|_{\mh^{2/3}}+\|F_M\|_{Y'}.
\]
Thus it suffices to bound the weighted square sums
of $\Phi_M$ and $F_M$.
By Step 2, 
we have 
\[
  \left(\sum_M M^{2m}\|\Phi_M\|_{\mh^{2/3}}^2\right)^{1/2}
  \lesssim \|\bra{x}^m\Phi\|_{\mh^{2/3}}.
\]
For the forcing $F_M$, 
recall that $F_M=\eta_M(\w)F$.
At any point $(t,x)$, 
only a bounded number of the cutoffs
$\eta_M(\w(t,x))$ are nonzero, 
and $M\sim\w(t,x)$ for those scales.
Hence we obtain 
\[
  \left(\sum_M M^{2m}|F_M(t,x)|^2\right)^{1/2}
  \lesssim \w(t,x)^m|F(t,x)|.
\]
Applying \eqref{eq:square-Y-dual} to finite subfamilies and passing
to the limit, 
we obtain
\[
  \left(\sum_M M^{2m}\|F_M\|_{Y'}^2\right)^{1/2}
  \lesssim
  \left\|\left(\sum_M M^{2m}|F_M|^2\right)^{1/2}\right\|_{Y'}
  \lesssim \|\w^m F\|_{Y'}.
\]
Combining these bounds gives
\begin{align}\label{finite-sum-estimate}
  \left\|\w^m\sum_{M\in I}w_M\right\|_Y
  \lesssim
  \|\bra{x}^m\Phi\|_{\mh^{2/3}}+\|\w^mF\|_{Y'},
\end{align}
uniformly in $I$.

We next prove the flux estimate. 
Fix $\fh$ and write
$d(x)=\w(\fh(x),x)$. Applying \eqref{eq:weighted-linear-pointwise}
to the vectors $U_M=V_{\fh}(w_M)(x)$, 
squaring, and integrating in $x$, 
we obtain
\begin{align*}
  \left\|d^m\sum_{M\in I}V_{\fh}(w_M)\right\|_2^2
  &\lesssim
  \int_{\R^3}\sum_{M\in I}M^{2m}|V_{\fh}(w_M)(x)|^2\,dx 
  =\sum_{M\in I}M^{2m}\|V_{\fh}(w_M)\|_2^2.
\end{align*}
By Proposition \ref{prop:graph-flux}
and the triangle inequality in $\ell^2$, 
we have
\begin{align*}
  &\left(\sum_{M\in I}M^{2m}
    \|V_{\fh}(w_M)\|_2^2\right)^{1/2}
  \lesssim
  \left(\sum_{M\in I}M^{2m}\|\Phi_M\|_{\mh^1}^2\right)^{1/2}
  +
  \left(\sum_{M\in I}M^{2m}
    \|F_M\|_{L^{\mu',2}B^\gamma_{\nu',1}}^2\right)^{1/2}.
\end{align*}
For the data term, 
Step 2 gives
\[
  \left(\sum_M M^{2m}\|\Phi_M\|_{\mh^1}^2\right)^{1/2}
  \lesssim \|\bra{x}^m\Phi\|_{\mh^1}
  \lesssim \|\bra{x}^m(f,\nabla_x f,g)\|_2.
\]
For the forcing term, 
by Proposition \ref{prop:exterior-source}, 
we have 
\[
  \left(\sum_M M^{2m}
    \|F_M\|_{L^{\mu',2}B^\gamma_{\nu',1}}^2\right)^{1/2}
  \lesssim A_\delta(\w^mF).
\]
It follows that
\[
  \left\|d^m\sum_{M\in I}V_{\fh}(w_M)\right\|_2
  \lesssim
  \|\bra{x}^m(f,\nabla_x f,g)\|_2+A_\delta(\w^mF),
\]
uniformly in $I$ and $\fh$.

\smallskip\noindent
\emph{(Step 5: Passage to the limit)}
It remains to pass from finite sums to the full solution.
For \eqref{core:ret}, 
take 
\[
  (X_0,X_1)=(\mh^{2/3},Y'),
\]
and for \eqref{core:flux}, 
take
\[
  (X_0,X_1)=(\mh^1,L^{\mu',2}B^\gamma_{\nu',1}).
\]
By the weighted square-sum bounds in Step 4,
we have
\[
  \sum_M M^{2m}
  \bigl(\|\Phi_M\|_{X_0}^2+\|F_M\|_{X_1}^2\bigr)<\infty
\]
whenever the right-hand side of the corresponding estimate
is finite.
Since $m>0$ and $M$ is dyadic, 
$\sum_M M^{-2m}<\infty$.
It follows from the Cauchy--Schwarz inequality that 
\[
  \sum_M\|\Phi_M\|_{X_0}
  \le
  \left(\sum_M M^{-2m}\right)^{1/2}
  \left(\sum_M M^{2m}\|\Phi_M\|_{X_0}^2\right)^{1/2}
  <\infty,
\]
and similarly that $\sum_M\|F_M\|_{X_1}<\infty$.
Since $X_1$ admits an equivalent Banach norm,
both series converge absolutely in $X_0$ and $X_1$,
respectively.
Since the partition of unity is locally finite, 
we have
\[
  \sum_M \Phi_M
  =\left(\sum_M\eta_M(\w(0,\cdot))\right)\Phi=\Phi
  \quad\text{and}\quad 
  \sum_M F_M
  =\left(\sum_M\eta_M(\w)\right)F=F
\]
in the sense of distributions.
Thus the sums in $X_0$ and $X_1$ are $\Phi$ and $F$, 
respectively.
Hence, 
setting $I_J=\{2^j:0\le j\le J\}$, 
we obtain 
\[
  \Phi^{(J)}:=\sum_{M\in I_J}\Phi_M\to\Phi \quad\text{in }X_0
 \quad\text{and}\quad
  F^{(J)}:=\sum_{M\in I_J}F_M\to F \quad\text{in }X_1.
\]

Put $w^{(J)}=\sum_{M\in I_J}w_M$.
By linearity,
\[
  w^{(J)}-w=w[\Phi^{(J)}-\Phi,F^{(J)}-F].
\]
For \eqref{core:ret}, 
the unweighted estimate in Step 1 
implies that 
\[
  \|w^{(J)}-w\|_Y
  \lesssim
  \|\Phi^{(J)}-\Phi\|_{\mh^{2/3}}+\|F^{(J)}-F\|_{Y'}
  \to 0.
\]
For \eqref{core:flux}, 
Proposition \ref{prop:graph-flux} gives
\[
  \sup_{\fh}
  \|V_{\fh}(w^{(J)})-V_{\fh}(w)\|_2
  \lesssim
  \|\Phi^{(J)}-\Phi\|_{\mh^1}
  +\|F^{(J)}-F\|_{L^{\mu',2}B^\gamma_{\nu',1}}
  \to 0.
\]

To pass to the limit in the weighted estimates, 
fix $L>0$ and put
$W_L(t,x)=\w(t,x)^m \wedge L$.
Then we see that  
\[
  \|W_L(w^{(J)}-w)\|_Y
  \le L\|w^{(J)}-w\|_Y\to 0.
\]
Since $W_L\le\w^m$,
by applying \eqref{finite-sum-estimate} with $I=I_J$, 
we obtain 
\[
  \|W_L w^{(J)}\|_Y
  \le \|\w^m w^{(J)}\|_Y
  \lesssim
  \|\bra{x}^m\Phi\|_{\mh^{2/3}}+\|\w^m F\|_{Y'}
\]
uniformly in $J$ and $L$.
For fixed $L$,
letting $J\to\infty$, 
we have 
\[
  \|W_L w\|_Y
  \lesssim
  \|\bra{x}^m\Phi\|_{\mh^{2/3}}+\|\w^m F\|_{Y'}
\]
uniformly in $L$.
Since $W_L|w|\uparrow\w^m|w|$ as $L\to\infty$,
we obtain \eqref{core:ret} by the Fatou property of $Y$.

For the flux estimate, 
fix $\fh$ and put $d(x)=\w(\fh(x),x)$.
As above, we have
\[
  \| (d^m \wedge L) (V_{\fh}(w^{(J)})-V_{\fh}(w))\|_2
  \le L\|V_{\fh}(w^{(J)})-V_{\fh}(w)\|_2\to 0.
\]
Hence, letting $J\to\infty$, 
we obtain
\[
  \| (d^m \wedge L)V_{\fh}(w)\|_2
  \lesssim
  \|\bra{x}^m(f,\nabla_x f,g)\|_2+A_\delta(\w^mF)
\]
uniformly in $L$ and $\fh$.
Finally, 
letting $L\to\infty$ and using
the monotone convergence theorem,
we have
\[
  \|d^m V_{\fh}(w)\|_2
  \lesssim
  \|\bra{x}^m(f,\nabla_x f,g)\|_2+A_\delta(\w^mF).
\]
Taking the supremum over $\fh$, 
we obtain \eqref{core:flux}.
\end{proof}

\subsection{Approximate data and estimates for free solutions}
In this subsection, we establish weighted space-time
and fixed-time estimates for the free solutions
associated with the approximate data constructed in
Proposition \ref{prop:dyadic-approximation}.
We begin by introducing some notation.
We write $\partial_0=\partial_t$ 
and define the Lorentz boosts by
\[
  L_j=t\partial_j+x_j\partial_t, \quad j=1,2,3.
\]
Denote the seven vector fields
$\partial_0,\ldots,\partial_3,L_1,L_2,L_3$,
in this order, 
by $\mathcal{Z}_1,\ldots,\mathcal{Z}_7$.
For any finite sequence $\alpha=(i_1,\ldots,i_d)$
with entries in $\{1,\ldots,7\}$,
let $l(\alpha)=d$ denote its length
and set 
$\mathcal{Z}^\alpha=\mathcal{Z}_{i_1}\cdots \mathcal{Z}_{i_d}$.
Let $j(\alpha)$ denote the number of Lorentz boosts in this product.
For the empty sequence, 
set $l(\emptyset)=j(\emptyset)=0$
and $\mathcal{Z}^\emptyset=I$.
Define
\[
 H_Y(v)=\sum_{l(\alpha)\le 2}
 \|\w^{2-j(\alpha)}\mathcal{Z}^\alpha v\|_Y
 \quad\text{and}\quad
 M_{\R}(v)=\sup_{t\in\R}\bra t^h\|v(t)\|_{r(p)} .
\]
Let $\Phi_n,m_n,E$ be 
as in Proposition \ref{prop:dyadic-approximation} 
and put $w_n=w[\Phi_n]$ and $M_n=2^nm_n$.
For a sequence $(v_n)_{n\ge 0}$, 
we set $v_{-1}=0$ and write 
$\mathfrak{d}_n v=v_n-v_{n-1}$.

For real data $\Psi={}^t(f,g)$,
define
\[
  \mathcal J\Psi
  =\frac{\bra{\xi}\widehat f-i\widehat g}{2}.
\]
Clearly, $\Psi$ is uniquely determined by $\mathcal J\Psi$.
By Plancherel's theorem and the real-valuedness of $f$ and $g$,
we have, for any $k,b\in\R$,
\begin{equation}\label{eq:real-data-halfwave-norm}
  4\|\bra{\xi}^{k-1}\mathcal J\Psi\|_{H_\xi^b}^2
  =\|f\|_{H^{k,b}}^2+\|g\|_{H^{k-1,b}}^2.
\end{equation}

\begin{prop}\label{prop:construct:free-weighted}
For any $n\in \Z$ we have
\[
 H_Y(w_n)\lesssim M_n \quad\text{and}\quad
 \|\mathfrak{d}_n w\|_Y\lesssim m_n,
\]
and
\[
 M_{\R}(w_n)+
 \sup_{t\in\R,\ \rho\ge 4\bra t}\rho^h
   \|\one_{\{|x|>\rho \}}w_n(t)\|_{r(p)}\lesssim E.
\]
\end{prop}

\begin{proof}
Let $\Psi={}^t(f,g)$ with real-valued $f,g\in\mathcal S(\R^3)$.
For each of the seven vector fields $\mathcal{Z}$,
define $A_{\mathcal{Z}}\Psi=\D(\mathcal{Z}w[\Psi])(0)$.
Evaluating the fields at $t=0$
and using $\partial_t^2w=-\omega^2 w$, 
we find
\begin{align*}
 A_{\partial_t}\Psi&={}^t(g,-\omega^2f),\quad
 A_{\partial_j}\Psi={}^t(\partial_jf,\partial_jg) 
 \quad\text{and}\quad 
 A_{L_j}\Psi       ={}^t(x_jg,\partial_jf-x_j\omega^2 f).
\end{align*}
Taking Fourier transforms in the preceding identities
and using the definition of $\mathcal J$, 
we obtain
\[
 \mathcal J(A_{\partial_t}\Psi)=i\bra{\xi}\mathcal J\Psi,
 \quad
 \mathcal J(A_{\partial_j}\Psi)=i\xi_j\mathcal J\Psi
 \quad\text{and}\quad 
 \mathcal J(A_{L_j}\Psi)=-\bra{\xi}\partial_{\xi_j}(\mathcal J\Psi).
\]
We claim that for any $k\in\R$, 
$\alpha$ with $l(\alpha)\le 2$,
and $m\in\Z$ with $m+j(\alpha)\le 2$,
we have
\begin{equation}\label{eq:free-trace-weight}
 \|\D(\mathcal{Z}^\alpha w[\Psi])(0)\|_{\mh^{k,m}}
 \lesssim_k\|\Psi\|_{\mh^{k+l(\alpha),m+j(\alpha)}} .
\end{equation}
Indeed, 
we see from the product rule that 
$
\|\bra\xi^{k-1}a\|_{H_\xi^m}\sim_k
\sum_{|\lambda|\le m}\|\bra\xi^{k-1}\partial_\xi^\lambda a\|_2.
$
It follows from \eqref{eq:real-data-halfwave-norm} that 
\begin{align*}
 \|A_{\partial_t}\Psi\|_{\mh^{k,m}}+
 \sum_{j=1}^3\|A_{\partial_j}\Psi\|_{\mh^{k,m}}
 &\lesssim_k \|\Psi\|_{\mh^{k+1,m}}, \\
 \sum_{j=1}^3\|A_{L_j}\Psi\|_{\mh^{k,m}}
 &\lesssim_k \|\Psi\|_{\mh^{k+1,m+1}}.
\end{align*}
Since all seven vector fields commute with $\Pt^2-\Delta+1$, 
we have
\[
 \D(\mathcal{Z}^\alpha w[\Psi])(0)=A_{\mathcal{Z}_{i_1}}\cdots A_{\mathcal{Z}_{i_d}}\Psi.
\]
Applying the preceding estimates successively gives
\eqref{eq:free-trace-weight}.

The weighted norm equivalence
$\|\bra x^b f\|_{H^k}\sim_{b,k}\|f\|_{H^{k,b}}$
follows from \cite[Remark A.3]{DuchDybalskiJahandideh2025}.
Since $s_2=4-4/(3h)\ge 8/3$, 
we see from 
\eqref{eq:free-trace-weight} and
Proposition \ref{prop:dyadic-approximation} that 
\[
 \|\bra x^{2-j(\alpha)}\D(\mathcal{Z}^\alpha w_n)(0)\|_{\mh^{2/3}}
 \lesssim
 \nr{\Phi_n}_{\mh^{8/3,2}}
 \lesssim M_n .
\]
Applying \eqref{core:ret} with $m=2-j(\alpha)$
to the free solution $\mathcal{Z}^\alpha w_n$
and summing over $\alpha$, 
we obtain the desired bound on $H_Y(w_n)$.
For $n\ge 1$, \eqref{core:ret} with $m=0$ gives
\[
 \|\mathfrak{d}_n w\|_Y
 \lesssim\|\Phi_n-\Phi_{n-1}\|_{\mh^{2/3}}
 \lesssim m_n+m_{n-1}\lesssim m_n. 
\]
Here, 
we used $K(2t,\Phi)\le 2K(t,\Phi)$
in the last inequality.
For $n=0$, 
the same estimate follows from
$\|\Phi_0\|_{\mh^{s_2,2}}\le 2m_0$,
where $\Phi_0$ denotes the zeroth term
of the approximating sequence.
Propositions \ref{prop:critical-decay:free} 
and \ref{prop:dyadic-approximation}
give $M_\R(w_n)\lesssim\|\Phi_n\|_{\mh^{s,h}}\lesssim E$.

We record 
an exterior estimate that 
we will use with different weight exponents. 
Recall the cutoff $\chi$ introduced in Section 2 and put
$\zeta_\rho(x)=1-\chi(4x/\rho)$. 
Then $\zeta_\rho(x)=0$ for $|x|\le \rho/4$
and $\zeta_\rho(x)=1$ for $|x|\ge \rho/2$.
For any $k\le l$, $0\le b\le 2$, and $\rho\ge 1$, 
we have
\begin{equation}\label{eq:exterior-data-cutoff}
 \|\zeta_\rho f\|_{H^k}\lesssim_{k,l,b}\rho^{-b}\|f\|_{H^{l,b}}.
\end{equation}
Indeed, 
$\rho^b\zeta_\rho\bra{x}^{-b}$ 
and all its derivatives are bounded
uniformly in $\rho$. 
By its multiplier bound on $H^l$, 
the weighted norm
equivalence above, and the embedding $H^l\hookrightarrow H^k$, 
we obtain 
\begin{align*}
 \|\zeta_\rho f\|_{H^k}
 &\le\|\zeta_\rho f\|_{H^l}
 =\rho^{-b}\|(\rho^b\zeta_\rho\bra{x}^{-b})\bra{x}^b f\|_{H^l}
 \lesssim_{l,b} \rho^{-b}\|\bra{x}^b f\|_{H^l}
 \lesssim_{l,b} \rho^{-b}\|f\|_{H^{l,b}}.
\end{align*}

Assume that $|x|>\rho$ and $\rho\ge 4\bra{t}$. 
If $|x-y|\le |t|$, 
then
\[
 |y|\ge |x|-|x-y|>\rho-|t|\ge 3\rho/4.
\]
Thus $\zeta_\rho(y)=1$ whenever $|x-y|\le |t|$.
By finite propagation speed, 
we have
\[
 w[\Psi](t,x)=w[\zeta_\rho\Psi](t,x)\quad(|x|>\rho).
\]
Hence, 
by the boundedness of the free group,
the Sobolev embedding $H^h\hookrightarrow L^{r(p)}$,
and \eqref{eq:exterior-data-cutoff}, 
we obtain
\[
 \|\one_{\{|x|>\rho\}}w_n(t)\|_{r(p)}
 \le \|w[\zeta_\rho\Phi_n](t)\|_{r(p)}
 \lesssim \|\zeta_\rho\Phi_n\|_{\mh^h}
 \lesssim \rho^{-h}\|\Phi_n\|_{\mh^{s,h}}
 \lesssim \rho^{-h}E,
\]
where we used $s\ge h$.
This completes the proof.
\end{proof}

\subsection{Fixed-time decay from energy flux estimates}
In this subsection, 
we derive fixed-time decay estimates
from energy flux bounds on spacelike graphs.
The estimates are formulated for an arbitrary sequence
of smooth functions and do not require that these
functions satisfy any particular equation.

The main idea is to choose a suitable graph
through each observation point and apply
a Sobolev inequality on this graph.
We then combine the resulting pointwise estimates
with real interpolation to obtain the desired decay
in Lorentz spaces.

\begin{prop}\label{prop:core:pointwise}
Let $(v_n)_{n\in\Z}$ be a sequence of smooth functions
on $\R\times\R^3$ and set $z_n=\mathfrak{d}_n v$.
Let $(m_n)_{n\in\Z}$ be a sequence of nonnegative numbers
such that $M_n:=2^nm_n$ is nondecreasing in $n$.
Suppose that there exists $A>0$ such that
for any $n\in\Z$,
\[
 \sup_{\fh}\|V_{\fh}(z_n)\|_2\le A m_n
 \quad\text{and}\quad
 \sum_{l(\alpha)\le 2}\sup_{\fh}
 \|\w(\fh(\cdot),\cdot)^{2-j(\alpha)}
 V_{\fh}(\mathcal{Z}^\alpha v_n)\|_2
 \le A M_n,
\]
where $\fh$ ranges over the graphs
in Proposition \ref{prop:graph-flux}.
For any finite set $J\subset\Z$, define
\[
 E_J=\braa{\sum_{n\in J}2^{nh}m_n^2}^{1/2}
 \quad\text{and}\quad
 u_J=\omega^\delta\sum_{n\in J}z_n.
\]
Then the following assertions hold:
\begin{enumerate}[(1)]
  \item
For any $n\in\Z$, $t\in\R$, and $\rho\ge 4\bra{t}$,
we have
\[
 \|z_n(t)\|_{H^1}\lesssim A m_n
\]
and
\begin{align}
 \bra{t}^{3/2}\|z_n(t)\|_\infty
 &\lesssim A2^{3n/4}m_n,
 \label{eq:graph-pointwise-global}\\
 \rho^{3/2}\|\one_{\{|x|>\rho\}}z_n(t)\|_\infty
 &\lesssim A2^{3n/4}m_n.
 \label{eq:graph-pointwise-exterior}
\end{align} 
  \item 
For any finite set $J\subset\Z$, $t\in\R$,
$\rho\ge 4\bra{t}$, and dyadic $N\ge 1$,
we have
\[
 \bra{t}^h\|P_Nu_J(t)\|_{L^{r(p),2}}
 +\rho^h\|\one_{\{|x|>\rho\}}P_Nu_J(t)\|_{L^{r(p),2}}
 \lesssim A E_J N^{\delta-\kappa}.
\]
In particular,
\begin{equation}\label{eq:graph-full-sum}
 \bra{t}^h\|u_J(t)\|_{r(p)}
 +\rho^h\|\one_{\{|x|>\rho\}}u_J(t)\|_{r(p)}
 \lesssim A E_J.
\end{equation} 
  \item 
For any finite set $J\subset\Z$, we have
\[
 \sup_{t\in\R}\bra{t}^{h(\widetilde p)}
 \|u_J(t)\|_{2r(p)}
 \lesssim A\sum_{n\in J}2^{n(3/4+1/(4r(p)))}m_n.
\]
\end{enumerate}
\end{prop}

\begin{proof}
We prove (1) in Steps 1 and 2, (2) in Step 3, and (3) in Step 4.
First observe that
\begin{equation}\label{eq:graph-high-flux}
 \sum_{l(\alpha)\le 2}\sup_{\fh}
 \|\w(\fh(\cdot),\cdot)^{2-j(\alpha)}
 V_{\fh}(\mathcal{Z}^\alpha z_n)\|_2
 \le 2A M_n.
\end{equation}
Indeed, for $n\ge 1$ this follows from the triangle inequality
and $M_{n-1}\le M_n$, while $z_0=v_0$.

\smallskip\noindent
\emph{(Step 1: A graph through the observation point)}
Taking the constant graph $\fh\equiv t$, 
we have
\[
  \|z_n(t)\|_{H^1}^2
  \le \|z_n(t)\|_{H^1}^2+\|\Pt z_n(t)\|_2^2
  =\|V_{\fh}(z_n)\|_2^2
  \le A^2m_n^2,
\]
which proves the first estimate.
By time reflection we may assume $t\ge 0$,
since the hypotheses are invariant under time reflection.
Fix $(t,x)$ and put
\[
  D=t\vee\bra{x}
  \quad\text{and}\quad
  B=\{y\in\R^3:|x-y|\le D/4\}.
\]
Define $[u]_{\fh}(y)=u(\fh(y),y)$.  
We claim that there exists a graph $\fh$
with $\fh(x)=t$ such that
\begin{equation}\label{eq:local-graph-H2}
 \|[z_n]_{\fh}\|_{L^2(B)}
 +2^{-n}D^2\|\nabla_y^2[z_n]_{\fh}\|_{L^2(B)}
 \lesssim A m_n.
\end{equation}
The first term on the left-hand side of
\eqref{eq:local-graph-H2} is controlled by
the last component of $V_{\fh}(z_n)$.
To estimate the second term, it suffices to show that
\begin{equation}\label{eq:local-graph-second}
 D^2\|\nabla_y^2[z_n]_{\fh}\|_{L^2(B)}
 \lesssim AM_n,
\end{equation}
since $M_n=2^nm_n$.
We consider two cases.

If $t<D/2$, 
take $\fh\equiv t$.
Since $D=\bra{x}$ in this case, 
we have
$\bra y\ge\bra x-|x-y|\ge 3D/4$ on $B$, 
which implies that 
\[
  D/4\le\bra y-t
  \le 1+(|y|-t)_+
  \lesssim\w(t,y).
\]
Since $j(\alpha)=0$ for
$\mathcal{Z}^\alpha=\partial_i\partial_k$,
from \eqref{eq:graph-high-flux} we obtain 
\[
  D^2\|\nabla_y^2[z_n]_{\fh}\|_{L^2(B)}
  \lesssim
  \|\w(t,\cdot)^2\nabla_x^2 z_n(t)\|_2
  \lesssim AM_n.
\]
Hence \eqref{eq:local-graph-second} holds in this case.

If $t\ge D/2$, 
put
\[
 \rho_*^2=D^2-|x|^2,\quad h_0=D-t,\quad
 b(y)=\sqrt{\rho_*^2+|y|^2} \quad\text{and}\quad
 \fh(y)=\big(2D\wedge(b(y)-h_0)\big)_+ .
\]
Note that $\rho_*\ge 1$ and $0\le h_0\le D/2$.
Since $b(x)=D$, 
we have $\fh(x)=t$. 
That is, 
the graph passes through $(t,x)$.
Since $b$ is $1$-Lipschitz, 
we have
$|b(y)-D|\le D/4$ on $B$.
Together with $0\le h_0\le D/2$,
this implies that $b\sim D$ and
$D/4\le b-h_0\le 5D/4$ on $B$.
Thus the truncations are inactive on $B$,
and hence $\fh(y)=b(y)-h_0$ for $y\in B$.
If $h_0>0$,
then $D=\bra x$ and $\rho_*=1$.
In this case, 
for $y\in B$, 
we have
\[
  h_0=\bra y-\fh(y)
  \le 1+(|y|-\fh(y))_+
  \lesssim\w(\fh(y),y).
\]
Therefore, 
we obtain 
$h_0\lesssim\w(\fh(y),y)$ on $B$
in either case.
For each $k=1,2,3$, 
set
$B_k=L_k+h_0\partial_k$,
where $h_0$ is regarded as a constant
with the observation point $(t,x)$ fixed. 
We see from 
the chain rule that on $B$
\[
 \partial_k[u]_{\fh}=b^{-1}[B_k u]_{\fh}
 \quad\text{and}\quad
 \partial_i\partial_k[u]_{\fh}
 =b^{-2}[B_iB_k u]_{\fh}-y_i b^{-3}[B_ku]_{\fh}.
\]
In the expansion
\[
 B_iB_k=L_iL_k+h_0(L_i\partial_k+\partial_iL_k)
 +h_0^2\partial_i\partial_k,
\]
each power of $h_0$ is controlled by
the corresponding weight $\w^{2-j(\alpha)}$.
The same holds for $B_k$ since $\w\ge 1$.
Since $|y_i|\le b$ and $b\sim D$ on $B$,
we see from \eqref{eq:graph-high-flux},
by considering the last component of
$V_{\fh}(\mathcal{Z}^\alpha z_n)$, 
that
\eqref{eq:local-graph-second} holds
in the case $t\ge D/2$.

\smallskip\noindent
\emph{(Step 2: Choosing the radius)}
By the Sobolev embedding and a standard
interpolation inequality on the unit ball $B_1:=B_1\R^3$, 
we have
\[
  |g(0)|\lesssim
  \|g\|_{L^2(B_1)}
  +\|\nabla^2 g\|_{L^2(B_1)}.
\]
To balance the two terms in
\eqref{eq:local-graph-H2} after rescaling,
take $r_n=2^{-n/2}D/4$ and set
$g(y)=[z_n]_{\fh}(x+r_n y)$.
Since $\fh(x)=t$, 
we have $g(0)=z_n(t,x)$.
Moreover, 
since $r_n\le D/4$,
a change of variables gives
\begin{align*}
  \|g\|_{L^2(B_1)}
  &\le r_n^{-3/2}\|[z_n]_{\fh}\|_{L^2(B)},\\
  \|\nabla^2 g\|_{L^2(B_1)}
  &\le r_n^{2-3/2}
  \|\nabla^2[z_n]_{\fh}\|_{L^2(B)}.
\end{align*}
By \eqref{eq:local-graph-H2}, 
we obtain 
\begin{align*}
  |z_n(t,x)|
  &\lesssim
  r_n^{-3/2}\braa{
    \|[z_n]_{\fh}\|_{L^2(B)}
    +r_n^2\|\nabla^2[z_n]_{\fh}\|_{L^2(B)}
  }\\
  &\lesssim
  A r_n^{-3/2}\braa{
    m_n+\frac{r_n^2}{D^2}M_n
  }
  \lesssim A D^{-3/2}2^{3n/4}m_n,
\end{align*}
where we used $r_n^2 M_n/D^2=m_n/16$.
Since $D\gtrsim\bra{t}$ for any $x\in\R^3$
and $D\ge\rho$ for $|x|>\rho$,
we obtain \eqref{eq:graph-pointwise-global}
and \eqref{eq:graph-pointwise-exterior},
respectively.
This completes the proof of (1).

\smallskip\noindent
\emph{(Step 3: Interpolation and frequency summation)}
Set $T_N=N^{-\delta}\omega^\delta P_N$
and denote its convolution kernel by $K_N$.
Since the rescaled symbols of $T_N$
are uniformly bounded in $\Sc(\R^3)$, 
we have
\begin{equation}\label{eq:graph-kernel}
 \sup_N\|\bra{\cdot}^{3/2}K_N\|_1
 \lesssim\sup_N\int_{\R^3}
 \bra{x}^{3/2}N^3\bra{Nx}^{-5}\,dx
 <\infty.
\end{equation}
Let $(\Omega,d)=(\R^3,\bra{t})$ or $(\{|x|>\rho\},\rho)$
and put $f_n=\one_\Omega T_Nz_n(t)$.
Write $r=r(p)$.
By frequency localization and Step 1, we have
\begin{equation}\label{eq:graph-fn-L2}
  \|f_n\|_2
  \le\|T_Nz_n(t)\|_2
  \lesssim N^{-1}\|z_n(t)\|_{H^1}
  \lesssim AN^{-1}m_n.
\end{equation}
On the other hand, 
Step 2 gives
\[
  |z_n(t,y)|
  \lesssim A(\bra{t}+|y|)^{-3/2}2^{3n/4}m_n.
\]
Note that 
\[
  \bra{t}+|x|
  \le \bra{t}+|y|+|x-y|
  \lesssim (\bra{t}+|y|)\bra{x-y}.
\]
Hence we obtain
\begin{align*}
  |T_Nz_n(t,x)|
  &\le
  \int_{\R^3}|K_N(x-y)||z_n(t,y)|\,dy\\
  &\lesssim
  A2^{3n/4}m_n
  \int_{\R^3}
  |K_N(x-y)|(\bra{t}+|y|)^{-3/2}\,dy\\
  &\lesssim
  A2^{3n/4}m_n(\bra{t}+|x|)^{-3/2}
  \|\bra{\cdot}^{3/2}K_N\|_1\\
  &\lesssim
  A2^{3n/4}m_n(\bra{t}+|x|)^{-3/2},
\end{align*}
where we used \eqref{eq:graph-kernel}.
Since $d\le \bra{t}+|x|$ for $x\in\Omega$,
it follows that
\begin{equation}\label{eq:graph-fn-Linfty}
  \|f_n\|_\infty
  \lesssim Ad^{-3/2}2^{3n/4}m_n.
\end{equation}
Put $\theta=2h/3$.
Since $1/r=(1-\theta)/2$, 
we have
\[
  (L^2,L^\infty)_{\theta,2}=L^{r,2}
\]
with equivalent norms.
Applying \eqref{S} with $\beta=3/4$
to \eqref{eq:graph-fn-L2} and
\eqref{eq:graph-fn-Linfty}, 
we obtain
\begin{align*}
  \nr{\sum_{n\in J}f_n}_{L^{r,2}}
  &\lesssim
  (AN^{-1})^{1-\theta}
  (Ad^{-3/2})^\theta
  \braa{
    \sum_{n\in J}2^{3n\theta/2}m_n^2
  }^{1/2}\\
  &=AN^{-\kappa}d^{-h}E_J,
\end{align*}
where we used $1-\theta=\kappa$ and $3\theta/2=h$.
Since
\[
  \one_\Omega P_Nu_J(t)
  =N^\delta\sum_{n\in J}f_n,
\]
we conclude that
\begin{equation}\label{eq:graph-frequency}
  \|\one_\Omega P_Nu_J(t)\|_{L^{r,2}}
  \lesssim
  AE_J N^{\delta-\kappa}d^{-h}.
\end{equation}
Using the embedding $L^{r,2}\hookrightarrow L^r$
and summing \eqref{eq:graph-frequency} over $N$, we obtain
\[
  \|\one_\Omega u_J(t)\|_r
  \lesssim
  AE_Jd^{-h}\sum_N N^{\delta-\kappa}
  \lesssim AE_Jd^{-h},
\]
since $\delta<\kappa$.
This proves \eqref{eq:graph-full-sum} 
and completes the proof of (2).

\smallskip\noindent
\emph{(Step 4: Proof of (3))}
Take $(\Omega,d)=(\R^3,\bra{t})$.
By \eqref{eq:graph-high-flux}
with the constant graph $\fh\equiv t$, 
we have
\[
 \|z_n(t)\|_{H^2}\lesssim AM_n.
\]
Hence, 
by frequency localization, 
we obtain 
\[
  \|f_n\|_2
  \lesssim N^{-2}\|z_n(t)\|_{H^2}
  \lesssim AN^{-2}2^nm_n.
\]
It follows from 
\eqref{eq:graph-fn-Linfty}
and H\"older's inequality 
that 
\begin{align*}
  N^\delta\|f_n\|_{2r}
  &\le
  N^\delta\|f_n\|_2^{1/r}
  \|f_n\|_\infty^{1-1/r}\\
  &\lesssim
  N^\delta(AN^{-2}2^nm_n)^{1/r}
  (A\bra{t}^{-3/2}2^{3n/4}m_n)^{1-1/r}\\
  &=AN^{\delta-\kappa}\bra{t}^{-h(\widetilde p)}
  2^{n(3/4+1/(4r))}m_n,
\end{align*}
where we used
\[
  \frac{2}{r}=\kappa
  \quad\text{and}\quad
  \frac{3}{2}\braa{1-\frac{1}{r}}=h(\widetilde p).
\]
Therefore,
we have 
\begin{align*}
  \|u_J(t)\|_{2r}
  &\le\sum_N\sum_{n\in J}N^\delta\|f_n\|_{2r}\\
  &\lesssim
  A\bra{t}^{-h(\widetilde p)}
  \sum_{n\in J}2^{n(3/4+1/(4r))}m_n
  \sum_N N^{\delta-\kappa}\\
  &\lesssim
  A\bra{t}^{-h(\widetilde p)}
  \sum_{n\in J}2^{n(3/4+1/(4r))}m_n, 
\end{align*}
which completes the proof.
\end{proof}

\begin{prop}\label{prop:construct:smooth}
The following estimates hold whenever
their respective right-hand sides are finite:
\begin{enumerate}[(1)]
  \item
Let $m\in\{0,1,2,3\}$ and put $W=\w^m$.
Let $\Lambda\in C^\infty(\R^3)$ satisfy
\[
  |\nabla_\xi^k\Lambda(\xi)|
  \lesssim_{k,\Lambda} \bra{\xi}^{-\delta-k},
  \quad \xi\in \R^3 
\]
for any $k\in\Z$.
Define the Fourier multiplier $\Lambda(-i\nabla)$ by
\[
  \Lambda(-i\nabla)f=\F^{-1}(\Lambda\widehat f),
  \quad f\in \Scp.
\]
Then we have
\[
  A_\delta(W\Lambda(-i\nabla)G)
  \lesssim_\Lambda \|WG\|_{Y'}.
\]
  \item
For any $\alpha$ with $l(\alpha)\le 2$, we have
\[
  A_\delta\braa{
    \w^{2-j(\alpha)}\mathcal{Z}^\alpha\omega^{-\delta}G
  }
  \lesssim
  \sum_{l(\alpha')\le l(\alpha)}
  \|\w^{2-j(\alpha')}\mathcal{Z}^{\alpha'}G\|_{Y'}.
\]
\end{enumerate}
\end{prop}

\begin{proof}
We first prove (1).
Let $K_N$ be the convolution kernel of
$\Lambda(-i\nabla)P_N$.
Rescaling the symbol and integrating by parts,
we have for any $j=0,1$ and $L\in\Z$,
\[
  |\nabla^j K_N(z)|
  \lesssim_{L,\Lambda}
  N^{3+j-\delta}\bra{Nz}^{-L}.
\]
In particular,
we obtain 
\[
  \|\bra{\cdot}^m\nabla^j K_N\|_1
  \lesssim_\Lambda N^{j-\delta}.
\]
Since $\w\ge 1$ and $|\nabla_x\w|\lesssim 1$,
we see that 
\[
  W(t,x)\lesssim\bra{z}^m W(t,x-z)
  \quad\text{and}\quad
  |\nabla_xW|\lesssim W.
\]
Put $B_N=W\Lambda(-i\nabla)P_NG$.
Young's inequality and the product rule 
imply that 
\[
  \|B_N(t)\|_{\nu'}
  +N^{-1}\|\nabla_xB_N(t)\|_{\nu'}
  \lesssim_\Lambda N^{-\delta}\|WG(t)\|_{\nu'}.
\]
It follows that
\[
  \|\varDelta_y B_N(t)\|_{\nu'}
  \lesssim_\Lambda
  N^{-\delta}\braa{1\wedge N|y|}
  \|WG(t)\|_{\nu'}.
\]
Since $0<\delta<1$, 
we have for any $0<|y|\le 1$,
\begin{align*}
  \sum_N N^{-\delta}\braa{1\wedge N|y|}
  &\le
  |y|\sum_{N\le|y|^{-1}}N^{1-\delta}
  +\sum_{N>|y|^{-1}}N^{-\delta}
  \lesssim |y|^\delta.
\end{align*}
Summing the preceding estimates over $N$
for almost every $t$ and then taking
the $L^{\mu',2}$ norm in time, 
we obtain (1).
\\

We next prove (2).
We decompose
\[
  \mathcal{Z}^\alpha\omega^{-\delta}G
  =\omega^{-\delta}\mathcal{Z}^\alpha G
  +[\mathcal{Z}^\alpha,\omega^{-\delta}]G.
\]
Since the symbol $\bra{\xi}^{-\delta}$ of $\omega^{-\delta}$
satisfies the bounds in (1),
the contribution of the first term is controlled by (1).
It therefore remains to estimate the commutator.

For any symbol $\Lambda$ satisfying the bounds in (1),
we have
\[
  [L_j,\Lambda(-i\nabla)]
  =[x_j,\Lambda(-i\nabla)]\Pt
  =i(\partial_{\xi_j}\Lambda)(-i\nabla)\Pt.
\]
Moreover, 
$\Lambda(-i\nabla)$ commutes with
$\partial_0,\ldots,\partial_3$,
and $\partial_{\xi_j}\Lambda$ satisfies
the same symbol bounds as $\Lambda$.
Thus, 
repeated use of these commutation relations shows that
$[\mathcal{Z}^\alpha,\omega^{-\delta}]$
is a finite sum of terms of the form
\[
  \Lambda(-i\nabla)\mathcal{Z}^{\alpha'},
\]
where $\Lambda$ satisfies the bounds in (1),
$l(\alpha')=l(\alpha)$ and
$j(\alpha')<j(\alpha)$.
Since $\w\ge 1$, 
we have
\[
  \w^{2-j(\alpha)}\le\w^{2-j(\alpha')}.
\]
Applying (1) with $m=2-j(\alpha)$, 
we obtain
\begin{align*}
  A_\delta\braa{
    \w^{2-j(\alpha)}
    \Lambda(-i\nabla)\mathcal{Z}^{\alpha'}G
  }
  &\lesssim
  \|\w^{2-j(\alpha)}
    \mathcal{Z}^{\alpha'}G\|_{Y'}
  \le
  \|\w^{2-j(\alpha')}
    \mathcal{Z}^{\alpha'}G\|_{Y'}.
\end{align*}
Summing over the resulting terms proves (2).
\end{proof}

\section{Nonlinear estimates
and the initial value problem}\label{new:core}

\subsection{Derivatives and differences of the nonlinearity}

Throughout this section, 
we set
$F(z)=\lambda |z|^{p-1}z$ for $z\in\R$.
For $\epsilon>0$, 
we also define
\[
 F_\epsilon(z)
 =\lambda z
 \braa{
 (z^2+\epsilon^2)^{(p-1)/2}-\epsilon^{p-1}}.
\]

\begin{prop}\label{prop:core:nonlin}
The following estimates hold whenever
their respective right-hand sides are finite:
\begin{enumerate}[(1)]
  \item
For any smooth real-valued function $v$
on $\R\times\R^3$, 
we have
\begin{equation}\label{core:raw-source}
 \sum_{l(\alpha)\le 2}
 \|\w^{2-j(\alpha)}\mathcal{Z}^\alpha F(v)\|_{Y'}
 \lesssim M_{\R}(v)^{p-1}H_Y(v),
\end{equation}
where the derivatives of $F(v)$ are understood
in the distributional sense.
  \item
For any measurable real-valued functions $v,v'$
on $\R\times\R^3$, 
we have
\begin{equation}\label{core:raw-difference}
 \|F(v)-F(v')\|_{Y'}
 \lesssim (M_{\R}(v)+M_{\R}(v'))^{p-1}
 \|v-v'\|_Y.
\end{equation}
\end{enumerate}
Both estimates also hold for $F_\epsilon$,
uniformly in $\epsilon>0$.
\end{prop}

\begin{proof}
\smallskip\noindent
\emph{(Step 1: Reduction to a local product estimate)}
Put $q=\nu'$ and $d=(p-1)h=1-2/\mu$.
For any dyadic $T\ge 1$,
set $J_T=\{t:T/2\le\bra t\le 2T\}$.
We use the partition $(\eta_T)_T$
of Proposition \ref{prop:exterior-source}
in the time variable.
Write $L^q_{t,x}=L^q(\R\times\R^3)$.

For any measurable functions $G,v,W$,
we claim that
\begin{equation}\label{eq:local-product}
 \|\eta_T(\bra t)G\|_{L^q_{t,x}}
 \lesssim \|\one_{J_T}|v|^{p-1}W\|_{L^q_{t,x}}
 \quad\text{for all dyadic }T\ge 1
\end{equation}
implies that
\[
 \|G\|_{Y'}\lesssim M_{\R}(v)^{p-1}\|W\|_Y.
\]

Indeed,
put $g_T(t)=\eta_T(\bra t)\|G(t)\|_q$.
Since $\supp g_T\subset J_T$ and $|J_T|\lesssim T$,
H\"older's inequality implies that
\[
 \|g_T\|_1\lesssim T^{1/\nu}\|g_T\|_q.
\]
The condition $1<\mu'<q$ allows us to choose
$\theta\in(0,1)$ such that
\[
 \frac{1}{\mu'}=\frac{1-\theta}{q}+\theta.
\]
Then we have
\[
 (L^q,L^1)_{\theta,2}=L^{\mu',2}
 \quad\text{and}\quad
 \frac{\theta}{\nu}=\frac{1}{\mu'}-\frac{1}{q}.
\]
Applying \eqref{S} with $\beta=1/\nu$
to finite sums of $g_T$
and then using Fatou's lemma,
we obtain
\[
 \|G\|_{Y'}=\Big\|\sum_T g_T\Big\|_{L_t^{\mu',2}}
 \lesssim
 \left(\sum_T T^{2(1/\mu'-1/q)}\|g_T\|_q^2\right)^{1/2}.
\]
By \eqref{eq:local-product} and H\"older's inequality
in space,
using $1/q=(p-1)/r(p)+1/\nu$,
we have
\begin{align*}
 \|g_T\|_q
 &\lesssim M_{\R}(v)^{p-1}T^{-d}
 \|\one_{J_T}W\|_{L_t^qL_x^\nu}
 \lesssim M_{\R}(v)^{p-1}T^{-d+1/q-1/2}
 \|\one_{J_T}W\|_{L_t^2L_x^\nu},
\end{align*}
where we used H\"older's inequality in time
and $q<2$ in the second inequality.
Since $1/\mu'-1/2=d/2$,
it follows that
\[
 T^{1/\mu'-1/q}\|g_T\|_q
 \lesssim M_{\R}(v)^{p-1}T^{-d/2}
 \|\one_{J_T}W\|_{L_t^2L_x^\nu}.
\]
Using the bounded overlap of the sets $J_T$
and the fact that $\bra t\sim T$ on $J_T$,
we obtain
\begin{align*}
 \|G\|_{Y'}
 &\lesssim
 M_{\R}(v)^{p-1}
 \braa{
   \sum_T T^{-d}
   \|\one_{J_T}W\|_{L_t^2L_x^\nu}^2
 }^{1/2}
 \lesssim
 M_{\R}(v)^{p-1}
 \braa{
   \int_{\R}\bra t^{-d}\|W(t)\|_\nu^2\,dt
 }^{1/2}\\
 &=M_{\R}(v)^{p-1}
 \|\bra t^{-d/2}W\|_{L_t^2L_x^\nu}.
\end{align*}
Finally,
since
\[
 \frac{1}{2}=\frac{d}{2}+\frac{1}{\mu}
 \quad\text{and}\quad
 \bra t^{-d/2}\in L^{2/d,\infty},
\]
H\"older's inequality for Lorentz spaces
\cite[Theorem 4.5]{Hunt1966} implies that
\[
 \|\bra t^{-d/2}W\|_{L_t^2L_x^\nu}
 \lesssim
 \|\bra t^{-d/2}\|_{L^{2/d,\infty}}
 \|W\|_{L_t^{\mu,2}L_x^\nu}
 \lesssim\|W\|_Y.
\]
This proves the claim.

\smallskip\noindent
\emph{(Step 2: Proof of (2))}
Fix $\epsilon>0$ and put
$D(z)=(z^2+\epsilon^2)^{(p-2)/2}$.
By subadditivity of $x^{(p-1)/2}$ on $[0,\infty)$
and direct differentiation,
we have
\[
 |F_\epsilon(z)-F(z)|
 \le|\lambda|\epsilon^{p-1}|z|,
 \quad
 |F'_\epsilon(z)|\lesssim |z|^{p-1}
 \quad\text{and}\quad
 |F''_\epsilon(z)|\lesssim D(z).
\]
Let $F_*$ denote either $F$ or $F_\epsilon$.
We see from the mean value theorem and the bound on $F_*'$
that
\[
  |F_*(v)-F_*(v')|
  \lesssim (|v|+|v'|)^{p-1}|v-v'|.
\]
Thus \eqref{eq:local-product} holds with
$G=F_*(v)-F_*(v')$,
$|v|+|v'|$ in place of $v$,
and $W=v-v'$.
Applying the preceding claim,
we obtain
\[
  \|F_*(v)-F_*(v')\|_{Y'}
  \lesssim
  (M_{\R}(v)+M_{\R}(v'))^{p-1}\|v-v'\|_Y.
\]
This proves (2) for arbitrary measurable
real-valued functions $v,v'$.
The same estimate holds on any time interval $I\subset\R$
by extending both $v$ and $v'$ by zero outside $I$.

\smallskip\noindent
\emph{(Step 3: Proof of (1) for $F_\epsilon$)}
Let $v$ be smooth and real-valued, 
and fix $\alpha$ with $l(\alpha)\le 2$.
By Step 1, 
it suffices to verify \eqref{eq:local-product} with
\[
 G=\w^{2-j(\alpha)}\mathcal{Z}^\alpha F_\epsilon(v)
 \quad\text{and}\quad 
 W=\sum_{l(\alpha')\le 2}
 \w^{2-j(\alpha')}|\mathcal{Z}^{\alpha'}v|.
\]
Expanding $G$ by the chain rule, 
we see that
all terms involving $F_\epsilon(v)$ or $F'_\epsilon(v)$
are bounded pointwise by $C|v|^{p-1}W$.
It remains to estimate the terms involving
$F''_\epsilon(v)$, 
which arise only when $l(\alpha)=2$.
For each $i=1,\ldots,7$, 
set
\[
  b_i=
  \begin{cases}
    \w & \text{if } 1\le i\le 4,\\
    1  & \text{if } 5\le i\le 7.
  \end{cases}
\]
For $\alpha=(i,k)$, we have
$\w^{2-j(\alpha)}=b_i b_k$.
Since
\[
  2b_i b_k|\mathcal{Z}_i v||\mathcal{Z}_k v|
  \le b_i^2|\mathcal{Z}_i v|^2+b_k^2|\mathcal{Z}_k v|^2,
\]
it suffices to show that
\begin{equation}\label{eq:singular-product}
  \|\eta_T(\bra t)b_i^2D(v)|\mathcal{Z}_i v|^2\|_{L^q_{t,x}}
  \lesssim
  \|\one_{J_T}|v|^{p-1}W\|_{L^q_{t,x}}
\end{equation}
for any $i\in\{1,\ldots,7\}$ and dyadic $T\ge 1$,
uniformly in $\epsilon>0$.

A related one-dimensional inequality was established
by Ka{\l}amajska and Peszek
\cite{KalamajskaPeszek2012}.
In particular, their inequality for power weights gives
\[
 \||f|^{p-2}|f'|^2\|_{L^q(\{f\ne 0\})}
 \lesssim
 \||f|^{p-1}f''\|_{L^q(\R)}
\]
for any real-valued $f\in C_c^\infty(\R)$,
provided that $(2-p)q<1$.
Here, 
we use a similar integration by parts argument
for the space-time vector fields $\mathcal{Z}_i$,
taking into account the weights and the cutoff functions.

Fix $i\in\{1,\ldots,7\}$.
For $\rho\ge T$ set
\[
 \sigma=b_i^2\eta_T(\bra t)\eta_1(1+|x|^2/\rho^2).
\]
We claim that
\[
  |\mathcal{Z}_i\sigma|\lesssim\one_{J_T}b_i\w.
\]
Indeed, for $1\le i\le 4$, we have $b_i=\w$.
Since $|\partial_k\w|\lesssim 1$ for any $k=0,1,2,3$,
the product rule gives
\[
  |\mathcal{Z}_i\sigma|
  \lesssim\one_{J_T}
  \braa{\w+(T^{-1}+\rho^{-1})\w^2}
  \lesssim\one_{J_T}\w^2.
\]
For $5\le i\le 7$, we have $b_i=1$ and
$\mathcal{Z}_i=L_j$ with $j=i-4$.
Thus
\begin{align*}
  \mathcal{Z}_i\sigma
  &=
  x_j\frac{t}{\bra t}\eta_T'(\bra t)
  \eta_1(1+|x|^2/\rho^2)
  +
  t\eta_T(\bra t)\eta_1'(1+|x|^2/\rho^2)
  \frac{2x_j}{\rho^2}.
\end{align*}
Since $|x|\lesssim T+\w$ on $J_T$,
$|x|\le \rho$ on the support of the spatial cutoff
and $\rho\ge T\ge 1$, we obtain
\[
  |\mathcal{Z}_i\sigma|
  \lesssim\one_{J_T}
  \braa{\frac{|x|}{T}+\frac{T}{\rho}}
  \lesssim\one_{J_T}\w.
\]

Put $P(z)=zD(z)^q$. Since $(2-p)q<1$, we have
\[
 P'(z)
 =\left(1-(2-p)q\frac{z^2}{z^2+\epsilon^2}\right)D(z)^q
 \gtrsim D(z)^q
 \quad\text{and}\quad
 |z|D(z)\le |z|^{p-1}.
\]
Set $Q=\sigma D(v)|\mathcal{Z}_i v|^2$.
Using the fact that $\mathcal{Z}_i$ has zero
space-time divergence and $\sigma$ has compact support,
we obtain by integration by parts
\begin{align*}
 \iint Q^q
 &\lesssim
 \iint \sigma^q P'(v)|\mathcal{Z}_i v|^{2q}
 =
 \iint \mathcal{Z}_i(P(v))
 \sigma^q|\mathcal{Z}_i v|^{2q-2}\mathcal{Z}_i v \\
 &=-\iint P(v)
 \mathcal{Z}_i
 \braa{
 \sigma^q|\mathcal{Z}_i v|^{2q-2}\mathcal{Z}_i v}.
\end{align*}
Since $q>1$, the function
$s\mapsto |s|^{2q-2}s$ belongs to $C^1(\R)$
and has derivative $(2q-1)|s|^{2q-2}$.
Thus the chain rule gives
\[
 \mathcal{Z}_i
 \braa{|\mathcal{Z}_i v|^{2q-2}\mathcal{Z}_i v}
 =(2q-1)|\mathcal{Z}_i v|^{2q-2}
 \mathcal{Z}_i^2v.
\]
By the product rule, 
we obtain
\begin{align*}
 \mathcal{Z}_i
 \braa{\sigma^q|\mathcal{Z}_i v|^{2q-2}\mathcal{Z}_i v}
 &=
 q\sigma^{q-1}(\mathcal{Z}_i\sigma)
 |\mathcal{Z}_i v|^{2q-2}\mathcal{Z}_i v
 +(2q-1)\sigma^q
 |\mathcal{Z}_i v|^{2q-2}\mathcal{Z}_i^2v\\
 &=
 \sigma^{q-1}|\mathcal{Z}_i v|^{2q-2}
 \braa{
 q(\mathcal{Z}_i\sigma)\mathcal{Z}_i v
 +(2q-1)\sigma\mathcal{Z}_i^2v}.
\end{align*}
Since
\[
 |P(v)|\sigma^{q-1}|\mathcal{Z}_i v|^{2q-2}
 =|v|D(v)Q^{q-1}
 \le |v|^{p-1}Q^{q-1},
\]
H\"older's inequality gives
\begin{align*}
 \iint Q^q
 &\lesssim \iint Q^{q-1}|v|^{p-1}
 \braa{
 \sigma|\mathcal{Z}_i^2v|
 +|\mathcal{Z}_i\sigma||\mathcal{Z}_i v|
 }\\
 &\lesssim
 \iint Q^{q-1}\one_{J_T}|v|^{p-1}W
 \le \|Q\|_{L^q_{t,x}}^{q-1}
 \|\one_{J_T}|v|^{p-1}W\|_{L^q_{t,x}}.
\end{align*}
Here we used the bound on $\mathcal{Z}_i\sigma$ and
\[
 b_i^2|\mathcal{Z}_i^2v|+b_i\w|\mathcal{Z}_i v|\le W,
\]
which follows from the definitions of $b_i$, 
$W$ and $j(\alpha)$.
Dividing both sides by $\|Q\|_{L^q_{t,x}}^{q-1}$
when it is nonzero, 
we obtain
\[
  \|\sigma D(v)|\mathcal{Z}_i v|^2\|_{L^q_{t,x}}
  \lesssim
  \|\one_{J_T}|v|^{p-1}W\|_{L^q_{t,x}}.
\]
Since $\eta_1(1)=1$,
letting $\rho\to\infty$ and applying Fatou's lemma
give \eqref{eq:singular-product}.
This proves \eqref{eq:local-product}.

Finally, 
applying Step 1,
summing over $\alpha$ and using
$\|W\|_Y\lesssim H_Y(v)$,
we obtain \eqref{core:raw-source}
for $F_\epsilon$, uniformly in $\epsilon>0$.

\smallskip\noindent
\emph{(Step 4: Proof of (1) for $F$)}
By the approximation estimate in Step 2,
$F_\epsilon(v)$ converges to $F(v)$ locally uniformly
as $\epsilon\downarrow 0$.
Thus, for each $\alpha$ with $l(\alpha)\le 2$,
\[
 \w^{2-j(\alpha)}\mathcal{Z}^\alpha F_\epsilon(v)
 \to
 \w^{2-j(\alpha)}\mathcal{Z}^\alpha F(v)
 \quad\text{in }\mathcal D'(\R\times\R^3).
\]
By Step 3, 
\eqref{core:raw-source} holds for $F_\epsilon$
uniformly in $\epsilon>0$.
Since $Y'$ is reflexive,
we may choose a common sequence $\epsilon_k\downarrow 0$
along which the left-hand sides converge weakly in $Y'$
for all such $\alpha$.
The continuous embedding $Y'\hookrightarrow\mathcal D'(\R\times\R^3)$
identifies each weak limit with the corresponding distributional limit.
Weak lower semicontinuity of an equivalent Banach norm on $Y'$
now gives \eqref{core:raw-source} for $F$.
This proves (1) and completes the proof.
\end{proof}

\subsection{Construction of the global solution}
Let $\Phi_n$ be the approximate data constructed in
Proposition \ref{prop:dyadic-approximation}
and put $w_n=w[\Phi_n]$.
Let $(\epsilon_l)_{l\in\Z}$ be a sequence of positive
numbers tending to zero.
For each $n\in\Z$, starting with $R_{0,n}=0$,
we define inductively
\[
 v_{l,n}=w_n+R_{l,n}
 \quad\text{and}\quad
 R_{l+1,n}=\Gs_0 F_{\epsilon_l}(v_{l,n}).
\]
We emphasize that $\epsilon_l$ is independent of $n$.
If $\supp\Phi_n\subset B_{\rho_n}\R^3$,
then finite propagation speed and
$F_{\epsilon_l}(0)=0$ imply inductively that
all $v_{l,n}$ are smooth
and vanish for $|x|>\rho_n+|t|$.

\begin{lem}\label{lem:construct:cauchy}
Let $\Phi\in\mh^{s,h}$ be real-valued data.
If $E$ is sufficiently small, then the following assertions hold.
\begin{enumerate}[(1)]
  \item
There exists a unique $u=u_\Phi\in C_bH^1\cap C_b^1L^2$
satisfying \eqref{Ieq:2} with initial data $\Phi$.
Moreover, $u$ belongs to $Z(p)$ and satisfies
\[
 \sup_{t\in\R}\|\D u(t)\|_{\mh^1}+M_{\R}(u)
 +\sup_{t\in\R,\ \rho\ge 4\bra{t}}
 \rho^h\|\one_{\{|x|>\rho\}}u(t)\|_{r(p)}
 \lesssim E.
\]
  \item
For any two such data $\Phi$ and $\Psi$, we have
\begin{equation}\label{eq:global-low-stability}
 \|u_\Phi-u_\Psi\|_Y
 +\sup_{t\in\R}\|\D(u_\Phi-u_\Psi)(t)\|_{\mh^{2/3}}
 \lesssim \|\Phi-\Psi\|_{\mh^{2/3}}.
\end{equation}
  \item
For $n\in\Z$, put $u_n=u_{\Phi_n}$ and $R_n=u_n-w_n$.
For any $\alpha$ with $l(\alpha)\le 2$, we have
$\D(\mathcal{Z}^\alpha R_n)\in C_b(\R;\mh^{1-\gamma})$.
Furthermore,
\begin{align}
 \sum_{l(\alpha)\le 2}\sup_{t\in\R}
 \|\D(\mathcal{Z}^\alpha R_n)(t)\|_{\mh^{1-\gamma}}
 &\lesssim E^{p-1}M_n,\label{eq:approx-energy-high}\\
 \sum_{l(\alpha)\le 2}
 \|\w^{2-j(\alpha)}\mathcal{Z}^\alpha F(u_n)\|_{Y'}
 &\lesssim E^{p-1}M_n.\label{eq:approx-sources-high}
\end{align}
\end{enumerate}
\end{lem}

\begin{proof}
We first derive estimates for the smooth iterates
that are uniform in the iteration index $l$.
In Steps 1--4 we combine the flux estimates at the two scales
$M_n$ and $m_n$ to obtain decay uniformly in $n$.
In Steps 5--7 we first let $l\to\infty$ for fixed $n$
and then let $n\to\infty$ to construct the solution and prove (2).
Step 8 completes the proof of (1).
In Step 9 we return to the limit for fixed $n$
to prove the estimates in (3) 
needed in Section \ref{new:tail}.

\smallskip\noindent
\emph{(Step 1: From flux bounds to decay)}
Put $\widetilde R_{l,n}=\omega^{-\delta}R_{l,n}$.
For fixed $l$, 
write $R_l$, $\widetilde R_l$ and $v_l$
for the corresponding sequences indexed by $n$.
We claim that there exists a constant $C_0\ge 1$ such that
for all $l,n\in\Z$,
\begin{align}
 H_Y(R_{l,n})+\sum_{l(\alpha)\le 2}\sup_{\fh}
 \nr{ \w(\fh(\cdot),\cdot)^{2-j(\alpha)}
 V_{\fh}
 \braa{
 \mathcal{Z}^\alpha\widetilde R_{l,n}
 }}_2
 &\le C_0 E^{p-1}M_n,\label{eq:induction-high}\\
 \nr{ \mathfrak{d}_n R_l}_Y+
 \sup_{\fh}\nr{ V_{\fh}
 \braa{ \mathfrak{d}_n\widetilde R_l
 }}_2
 &\le C_0 E^{p-1}m_n.\label{eq:induction-low}
\end{align}
Here $\fh$ ranges over the graphs in
Proposition \ref{prop:graph-flux}.
If $E=0$, then $\Phi_n=0$ for all $n$,
and both estimates are trivial.
We may therefore assume that $E>0$.
We prove these bounds by induction on $l$.
They hold for $l=0$, as $R_{0,n}=0$ for every $n$.

Suppose that \eqref{eq:induction-high} and
\eqref{eq:induction-low} hold at stage $l$.
The inequality $K(2t,\Phi)\le 2K(t,\Phi)$
for the $K$-functional implies that $M_n=2^nm_n$
is nondecreasing.
Since $\widetilde R_{l,j}$ is smooth,
Remark \ref{rem:graph-restriction} applies to
$\mathcal{Z}^\alpha\widetilde R_{l,j}$
for any $\alpha$ with $l(\alpha)\le 2$.
Hence, 
by the induction hypothesis,
we can apply Proposition \ref{prop:core:pointwise}(2)
to $(\widetilde R_{l,j})_{j\in\Z}$ with $A=C_0E^{p-1}$.
For any finite set $J\subset\Z$, 
we have
\[
 \omega^\delta\sum_{j\in J}\mathfrak{d}_j\widetilde R_l
 =\sum_{j\in J}\mathfrak{d}_j R_l.
\]
Thus, 
for any $t\in\R$ and $\rho\ge 4\bra{t}$,
\eqref{eq:graph-full-sum} gives
\begin{align}
 &\bra{t}^h\left\|\sum_{j\in J}\mathfrak{d}_j R_l(t)\right\|_{r(p)}
 +\rho^h\left\|\one_{\{|x|>\rho\}}
       \sum_{j\in J}\mathfrak{d}_j R_l(t)\right\|_{r(p)}
 \lesssim C_0E^{p-1}
 \left(\sum_{j\in J}2^{jh}m_j^2\right)^{1/2}.
 \label{eq:iterate-decay}
\end{align}
Taking $J=\{0,\ldots,n\}$, 
we have
\[
 \sum_{j=0}^n\mathfrak{d}_j R_l(t)=R_{l,n}(t)
 \quad\text{and}\quad
 \braa{\sum_{j=0}^n2^{jh}m_j^2}^{1/2}\le E.
\]
Combining \eqref{eq:iterate-decay} and
\eqref{eq:induction-high}
with Proposition \ref{prop:construct:free-weighted},
we obtain
\begin{equation}\label{eq:iterate-bounds}
 M_{\R}(v_{l,n})\lesssim (1+C_0E^{p-1})E
 \quad\text{and}\quad
 H_Y(v_{l,n})\lesssim (1+C_0E^{p-1})M_n.
\end{equation}

\smallskip\noindent
\emph{(Step 2: Initial data for the commuted equations)}\\
Put $G=F_{\epsilon_l}(v_{l,n})$.
Although $\D R_{l+1,n}(0)=0$,
the initial data $\D(\mathcal{Z}^\alpha R_{l+1,n})(0)$
need not vanish.
Indeed,
since
$(\Pt^2-\Delta+1)R_{l+1,n}=G$,
we have
\[
 \D(\Pt R_{l+1,n})(0)={}^t(0,G(0))
 \quad\text{and}\quad
 \D(L_jR_{l+1,n})(0)={}^t(0,x_jG(0)).
\]
We compute the initial data for both $R_{l+1,n}$
and $\widetilde R_{l+1,n}$
after applying the vector fields.

For each $i=1,\ldots,7$, 
let $c_i$ be the coefficient of $\Pt$
in $\mathcal{Z}_i$, so that
\[
 c_1=1 \quad\text{and}\quad c_2=c_3=c_4=0 \quad\text{and}\quad
 c_{4+j}=x_j\quad (j=1,2,3).
\]
For a smooth solution $v$ of $(\Pt^2-\Delta+1)v=H$,
the identity $\Pt^2v=-\omega^2v+H$ gives
\[
 \D(\mathcal{Z}_i v)(0)
 =A_{\mathcal{Z}_i}\D v(0)+{}^t(0,c_i H(0)),
\]
where $A_{\mathcal{Z}_i}$ is the free data operator
introduced in the proof 
of Proposition \ref{prop:construct:free-weighted}.
Each $\mathcal{Z}_k$ commutes with $\Pt^2-\Delta+1$.
Applying the preceding identity first to $v=\Gs_0H$
and then to $\mathcal{Z}_k v$, 
we find
\begin{align}
 \D(\mathcal{Z}_k v)(0)
 &={}^t(0,c_k H(0)),
 \label{eq:iterate-data-one}\\
 \D(\mathcal{Z}_i\mathcal{Z}_k v)(0)
 &=A_{\mathcal{Z}_i}{}^t(0,c_k H(0))
   +{}^t(0,c_i(\mathcal{Z}_k H)(0)).
 \label{eq:iterate-data-two}
\end{align}
In particular, 
the first component involves only $H(0)$,
and the second involves at most first derivatives of $H$.
The polynomial coefficients have degree at most $j(\alpha)$
for the product $\mathcal{Z}^\alpha$.

Write $\Phi_n={}^t(f_n,g_n)$.
Since
$\D v_{l,n}(0)=\D w_n(0)=\Phi_n$
for any $l\in\Z$, 
the chain rule gives
\[
 G(0)=F_{\epsilon_l}(f_n)
 \quad\text{and}\quad
 \Pt G(0)=F_{\epsilon_l}'(f_n)g_n.
\]
By Proposition \ref{prop:dyadic-approximation},
the weighted norm equivalence used in the proof of
Proposition \ref{prop:construct:free-weighted},
and $s>3/2$, 
we have
\[
 \|f_n\|_\infty\lesssim E
 \quad\text{and}\quad
 \|\bra{x}^2(f_n,\nabla_x f_n,g_n)\|_2\lesssim M_n.
\]
For $F_*=F$ or $F_\epsilon$, 
the pointwise bounds in Step 2 of
the proof of Proposition \ref{prop:core:nonlin} now give
\begin{align}
 &\|\bra{x}^2F_*(f_n)\|_{H^1}
 +\|\bra{x}^2F_*'(f_n)g_n\|_2
 \lesssim
 \|f_n\|_\infty^{p-1}\|\bra{x}^2(f_n,\nabla_x f_n,g_n)\|_2
 \lesssim E^{p-1}M_n.
 \label{eq:initial-source-trace}
\end{align}
The same bound holds for
$
\|\bra{x}^2\omega^{-\delta}G(0)\|_{H^1}
 +\|\bra{x}^2\omega^{-\delta}\Pt G(0)\|_2
 $.
Indeed, 
we have
\[
 [x_j,\omega^{-\delta}]
 =\F^{-1}
 \braa{i\partial_{\xi_j}\bra{\xi}^{-\delta}}
 \F.
\]
Since the symbol $\bra{\xi}^{-\delta}$
and its derivatives of orders one and two are bounded,
the corresponding Fourier multipliers
are bounded on both $L^2$ and $H^1$.

By \eqref{eq:iterate-data-one},
\eqref{eq:iterate-data-two}
and the product rule, 
we have
\[
 \|\bra{x}^m\D(\mathcal{Z}^\alpha v)(0)\|_{\mh^1}
 \lesssim
 \|\bra{x}^2H(0)\|_{H^1}
 +\|\bra{x}^2\Pt H(0)\|_2
\]
for any $\alpha$ with $l(\alpha)\le 2$ and $m=2-j(\alpha)$.
Here we used $m+j(\alpha)=2$.
For the empty sequence, 
the left-hand side vanishes.
Taking $H=G$ and $H=\omega^{-\delta}G$,
we conclude that
\begin{equation}\label{eq:iterate-initial}
 \|\bra{x}^m\D(\mathcal{Z}^\alpha R_{l+1,n})(0)\|_{\mh^1}
 +\|\bra{x}^m\D(\mathcal{Z}^\alpha\widetilde R_{l+1,n})(0)\|_{\mh^1}
 \lesssim E^{p-1}M_n.
\end{equation}

\smallskip\noindent
\emph{(Step 3: The flux bound for the commuted equations)}
We prove \eqref{eq:induction-high} at stage $l+1$.
Proposition \ref{prop:core:nonlin}(1) 
and \eqref{eq:iterate-bounds} give
\begin{align}
  \sum_{l(\alpha)\le 2}
  \|\w^{2-j(\alpha)}\mathcal{Z}^\alpha G\|_{Y'}
  &\lesssim
  M_{\R}(v_{l,n})^{p-1}H_Y(v_{l,n})
  \lesssim (1+C_0E^{p-1})^p E^{p-1}M_n.
  \label{eq:iterate-source}
\end{align}
Fix $\alpha$ with $l(\alpha)\le 2$ and put $m=2-j(\alpha)$.
Since all seven vector fields commute with
$\Pt^2-\Delta+1$,
Duhamel's formula gives 
\begin{align}
 \mathcal{Z}^\alpha R_{l+1,n}
 &=w[\D(\mathcal{Z}^\alpha R_{l+1,n})(0)]
   +\Gs_0(\mathcal{Z}^\alpha G),\label{eq:iterate-commuted}\\
 \mathcal{Z}^\alpha\widetilde R_{l+1,n}
 &=w[\D(\mathcal{Z}^\alpha\widetilde R_{l+1,n})(0)]
   +\Gs_0(\mathcal{Z}^\alpha\omega^{-\delta}G).
 \notag
\end{align}
Applying \eqref{core:ret} to the first equation and
\eqref{core:flux} to the second, 
we obtain
\begin{align*}
 \|\w^m\mathcal{Z}^\alpha R_{l+1,n}\|_Y
 &\lesssim
 \|\bra{x}^m\D(\mathcal{Z}^\alpha R_{l+1,n})(0)\|_{\mh^{2/3}}
 +\|\w^m\mathcal{Z}^\alpha G\|_{Y'}\\
 &\lesssim E^{p-1}M_n
 +\|\w^m\mathcal{Z}^\alpha G\|_{Y'}
\end{align*}
and
\begin{align*}
 &\sup_{\fh}\|\w(\fh(\cdot),\cdot)^m
 V_{\fh}(\mathcal{Z}^\alpha\widetilde R_{l+1,n})\|_2\\
 &\quad\lesssim
 \|\bra{x}^m(1,\nabla_x,\Pt)
 (\mathcal{Z}^\alpha\widetilde R_{l+1,n})(0)\|_2
 +A_\delta(\w^m\mathcal{Z}^\alpha\omega^{-\delta}G)\\
 &\quad\lesssim E^{p-1}M_n
 +A_\delta(\w^m\mathcal{Z}^\alpha\omega^{-\delta}G).
\end{align*}
Here we used \eqref{eq:iterate-initial},
the embedding $\mh^1\hookrightarrow\mh^{2/3}$
and $|\nabla_x\bra{x}^m|\lesssim\bra{x}^m$
to estimate the initial terms.
By Proposition \ref{prop:construct:smooth}(2), 
we have
\[
 A_\delta(\w^m\mathcal{Z}^\alpha\omega^{-\delta}G)
 \lesssim
 \sum_{l(\alpha')\le 2}
 \|\w^{2-j(\alpha')}\mathcal{Z}^{\alpha'}G\|_{Y'}.
\]
Summing the preceding estimates over $\alpha$
and using \eqref{eq:iterate-source}, we obtain
\begin{align*}
 &H_Y(R_{l+1,n})+\sum_{l(\alpha)\le 2}\sup_{\fh}
 \|\w(\fh(\cdot),\cdot)^{2-j(\alpha)}
 V_{\fh}(\mathcal{Z}^\alpha\widetilde R_{l+1,n})\|_2\\
 &\quad\lesssim E^{p-1}M_n
 +\sum_{l(\alpha')\le 2}
 \|\w^{2-j(\alpha')}\mathcal{Z}^{\alpha'}G\|_{Y'}\\
 &\quad\le C(1+C_0E^{p-1})^p E^{p-1}M_n.
\end{align*}

\smallskip\noindent
\emph{(Step 4: Adjacent differences and completion of the induction)}
We next prove \eqref{eq:induction-low} at stage $l+1$.
Set $v_{l,-1}=0$ and put 
\[
 H_{l,n}=F_{\epsilon_l}(v_{l,n})-F_{\epsilon_l}(v_{l,n-1}).
\]
We have $\mathfrak{d}_n R_{l+1}=\Gs_0 H_{l,n}$,
also for $n=0$ since $F_{\epsilon_l}(0)=0$.
Since $\epsilon_l$ is independent of $n$, the two terms
in $H_{l,n}$ involve the same nonlinearity.
By Proposition \ref{prop:construct:free-weighted}
and \eqref{eq:induction-low},
\[
 \|\mathfrak{d}_n v_l\|_Y
 \lesssim \|\mathfrak{d}_n w\|_Y+\|\mathfrak{d}_n R_l\|_Y
 \lesssim (1+C_0E^{p-1})m_n.
\]
Thus \eqref{core:raw-difference} and \eqref{eq:iterate-bounds} give
\begin{align}
 \|H_{l,n}\|_{Y'}
 &\lesssim (M_{\R}(v_{l,n})+M_{\R}(v_{l,n-1}))^{p-1}
 \|\mathfrak{d}_n v_l\|_Y
 \lesssim (1+C_0E^{p-1})^pE^{p-1}m_n.
 \label{eq:iterate-source-difference}
\end{align}
Both $\mathfrak{d}_n R_{l+1}$ and
$\mathfrak{d}_n\widetilde R_{l+1}=\Gs_0(\omega^{-\delta}H_{l,n})$
have zero initial data. Applying \eqref{core:ret} and
\eqref{core:flux} with $m=0$, followed by
Proposition \ref{prop:construct:smooth}~(1) and
\eqref{eq:iterate-source-difference}, we obtain
\begin{align*}
 &\|\mathfrak{d}_n R_{l+1}\|_Y+
 \sup_{\fh}\|V_{\fh}(\mathfrak{d}_n\widetilde R_{l+1})\|_2\\
 &\quad\lesssim \|H_{l,n}\|_{Y'}+A_\delta(\omega^{-\delta}H_{l,n})
 \lesssim \|H_{l,n}\|_{Y'}
 \le C(1+C_0E^{p-1})^pE^{p-1}m_n,
\end{align*}
where $C$ may be enlarged to cover both inductive estimates,
including all implicit constants.
Choose $C_0> 1 \vee (2^pC)$ 
and then take $E$ sufficiently small
so that $C_0E^{p-1}\le 1$. 
Since
\[
 C(1+C_0E^{p-1})^p\le 2^p C<C_0,
\]
both \eqref{eq:induction-high} and \eqref{eq:induction-low}
hold at stage $l+1$. 
This completes the induction.

\smallskip\noindent
\emph{(Step 5: A linear estimate and uniform bounds)}
For an interval $I$, let $X(I)$ be the space of functions
$z\in Y(I)$ with $\D z\in C_b(I;\mh^{2/3})$, 
equipped with
\[
 \|z\|_{X(I)}=\|z\|_{Y(I)}+\sup_{t\in I}\|\D z(t)\|_{\mh^{2/3}}.
\]
Here the time derivative is understood 
in the sense of distributions.
We use an equivalent Banach norm on $Y(I)$ when necessary.
If $z$ solves $(\Pt^2-\Delta+1)z=H+G$ 
in Duhamel form
with initial time $t_0\in I$, 
then
\begin{equation}\label{eq:local-X-linear}
 \|z\|_{X(I)}\lesssim
 \|\D z(t_0)\|_{\mh^{2/3}}+\|H\|_{Y'(I)}+\|G\|_{L^1(I;L^2)}.
\end{equation}
Indeed, 
by a standard argument using the adjoint estimate
in Proposition \ref{prop:St:Lorentz}, 
we see that
\begin{equation}\label{eq:commuted-duhamel-map}
 \D\Gs_0:Y'\to C_b(\R;\mh^{1-\gamma})
 \quad\text{is bounded}.
\end{equation}
Since $1-\gamma>2/3$, 
\eqref{eq:local-X-linear} follows from the free estimate,
\eqref{eq:commuted-duhamel-map}, 
\eqref{core:ret} with $m=0$,
and Minkowski's inequality.

Write $X=X(\R)$.
Taking constant graphs in \eqref{eq:induction-low} gives
\[
 \sup_{t\in\R}
 \|\D(\mathfrak{d}_n R_l)(t)\|_{\mh^{1-\delta}}
 \lesssim E^{p-1}m_n.
\]
Since $1-\delta>2/3$, 
we have
$\|\mathfrak{d}_n R_l\|_X\lesssim E^{p-1}m_n$.
By the Cauchy--Schwarz inequality,
\[
 \sum_{n\in\Z}m_n
 \le\left(\sum_{n\in\Z}2^{-nh}\right)^{1/2}E
 \lesssim E.
\]
Summing the differences, 
we obtain
\[
 \|R_{l,n}\|_X
 \lesssim\sum_{j=0}^n\|\mathfrak{d}_j R_l\|_X
 \lesssim E^{p-1}\sum_{j=0}^n m_j
 \lesssim E^p.
\]
On the other hand, 
the free estimate and
Proposition \ref{prop:dyadic-approximation} give
\[
 \|w_n\|_X
 \lesssim\|\Phi_n\|_{\mh^{2/3}}
 \lesssim E.
\]
Since $v_{l,n}=w_n+R_{l,n}$,
these estimates and \eqref{eq:iterate-bounds} imply that
\begin{equation}\label{eq:uniform-X-decay}
 \sup_{l,n\in\Z}\bigl(\|v_{l,n}\|_X+M_{\R}(v_{l,n})\bigr)
 \lesssim E.
\end{equation}

\smallskip\noindent
\emph{(Step 6: Convergence of the iterates and proof of (2))}
We first show that the error due to regularization
tends to zero in $L^1L^2$, uniformly in $n$.
Put $\theta=a/(ph)\in(0,1)$.
Since $1/(2p)=(1-\theta)/2+\theta/r(p)$
and $|F_*(z)|\lesssim |z|^p$ for
$F_*=F$ or $F_\epsilon$, 
we have
\begin{equation}\label{eq:source-product}
 \|F_*(v(t))\|_2\lesssim
 \|v(t)\|_2^{p(1-\theta)}\|v(t)\|_{r(p)}^{p\theta}.
\end{equation}
In particular, \eqref{eq:uniform-X-decay} gives
\[
 \|F_*(v_{l,n}(t))\|_2\lesssim E^p\bra{t}^{-a}.
\]
On the other hand, 
the approximation estimate in Step 2 of
the proof of Proposition \ref{prop:core:nonlin} gives
\[
 \|(F_{\epsilon_l}-F)(v_{l,n}(t))\|_2
 \lesssim\epsilon_l^{p-1}\|v_{l,n}(t)\|_2
 \lesssim E\epsilon_l^{p-1}.
\]
Since $a>1$, 
we see from the dominated convergence theorem that 
\[
 e_l:=\sup_n\|(F_{\epsilon_l}-F)(v_{l,n})\|_{L^1L^2}
 \lesssim\int_\R
 \bigl(E\epsilon_l^{p-1}\wedge E^p\bra{t}^{-a}\bigr)\,dt
 \to 0 \quad \text{as $l \to \infty$.}
\]

Consider a second family $v'_{k,m}$ associated with data $\Psi$,
and denote the corresponding quantities by $\Psi_m$, $E'$ and $e'_k$.
Put $E_*=E+E'$.
In \eqref{eq:local-X-linear}, 
take $I=\R$, $t_0=0$,
$z=v_{l+1,n}-v'_{k+1,m}$,
\begin{align*}
 H&=F(v_{l,n})-F(v'_{k,m}),\\
 G&=(F_{\epsilon_l}-F)(v_{l,n})
    -(F_{\epsilon_k}-F)(v'_{k,m}).
\end{align*}
Then we have $\|G\|_{L^1L^2}\le e_l+e'_k$.
By \eqref{core:raw-difference} and \eqref{eq:uniform-X-decay},
\begin{align*}
 \|v_{l+1,n}-v'_{k+1,m}\|_X
 &\le C\|\Phi_n-\Psi_m\|_{\mh^{2/3}}
 +CE_*^{p-1}\|v_{l,n}-v'_{k,m}\|_X
 +C(e_l+e'_k).
\end{align*}
For fixed $n,m$, 
the joint upper limit
of $\|v_{l,n}-v'_{k,m}\|_X$ as $l,k\to\infty$
is finite by \eqref{eq:uniform-X-decay}
and unchanged when both indices are increased by one.
Taking this upper limit and choosing $E_*$ so small that
$CE_*^{p-1}\le 1/2$, 
we obtain
\[
 \limsup_{l,k\to\infty}\|v_{l,n}-v'_{k,m}\|_X
 \lesssim\|\Phi_n-\Psi_m\|_{\mh^{2/3}}.
\]

Taking the same family on both sides and $m=n$,
we see that $(v_{l,n})_{l\in \Z}$ is Cauchy in $X$.
Denote its limit by $u_n$.
For the two families the preceding estimate gives
\[
 \|u_n-u'_m\|_X\lesssim\|\Phi_n-\Psi_m\|_{\mh^{2/3}}.
\]
In particular, 
$(u_n)_n$ is Cauchy in $X$,
as $\Phi_n\to\Phi$ in $\mh^{2/3}$.
Let $u_\Phi$ be its limit.
Letting $n,m\to\infty$ gives \eqref{eq:global-low-stability}
and shows that $u_\Phi$ 
is independent of the approximating sequence.

\smallskip\noindent
\emph{(Step 7: Convergence in the energy space and uniqueness)}
The embedding $H^{2/3}\hookrightarrow L^{2p}$ holds
throughout the range $5/3<p\le 9/5$.
By Step 6 and the continuity of $F$ from $L^{2p}$ to $L^2$,
for each fixed $t$ we have
\[
 F(v_{l,n}(t))\to F(u_n(t))\quad(l\to\infty)
 \quad\text{and}\quad
 F(u_n(t))\to F(u_\Phi(t))\quad(n\to\infty)
\]
in $L^2$.
The integrable majorant $CE^p\bra{t}^{-a}$ in Step 6
also bounds $\|F(u_n(t))\|_2$.
Dominated convergence and $e_l\to 0$ therefore give
\begin{align*}
 F_{\epsilon_l}(v_{l,n})&\to F(u_n)
     \quad\text{in }L^1L^2\quad(l\to\infty),
 \\
 F(u_n)&\to F(u_\Phi)
     \quad\text{in }L^1L^2\quad(n\to\infty).
\end{align*}
By the energy estimate for $\Gs_0$ and
$\Phi_n\to\Phi$ in $\mh^1$, 
both passages to the limit
hold for the data vectors in $C_b(\R;\mh^1)$.
In particular, writing $u=u_\Phi$, 
we have
\[
 u_n=w_n+\Gs_0 F(u_n),
 \quad u=w[\Phi]+\Gs_0 F(u)
 \quad\text{and}\quad 
 \sup_{t\in\R}\|\D u(t)\|_{\mh^1}\lesssim E+E^p.
\]
The support bound $|x|\le\rho_n+|t|$ 
passes from $v_{l,n}$ to $u_n$.

Since $H^1\hookrightarrow L^{2p}$,
$F$ is locally Lipschitz continuous from $H^1$ to $L^2$.
Thus the uniqueness of solutions to \eqref{Ieq:2}
in $C_bH^1\cap C_b^1L^2$
follows from Gronwall's inequality.
By Proposition \ref{prop:dyadic-approximation},
we have
$\sup_n\|\Phi_n\|_{\mh^{s,h}}\lesssim E$.
Hence, taking $E$ sufficiently small,
we may apply the above construction to each $\Phi_n$.
Since $\D u_n(0)=\Phi_n$,
uniqueness implies that $u_n=u_{\Phi_n}$.

\smallskip\noindent
\emph{(Step 8: Decay and membership in $Z(p)$)}
Put $R_n=u_n-w_n$ and $R_\infty=u-w[\Phi]$.
For each fixed $t$ and each finite set $J\subset\Z$, 
Step 7 gives
\[
 \sum_{j\in J}\mathfrak{d}_jR_l(t)
 \to 
 \sum_{j\in J}\mathfrak{d}_jR(t)
 \quad\text{in }L^2\quad(l\to\infty),
 \qquad R=(R_n)_{n\in\Z}.
\]
Passing to an almost everywhere convergent subsequence
and applying Fatou's lemma, 
we see that
\eqref{eq:iterate-decay} holds with $R_l$ replaced by $R$.
First take $J=\{0,\ldots,n\}$.
The sum reduces to $R_n(t)$ and the right-hand side is $O(E^p)$.
Adding the free estimates in
Proposition \ref{prop:construct:free-weighted} gives
\[
 \bra{t}^h\|u_n(t)\|_{r(p)}
 +\rho^h\|\one_{\{|x|>\rho\}}u_n(t)\|_{r(p)}
 \lesssim E,\quad \rho\ge 4\bra{t}.
\]
As $u_n(t)\to u(t)$ in $L^2$, 
another application of
Fatou's lemma gives the decay estimates in (1).

To verify the closure condition in the definition of $Z(p)$,
we need convergence in $M(p)$.
For any $m>n$, 
take $J=\{n+1,\ldots,m\}$.
The first term in \eqref{eq:iterate-decay} now gives, 
after passage
to the limit in $l$,
\[
 \bra{t}^h\|R_m(t)-R_n(t)\|_{r(p)}
 \lesssim E^{p-1}
 \left(\sum_{j=n+1}^m2^{jh}m_j^2\right)^{1/2}.
\]
Letting $m\to\infty$ at fixed $t$ and using
$R_m(t)\to R_\infty(t)$ in $L^2$, we obtain the same bound
with $R_\infty$ in place of $R_m$ and the sum over $j>n$.
Taking the supremum in $t$ and using
Proposition \ref{prop:critical-decay:free} for the free part,
we find
\[
 M_{\R}(u-u_n)\lesssim\|\Phi-\Phi_n\|_{\mh^{s,h}}
 +E^{p-1}\left(\sum_{j>n}2^{jh}m_j^2\right)^{1/2}
 \to 0
\]
by Proposition \ref{prop:dyadic-approximation}.

Finally, for fixed $n$,
by \eqref{eq:induction-high} and \eqref{eq:induction-low},
we can apply Proposition \ref{prop:core:pointwise}(3)
to $(\widetilde R_{l,j})_{j\in\Z}$
with $A=C_0E^{p-1}$ and $J=\{0,\ldots,n\}$
as in Step 1.
Thus we obtain
\[
 \bra{t}^{h(\widetilde p)}\|R_{l,n}(t)\|_{2r(p)}
 \lesssim E^{p-1}
 \sum_{j=0}^n2^{j(3/4+1/(4r(p)))}m_j.
\]
This bound is uniform in $l$ and $t$.
Passing to the limit in $l$ as above and applying
Proposition \ref{prop:critical-decay:free} 
to the smooth data
$\Phi_n$ with $b=h(\widetilde p)$, 
we obtain
\[
 u_n|_{(-\infty,0]}\in M(p)\cap M(\widetilde p),
\]
since $r(\widetilde p)=2r(p)$.
These restrictions converge to $u|_{(-\infty,0]}$ in $M(p)$.
Thus $u\in Z(p)$, which completes the proof of (1).

\smallskip\noindent
\emph{(Step 9: Passage to the limit in the commuted equations)}
It remains to prove (3).
Fix $n\in\Z$ and put $G_l=F_{\epsilon_l}(v_{l,n})$.
By Step 7, we have
\[
 G_l\to F(u_n)
 \quad\text{in }L^1L^2\quad(l\to\infty),
\]
which implies that, for any $\alpha$ with $l(\alpha)\le 2$,
\[
 \w^{2-j(\alpha)}\mathcal{Z}^\alpha G_l
 \to
 \w^{2-j(\alpha)}\mathcal{Z}^\alpha F(u_n)
 \quad\text{in }\mathcal D'(\R\times\R^3).
\]
On the other hand, by \eqref{eq:iterate-source}, we have
\[
 \sup_{l\in\Z}
 \|\w^{2-j(\alpha)}\mathcal{Z}^\alpha G_l\|_{Y'}
 \lesssim E^{p-1}M_n.
\]
Thus the reflexivity of $Y'$ and the uniqueness
of the distributional limit imply that
\[
 \w^{2-j(\alpha)}\mathcal{Z}^\alpha G_l
 \rightharpoonup
 \w^{2-j(\alpha)}\mathcal{Z}^\alpha F(u_n)
 \quad\text{in }Y'.
\]
By the weak lower semicontinuity of an equivalent Banach norm
on $Y'$, we obtain
\begin{align*}
 \|\w^{2-j(\alpha)}\mathcal{Z}^\alpha F(u_n)\|_{Y'}
 &\lesssim\liminf_{l\to\infty}
 \|\w^{2-j(\alpha)}\mathcal{Z}^\alpha G_l\|_{Y'}
 \lesssim E^{p-1}M_n.
\end{align*}
Summing over $\alpha$ 
gives \eqref{eq:approx-sources-high}.

We next identify the limiting data in
\eqref{eq:iterate-commuted}.
For $l(\alpha)=1$ or $2$,
let $\Psi_{\alpha,n}$ be the right-hand side of
\eqref{eq:iterate-data-one} or \eqref{eq:iterate-data-two},
respectively, with
\[
 H(0)=F(f_n),\quad
 \Pt H(0)=F'(f_n)g_n
 \quad\text{and}\quad
 \nabla_x H(0)=F'(f_n)\nabla_x f_n.
\]
Set $\Psi_{\emptyset,n}=0$.
Since $\D v_{l,n}(0)=\Phi_n={}^t(f_n,g_n)$,
we have
\begin{align*}
 G_l(0)=F_{\epsilon_l}(f_n),\quad
 \Pt G_l(0)=F'_{\epsilon_l}(f_n)g_n
 \quad\text{and}\quad 
 \nabla_x G_l(0)=F'_{\epsilon_l}(f_n)\nabla_x f_n.
\end{align*}
Recall that for any $z\in\R$, 
\[
 F_{\epsilon_l}(z)\to F(z) 
 \quad\text{and}\quad 
 F'_{\epsilon_l}(z)\to F'(z)
 \quad(l\to\infty), 
\]
and that 
\[
 |F_{\epsilon_l}(z)|\lesssim |z|^p
 \quad\text{and}\quad 
 |F'_{\epsilon_l}(z)|\lesssim |z|^{p-1}.
\]
Since $f_n,g_n\in C_c^\infty(\R^3)$,
the dominated convergence theorem implies that
\begin{align*}
 G_l(0)&\to F(f_n)
 \quad\text{in }H^1,
    \\
 \Pt G_l(0)&\to F'(f_n)g_n
 \quad\text{in }L^2.
\end{align*}
Moreover, 
the polynomial coefficients in
\eqref{eq:iterate-data-one} and \eqref{eq:iterate-data-two}
and their first derivatives are bounded
on the fixed compact support of $\Phi_n$.
Consequently, 
we have 
\[
 \D(\mathcal{Z}^\alpha R_{l+1,n})(0)
 \to\Psi_{\alpha,n}
 \quad\text{in }\mh^1\quad(l\to\infty).
\]
In particular, 
\eqref{eq:iterate-initial} gives
\[
 \|\Psi_{\alpha,n}\|_{\mh^1}
 \lesssim E^{p-1}M_n.
\]

We now pass to the limit in \eqref{eq:iterate-commuted}.
Since $j(\alpha)\le 2$ and $\w\ge 1$,
multiplication by $\w^{j(\alpha)-2}$
is bounded on $Y'$.
Thus the weighted weak convergence established above
implies that
\[
 \mathcal{Z}^\alpha G_l
 \rightharpoonup\mathcal{Z}^\alpha F(u_n)
 \quad\text{in }Y'.
\]
It follows from \eqref{eq:commuted-duhamel-map} that
\[
 \D\Gs_0(\mathcal{Z}^\alpha G_l)
 \rightharpoonup
 \D\Gs_0(\mathcal{Z}^\alpha F(u_n))
 \quad\text{in }C_b(\R;\mh^{1-\gamma}).
\]
On the other hand, 
the free energy estimate gives
\begin{align*}
 &\sup_{t\in\R}
 \|U(t)\D(\mathcal{Z}^\alpha R_{l+1,n})(0)
 -U(t)\Psi_{\alpha,n}\|_{\mh^1}
 \lesssim
 \|\D(\mathcal{Z}^\alpha R_{l+1,n})(0)
 -\Psi_{\alpha,n}\|_{\mh^1}
 \to 0.
\end{align*}
Furthermore, 
since
$R_{l+1,n}=\Gs_0 G_l$ and $R_n=\Gs_0 F(u_n)$,
the energy estimate and Step 7 give
\[
 \sup_{t\in\R}
 \|\D(R_{l+1,n}-R_n)(t)\|_{\mh^1}
 \lesssim\|G_l-F(u_n)\|_{L^1L^2}
 \to 0.
\]
In particular,
$R_{l+1,n}\to R_n$ in $\mathcal D'(\R\times\R^3)$,
which implies that
\[
 \mathcal{Z}^\alpha R_{l+1,n}
 \to\mathcal{Z}^\alpha R_n
 \quad\text{in }\mathcal D'(\R\times\R^3).
\]
Hence, passing to the limit in
\eqref{eq:iterate-commuted}
in the sense of distributions, we obtain
\begin{equation}\label{eq:commuted-limit}
 \mathcal{Z}^\alpha R_n
 =w[\Psi_{\alpha,n}]
 +\Gs_0(\mathcal{Z}^\alpha F(u_n)).
\end{equation}
In particular,
$\D(\mathcal{Z}^\alpha R_n)\in C_b(\R;\mh^{1-\gamma})$.
Moreover, by \eqref{eq:commuted-duhamel-map}
and \eqref{eq:approx-sources-high}, we have
\begin{align*}
 \sup_{t\in\R}
 \|\D(\mathcal{Z}^\alpha R_n)(t)\|_{\mh^{1-\gamma}}
 &\lesssim\|\Psi_{\alpha,n}\|_{\mh^1}
 +\|\mathcal{Z}^\alpha F(u_n)\|_{Y'}
 \lesssim E^{p-1}M_n.
\end{align*}
Summing over $\alpha$ proves 
\eqref{eq:approx-energy-high} 
and completes the proof. 
\end{proof}

\section{Uniqueness for the incoming problem}\label{new:uniq}
We prove uniqueness for the incoming problem before constructing
the incoming wave operator.
The key observation is that the closure condition
in the definition of $Z(p)$ allows us to deduce
\[
 \bra{t}^h\|u(t)-w[\Phi_-](t)\|_{r(p)}\to 0
 \quad(t\to-\infty)
\]
from the corresponding convergence in $L^2$.
This decay property will be used to compare two solutions
with the same incoming data.
We continue to write $F(z)=\lambda |z|^{p-1}z$.

\begin{lem}\label{lem:tail:uniq}
For any sufficiently small real-valued 
$\Phi_-\in\mh^{s,h}$,
there is at most one solution of \eqref{Ieq:1} in $Z(p)$.
Every such solution satisfies
\[
 \lim_{t\to-\infty}\bra{t}^h\|u(t)-w[\Phi_-](t)\|_{r(p)}=0.
\]
\end{lem}

\begin{proof}
Put $r=r(p)$ and $\widetilde h=h(\widetilde p)$.
Recall that $r(\widetilde p)=2r$.
We first prove the decay assertion for any solution $u\in Z(p)$
of \eqref{Ieq:1} with $\Phi_-\in\mh^{s,h}$.
We use the smallness of $\Phi_-$ 
only in the comparison argument.

\smallskip\noindent
\emph{(Step 1: Convergence in the energy space)}
Since $u\in Z(p)$,
\eqref{eq:source-product} with $F_*=F$
and $\theta=a/(ph)$ implies that 
\[
 \|F(u(t))\|_2
 \lesssim \|u\|_{Z(p)}^p\bra{t}^{-a}
 \quad\text{for almost every }t\le 0.
\]
In particular, 
$F(u)\in L^1((-\infty,0];L^2)$
because $a>1$.
We also have $F(u)\in C(\R;L^2)$
by $H^1\hookrightarrow L^{2p}$.

For any $S\in\R$, 
the formula for $U(t)$ gives
\[
 \D(\Gs_S F(u))(t)
 =\int_S^t U(t-\tp){}^t(0,F(u(\tp)))\,d\tp.
\]
If $S_1<S_2\le 0$, the difference between the two data vectors
corresponding to $S_1$ and $S_2$ satisfies
\[
 \sup_{t\in\R}
 \|\D(\Gs_{S_1}F(u)-\Gs_{S_2}F(u))(t)\|_{\mh^1}
 \lesssim\int_{S_1}^{S_2}\|F(u(\tp))\|_2\,d\tp.
\]
Thus, 
as $S\to-\infty$,
$\Gs_S F(u)$ and $\Pt\Gs_S F(u)$
converge in $H^1$ and $L^2$, 
respectively,
uniformly in $t\in\R$.
The first limit agrees with $\Gs_- F(u)$
by the definition of $\Gs_-$.
Applying $U(-t)$ to the data vector in \eqref{Ieq:1}, 
we obtain
\begin{equation}\label{eq:incoming-energy-identity}
 \PP_tu=\Phi_-+\int_{-\infty}^t
 U(-\tp){}^t(0,F(u(\tp)))\,d\tp
 \quad\text{in }\mh^1,\quad t\in\R.
\end{equation}
In particular,
\begin{equation}\label{eq:incoming-energy-limit}
 \|\PP_tu-\Phi_-\|_{\mh^1}
 \lesssim\int_{-\infty}^t\|F(u(\tp))\|_2\,d\tp
 \to 0
 \quad\text{as }t\to-\infty.
\end{equation}

\smallskip\noindent
\emph{(Step 2: Decay of the difference from the free solution)}
Let $\mathcal M$ denote the closure of $M(p)\cap M(\widetilde p)$
in $M(p)$. When considering membership in these spaces,
we restrict functions to $(-\infty,0]$.
We first verify that $w[\Phi_-]\in\mathcal M$.
Choose real-valued smooth compactly supported data $\Psi_k$
converging to $\Phi_-$ in $\mh^{s,h}$.
Proposition \ref{prop:critical-decay:free}
with $b=h$ and $b=\widetilde h$ gives
$w[\Psi_k]\in M(p)\cap M(\widetilde p)$ for each $k$.
Moreover,
\[
 \|w[\Phi_-]-w[\Psi_k]\|_{M(p)}
 \lesssim\|\Phi_--\Psi_k\|_{\mh^{s,h}}\to 0.
\]
Consequently, $d=u-w[\Phi_-]$ belongs to $\mathcal M$.
By \eqref{eq:incoming-energy-limit},
we have 
\[
 \|d(t)\|_2\le\|\D d(t)\|_{\mh^1}
 =\|U(t)(\PP_tu-\Phi_-)\|_{\mh^1}\to 0
 \quad\text{as }t\to-\infty.
\]

Given $\varepsilon>0$, 
choose $g\in M(p)\cap M(\widetilde p)$
such that $\|d-g\|_{M(p)}<\varepsilon$.
Put $\theta=1/(r-1)$, 
so that
\[
 0<\theta<1,\qquad
 \frac{1}{r}=\frac{\theta}{2}+\frac{1-\theta}{2r}
 \quad\text{and}\quad
 h=(1-\theta)\widetilde h.
\]
To use the $L^2$ decay of $d$ and the $L^{2r}$ bound on $g$,
we observe that
\[
 |d|\le |d-g|+|d|^\theta|g|^{1-\theta}.
\]
Indeed, 
the last term is at least $|d|$ when $|d|\le|g|$
and at least $|g|$ otherwise.
H\"older's inequality therefore gives, 
for almost every $t\le 0$,
\begin{align*}
 \bra{t}^h\|d(t)\|_r
 &\le \bra{t}^h\|d(t)-g(t)\|_r
 +\|d(t)\|_2^\theta
  \braa{\bra{t}^{\widetilde h}\|g(t)\|_{2r}}^{1-\theta}
 \le\varepsilon+\|d(t)\|_2^\theta
                    \|g\|_{M(\widetilde p)}^{1-\theta}.
\end{align*}
Keeping $g$ fixed and letting $T\to\infty$, 
we obtain
\[
 \limsup_{T\to\infty}\esup_{t\le-T}\bra{t}^h\|d(t)\|_r
 \le\varepsilon.
\]

To remove the exceptional set of times,
we note that $d\in C(\R;L^2)$.
Thus Fatou's lemma implies that the function
\[
 t\mapsto\bra{t}^h\|d(t)\|_r
\]
is lower semicontinuous.
In particular,
\[
 \sup_{t\le-T}\bra{t}^h\|d(t)\|_r
 =\esup_{t\le-T}\bra{t}^h\|d(t)\|_r.
\]
Since $\varepsilon>0$ was arbitrary,
this proves the decay assertion.

\smallskip\noindent
\emph{(Step 3: Comparison on a past half-line)}
Let $u,v\in Z(p)$ solve \eqref{Ieq:1} with the same data $\Phi_-$
and put $z=u-v$.
For $T>0$, define
\[
 M_{(-\infty,-T]}=\sup_{t\le-T}\bra{t}^h
          \braa{\|u(t)\|_r+\|v(t)\|_r}.
\]
By Step 2 and Proposition \ref{prop:critical-decay:free},
\begin{align*}
 M_{(-\infty,-T]}
 &\le 2\sup_{t\le-T}\bra{t}^h\|w[\Phi_-](t)\|_r+o(1)
 \le C\|\Phi_-\|_{\mh^{s,h}}+o(1)
 \quad\text{as }T\to\infty.
\end{align*}
Here the error may depend on $u$ and $v$.

Fix $S<-T$ and put $I=[S,-T]$ and $H=F(u)-F(v)$.
By $H^1\hookrightarrow L^\nu$ and the boundedness of $I$,
\[
 \|z\|_{Y(I)}
 \lesssim |I|^{1/\mu}\sup_{t\in I}\|z(t)\|_{H^1}<\infty.
\]
Applying \eqref{core:raw-difference} to $\one_Iu$ and $\one_Iv$
and using $F(0)=0$, 
we obtain
\[
 \|H\|_{Y'(I)}
 \lesssim M_{(-\infty,-T]}^{p-1}\|z\|_{Y(I)}.
\]
Subtracting \eqref{eq:incoming-energy-identity} 
at times $t$ and $S$
for each solution and taking the difference, 
we have
\[
 z(t)=w[\D z(S)](t-S)+(\Gs_S H)(t),\quad t\in I.
\]
Applying \eqref{eq:local-X-linear} with $G=0$,
we obtain
\begin{align*}
 \|z\|_{Y(I)}
 &\le C\braa{\|\D z(S)\|_{\mh^{2/3}}+\|H\|_{Y'(I)}}\\
 &\le C_1\|\PP_S z\|_{\mh^1}
      +C_2M_{(-\infty,-T]}^{p-1}\|z\|_{Y(I)},
\end{align*}
where the constants are independent of $S$ and $T$.
In the last line we used $\D z(S)=U(S)\PP_S z$
and $\mh^1\hookrightarrow\mh^{2/3}$.

Taking $\|\Phi_-\|_{\mh^{s,h}}$ sufficiently small
and then choosing $T$ sufficiently large,
we may assume that $C_2M_{(-\infty,-T]}^{p-1}\le 1/2$.
Absorbing the last term gives
\[
 \|z\|_{Y([S,-T])}\le 2C_1\|\PP_S z\|_{\mh^1}.
\]
By \eqref{eq:incoming-energy-limit},
\[
 \|\PP_S z\|_{\mh^1}
 \le\|\PP_Su-\Phi_-\|_{\mh^1}
    +\|\PP_Sv-\Phi_-\|_{\mh^1}
 \to 0
 \quad\text{as }S\to-\infty.
\]
For any fixed $S_0<-T$ and $S<S_0$, 
we have
$\|z\|_{Y([S_0,-T])}\le\|z\|_{Y([S,-T])}$.
Letting $S\to-\infty$ shows that $z=0$ almost everywhere
on $(-\infty,-T]\times\R^3$.
By continuity, $z(t)=0$ in $H^1$ for every $t\le-T$
and $\D z(-T)=0$.

Finally, 
\eqref{eq:incoming-energy-identity} gives
\[
 \D z(t)=\int_{-T}^t U(t-\tp){}^t(0,H(\tp))\,d\tp,
 \quad t\ge-T.
\]
Since $F$ is locally Lipschitz continuous from $H^1$ to $L^2$,
Gronwall's inequality gives $z=0$ on $[-T,\infty)$,
which completes the proof.
\end{proof}

\section{Scattering states and convergence of 
the profile}\label{new:tail}
Throughout this section, time derivatives are understood
in the sense of distributions unless otherwise stated.
Let $\Phi\in\mh^{s,h}$ be real-valued and sufficiently small,
and let $u=u_\Phi$ be the solution 
of Lemma \ref{lem:construct:cauchy}.
We first construct the scattering states in the energy space.
We then estimate the integrals representing the differences
between these states and the profile $\PP_tu$.
At $t=0$ we shall recover the full weight $h$ of the initial data.
As $t\to\pm\infty$, 
the decay of a boundary term will determine
the range of weights for strong convergence.

\subsection{Scattering in the energy space}
Put $r=r(p)$ and let $E$ be as in
Proposition \ref{prop:dyadic-approximation}.
Applying the spatial interpolation inequality 
\eqref{eq:source-product} at each time
and using Lemma \ref{lem:construct:cauchy}(1), 
we obtain
\begin{equation}\label{eq:source-decay}
 \|F(u(t))\|_2
 \lesssim E^{p(1-\theta_0)}
          \braa{E\bra{t}^{-h}}^{p\theta_0}
 =E^p\bra{t}^{-a},
 \quad \theta_0=\frac{a}{ph}.
\end{equation}
In particular, 
$F(u)\in L^1(\R;L^2)$, since $a>1$.
Applying $\D$ to \eqref{Ieq:2} 
and then acting by $U(-t)$ gives
\begin{equation}\label{eq:initial-profile-energy}
 \PP_tu=\Phi+\int_0^t U(-\tp){}^t(0,F(u(\tp)))\,d\tp
 \quad\text{in }\mh^1.
\end{equation}
The uniform boundedness 
of the free group on $\mh^1$ implies that
the following integrals converge absolutely in $\mh^1$.
We set
\[
 \Phi_\pm=\Phi+\int_0^{\pm\infty}
 U(-\tp){}^t(0,F(u(\tp)))\,d\tp.
\]
We call $\Phi_-$ and $\Phi_+$ the input data and
the output data of $u$, 
respectively.
For $t\ge 0$ put $I_t^+=[t,\infty)$,
and for $t\le 0$ put $I_t^-=(-\infty,t]$.
Then
\[
 \|\PP_tu-\Phi_\pm\|_{\mh^1}
 \lesssim\int_{I_t^\pm}\|F(u(\tp))\|_2\,d\tp
 \lesssim E^p\bra{t}^{1-a}\to 0
 \quad\text{as }t\to\pm\infty.
\]

For a real-valued $v\in C^1(\R;\Scp)$,
write
\[
 a_t[v]=\mathcal J\PP_t v
 =\frac{1}{2}e^{-it\bra{\xi}}
 \braa{\bra{\xi}\widehat v(t)-i\widehat{\Pt v}(t)}.
\]
For an interval $I$ and $H\in L^1(I;L^2)$, 
define
\[
 B_I(H)(\xi)=\int_I e^{-i\tp\bra{\xi}}\widehat H(\tp,\xi)\,d\tp
 \quad\text{in }L^2_\xi.
\]
The formula for $U(t)$ gives
\[
 \mathcal J\braa{U(-\tp){}^t(0,F(u(\tp)))}
 =-\frac{i}{2} e^{-i\tp\bra{\xi}}\widehat{F(u)}(\tp).
\]
Writing $\mathcal N_\pm(\Phi)=\Phi_\pm-\Phi$, 
we conclude that
\begin{align}
 \mathcal J\mathcal N_\pm(\Phi)
 &=\mp\frac{i}{2} B_{I_0^\pm}(F(u)),
 \label{eq:states-halfwave}\\
 \mathcal J(\PP_tu-\Phi_\pm)
 &=\pm\frac{i}{2} B_{I_t^\pm}(F(u)).
 \label{eq:profile-halfwave}
\end{align}
Thus both problems reduce to estimating the same integral
with different choices of the endpoint $t$.

We shall also use $B_I$ for derivatives of the nonlinearity.
The adjoint estimate in Proposition \ref{prop:St:Lorentz}
and Plancherel's theorem imply that
\begin{equation}\label{eq:sharp-states-adjoint}
 \|\bra{\xi}^{-\gamma}B_I(H)\|_2
 \lesssim\|H\|_{Y'(I)}
\end{equation}
for any smooth compactly supported $H$, uniformly in $I$.
By density, $B_I$ extends to a bounded linear map
from $Y'(I)$ to $L^2(\R^3,\bra{\xi}^{-2\gamma}\,d\xi)$.
Moreover, for any $H\in Y'(I)$ and $\varphi\in\Sc$,
we have
\[
 \int_{\R^3}B_I(H)(\xi)\overline{\varphi(\xi)}\,d\xi
 =\int_I\int_{\R^3}
 H(\tp,x)
 \overline{(e^{i\tp\bra{\xi}}\varphi)^\vee(x)}
 \,dx\,d\tp.
\]
Indeed, 
the adjoint estimate in
Proposition \ref{prop:St:Lorentz}
implies by duality that
\[
 \|(e^{i\tp\bra{\xi}}\varphi)^\vee\|_{Y(I)}
 \lesssim\|\bra{\xi}^\gamma\varphi\|_2.
\]
Thus the identity follows from Plancherel's theorem
and a density argument.
In particular, 
the two definitions of $B_I$ agree on
$L^1(I;L^2)\cap Y'(I)$.

\subsection{Boundary values and boost identities}
Let $(\Phi_n)_{n\in\Z}$ 
be the approximating sequence for $\Phi$
from Proposition \ref{prop:dyadic-approximation}, 
and let
$u_n=u_{\Phi_n}$ be the corresponding solution from
Lemma \ref{lem:construct:cauchy}.
By Proposition \ref{prop:dyadic-approximation},
$\sup_n\|\Phi_n\|_{\mh^{s,h}}\lesssim E$.
We take $E$ small enough for Lemma \ref{lem:construct:cauchy}
to apply to every $\Phi_n$.
Fix $n$ and put $G=F(u_n)$.
Applying Lemma \ref{lem:construct:cauchy}(3) to
spatial derivatives of $R_n$ of order at most two and adding the
smooth free solution $w_n$ gives
\[
 u_n\in C_bH^{3-\gamma}\cap C_b^1H^{2-\gamma}
 \subset C_bL^\infty .
\]
By the support property established in Step 7
of the proof of Lemma \ref{lem:construct:cauchy},
$u_n$ and its first derivatives are supported
in a fixed spatial ball on any bounded time interval.

In the following formulas 
we use $\mathcal{Z}_0=\mathrm{Id}$ to include
the undifferentiated source along with its spatial derivatives
and Lorentz boosts. 
For any $q\in\{0,2,3,4,5,6,7\}$ and $k=1,2,3$,
we have
\begin{equation}\label{eq:fixed-n-source-trace}
  \mathcal{Z}_q G,\ x_k\mathcal{Z}_q G\in C(\R;L^2).
\end{equation}
Indeed, 
since $F\in C^1(\R)$ and $F(0)=0$,
we have $G\in C_bL^2$ and $F'(u_n)\in C_bL^\infty$.
For $q\ne 0$, 
we use the chain rule
$\mathcal{Z}_q G=F'(u_n)\mathcal{Z}_q u_n$.
The assertion then follows from the support property above.
\\

Put $K_j=\bra{\xi}\partial_{\xi_j}$ and
\[
  Q_j[H](t)=e^{-it\bra{\xi}}\widehat{x_jH(t)}.
\]
We first compute the boundary term that arises when we
differentiate the half-wave profile in $\xi$.
The operator $K_j$ differentiates both the Fourier transform
and the phase in $a_t[v]$.
Suppose that $v\in C^1(\R;\Scp)$ and $H\in C(\R;\Scp)$
satisfy
\[
 (\Pt^2-\Delta+1)v=H
 \quad\text{in }\mathcal D'(\R\times\R^3).
\]
Then $v\in C^2(\R;\Scp)$ and $L_jv\in C^1(\R;\Scp)$.
By direct computation, 
we obtain
\begin{align*}
  2K_j a_t[v]
  &=e^{-it\bra{\xi}}
  \Bigl(
    -it\xi_j\bra{\xi}\widehat v
    -t\xi_j\widehat{\Pt v}
    +\xi_j\widehat v
    +\bra{\xi}^2\partial_{\xi_j}\widehat v
    -i\bra{\xi}\partial_{\xi_j}\widehat{\Pt v}
  \Bigr).
\end{align*}
On the other hand, 
since
\[
  L_jv=t\partial_jv+x_j\Pt v
  \quad\text{and}\quad
  \Pt L_jv=\partial_jv+t\partial_j\Pt v+x_j\Pt^2v,
\]
we have 
\begin{align*}
  2a_t[L_jv]
  &=e^{-it\bra{\xi}}
  \Bigl(
    it\xi_j\bra{\xi}\widehat v
    +i\bra{\xi}\partial_{\xi_j}\widehat{\Pt v}
    +\xi_j\widehat v
    +t\xi_j\widehat{\Pt v}
    +\partial_{\xi_j}\widehat{\Pt^2v}
  \Bigr).
\end{align*}
Adding these two identities and using the equation for $v$,
we obtain
\begin{align*}
  2K_j a_t[v]+2a_t[L_jv]
  &=e^{-it\bra{\xi}}
    \Bigl(
      2\xi_j\widehat v
      +\bra{\xi}^2\partial_{\xi_j}\widehat v
      +\partial_{\xi_j}\widehat{\Pt^2v}
    \Bigr)\\
  &=e^{-it\bra{\xi}}\partial_{\xi_j}
    \bigl(\bra{\xi}^2\widehat v+\widehat{\Pt^2v}\bigr)\\
  &=e^{-it\bra{\xi}}\partial_{\xi_j}\widehat H
   =-i e^{-it\bra{\xi}}\widehat{x_jH}.
\end{align*}
Thus
\begin{equation}\label{eq:boost-profile-face}
  K_j a_t[v]+a_t[L_jv]
  =-\frac{i}{2} Q_j[H](t)
  \quad\text{in }\Scp_\xi.
\end{equation}

We next derive the corresponding identity for $B_J(H)$
on a bounded interval $J$.
Let $H=\mathcal{Z}_q G$ with $q\in\{0,2,3,4,5,6,7\}$.
Differentiating in the sense of distributions, 
we have
\begin{align*}
  \Pt Q_k[H](t)
  &=-i\bra{\xi}e^{-it\bra{\xi}}\widehat{x_kH}
    +e^{-it\bra{\xi}}\widehat{x_k\Pt H}
  =e^{-it\bra{\xi}}
    \bigl(
      \bra{\xi}\partial_{\xi_k}\widehat H
      +i\partial_{\xi_k}\widehat{\Pt H}
    \bigr).
\end{align*}
On the other hand,
\begin{align*}
  K_k(e^{-it\bra{\xi}}\widehat H)
  &=e^{-it\bra{\xi}}
    \bigl(
      -it\xi_k\widehat H
      +\bra{\xi}\partial_{\xi_k}\widehat H
    \bigr),\\
  e^{-it\bra{\xi}}\widehat{L_kH}
  &=e^{-it\bra{\xi}}
    \bigl(
      it\xi_k\widehat H
      +i\partial_{\xi_k}\widehat{\Pt H}
    \bigr).
\end{align*}
Adding the last two identities gives
\[
  \Pt Q_k[H]
  =K_k(e^{-it\bra{\xi}}\widehat H)
   +e^{-it\bra{\xi}}\widehat{L_kH}.
\]
By \eqref{eq:approx-sources-high}, we have
$H,L_kH\in Y'$.
For any $\psi\in\Sc_\xi$, we have
\[
 K_k^*\psi=-\partial_{\xi_k}(\bra{\xi}\psi)
 \in\Sc_\xi.
\]
Hence, 
by the argument in the preceding subsection,
the right-hand side is locally integrable in time
when paired with $\psi$.
Moreover, 
\eqref{eq:fixed-n-source-trace} gives
$Q_k[H]\in C(\R;L^2_\xi)$.
Consequently, 
the function
\[
 t\mapsto
 \int_{\R^3}Q_k[H](t,\xi)\overline{\psi(\xi)}\,d\xi
\]
is locally absolutely continuous.
Applying the fundamental theorem of calculus
on $J=[t_0,t_1]$
and using the arbitrariness of $\psi$, we obtain
\begin{equation}\label{eq:boost-finite-faces}
 K_k B_J(H)
 =Q_k[H](t_1)-Q_k[H](t_0)-B_J(L_kH)
 \quad\text{in }\Scp_\xi.
\end{equation}

\subsection{Estimates for the commuted sources}
Let $q\in\{0,2,3,4,5,6,7\}$ and write $G_n=F(u_n)$.
In order to apply \eqref{eq:boost-finite-faces}
to a half-line,
we need to show that 
\[
 \|Q_j[\mathcal{Z}_qG_n](t)\|_2
 =\|x_j\mathcal{Z}_qG_n(t)\|_2\to 0
 \quad\text{as }t\to\pm\infty
\]
for each fixed $n$ and every $j=1,2,3$.
For the interpolation argument in the next subsection,
we also need to specify how the estimate depends on $n$.

Define $\beta_p$ and $r_f$ by
\[
 \beta_p=3p-5
 \quad\text{and}\quad
 \frac{1}{r_f}=\frac{1}{2}-\frac{p-1}{r}.
\]
Then
\[
 \frac{1}{r_f}=\frac{1}{2}-\frac{\beta_p}{3}
 \quad\text{and}\quad
 (p-1)h+\beta_p=a.
\]
In particular,
$0<\beta_p\le 2/5$ and
$k:=5\beta_p/3\le 2/3$.
We keep these exponents for the rest of this section.

\begin{prop}\label{prop:tail:f12}
For $n\in\Z$ and $t\in\R$,
set
\[
  b_q(t)=\sum_{j=1}^3\|x_j\mathcal{Z}_q G_n(t)\|_2.
\]
Then we have
\begin{equation}\label{tail:fixed-f2}
  b_q(t)\lesssim E^{p-1}M_n\bra{t}^{1-a}
\end{equation}
and
\begin{equation}\label{tail:fixed-decay}
  \bra{t}^{\beta_p}\|\mathcal{Z}_q u_n(t)\|_{r_f}
  +\bra{t}^{\beta_p-1}\|\bra x \mathcal{Z}_q u_n(t)\|_{r_f}
  \lesssim M_n.
\end{equation}
\end{prop}

\begin{proof}
\smallskip\noindent
\emph{(Step 1: A weighted estimate for a free half-wave)}
We claim that for either sign,
\begin{equation}\label{eq:one-moment}
 \bra{t}^{\beta_p}\|e^{\pm it\omega}f\|_{r_f}
 +\bra{t}^{\beta_p-1}\|\bra x e^{\pm it\omega}f\|_{r_f}
 \lesssim \|f\|_{H^{k,1}} .
\end{equation}
Estimate \eqref{eq:one-moment} follows from
Proposition \ref{prop:critical-decay:free}
with $b=\beta_p$, 
the Sobolev embedding
$H^{\beta_p}\hookrightarrow L^{r_f}$
and an elementary computation in Fourier space
using the identity
\[
 x_j e^{\pm it\omega}f=e^{\pm it\omega}(x_j f)
 \mp t e^{\pm it\omega}
 \big((\xi_j/\bra\xi)\widehat f\big)^\vee.
\]
By duality, 
we also have
\begin{equation}\label{eq:one-moment-dual}
 \|\bra\xi^{-k}Q_j[H](t)\|_{H^{-1}_\xi}
 \lesssim \bra{t}^{1-\beta_p}\|H(t)\|_{r_f'}.
\end{equation}
Indeed, 
this is the adjoint estimate for
$A\mapsto x_j(e^{it\bra\xi}\bra\xi^{-k}A)^\vee$ from
$H^1_\xi$ to $L^{r_f}$.

\smallskip\noindent
\emph{(Step 2: Absorption of the boundary term)}
Put $v=\mathcal{Z}_q u_n$ and $\Psi_t=\PP_t v$.
Recall that $k=5\beta_p/3\le 2/3$.
In particular, $k+2\le s_2$ and $k\le 1-\gamma$.
For any $\alpha$ with $l(\alpha)\le 2$, the function $\mathcal{Z}^\alpha w_n$
is a free solution. By \eqref{eq:free-trace-weight} with $m=0$
and Proposition \ref{prop:dyadic-approximation}, we have
\begin{align*}
 \|\D(\mathcal{Z}^\alpha w_n)(t)\|_{\mh^k}
 &\lesssim \|\D(\mathcal{Z}^\alpha w_n)(0)\|_{\mh^k}
 \lesssim \|\Phi_n\|_{\mh^{k+l(\alpha),j(\alpha)}}
 \lesssim \|\Phi_n\|_{\mh^{s_2,2}}
 \lesssim M_n.
\end{align*}
For the nonlinear part, \eqref{eq:approx-energy-high} gives
\[
 \|\D(\mathcal{Z}^\alpha R_n)(t)\|_{\mh^k}
 \lesssim E^{p-1}M_n.
\]
Thus, by \eqref{eq:real-data-halfwave-norm} with $b=0$
and the uniform boundedness of $U(-t)$ on $\mh^k$,
\[
 \|\bra\xi^{k-1}a_t[\mathcal{Z}^\alpha u_n]\|_2
 \lesssim \|\D(\mathcal{Z}^\alpha u_n)(t)\|_{\mh^k}
 \lesssim M_n.
\]
Since $(\Pt^2-\Delta+1)v=\mathcal{Z}_q G_n$,
\eqref{eq:boost-profile-face} gives
\[
  \bra{\xi}\partial_{\xi_j}a_t[v]
  =-a_t[L_jv]-\frac{i}{2} Q_j[\mathcal{Z}_q G_n](t).
\]
Hence, 
by the product rule,
\begin{align*}
  \partial_{\xi_j}
  \bigl(\bra{\xi}^{k-1}a_t[v]\bigr)
  &=(k-1)\xi_j\bra{\xi}^{k-3}a_t[v]
  -\bra{\xi}^{k-2}a_t[L_jv]
  -\frac{i}{2}\bra{\xi}^{k-2}Q_j[\mathcal{Z}_q G_n](t).
\end{align*}
Since $v=\mathcal{Z}_q u_n$ 
and $L_jv=L_j\mathcal{Z}_q u_n$,
the first two terms on the right-hand side
are bounded in $L^2_\xi$ by $CM_n$.
For the last term, 
since $k\le 2/3$, 
we have
\[
 \|\bra{\xi}^{k-2}Q_j[\mathcal{Z}_q G_n](t)\|_2
 \le \|x_j\mathcal{Z}_q G_n(t)\|_2
 \le b_q(t)<\infty
\]
by \eqref{eq:fixed-n-source-trace}.
Consequently,
we obtain 
\[
  \|\bra{\xi}^{k-1}a_t[v]\|_{H^1_\xi}
  \lesssim M_n+b_q(t).
\]
Writing $\Psi_t={}^t(f_t,g_t)$ and recalling that
$a_t[v]=\mathcal J\Psi_t$,
we obtain from \eqref{eq:real-data-halfwave-norm}
with $b=1$ that
\[
 \|\Psi_t\|_{\mh^{k,1}}
 \lesssim M_n+b_q(t).
\]
By the definition of $\Psi_t$, 
we have
\[
 v(t)=w[\Psi_t](t)
 =\frac{1}{2} e^{it\omega} (f_t-i\oi g_t)
 +\frac{1}{2} e^{-it\omega}(f_t+i\oi g_t).
\]
Since $\|\oi g_t\|_{H^{k,1}}=\|g_t\|_{H^{k-1,1}}$,
applying \eqref{eq:one-moment} to both half-waves yields
\begin{equation}\label{eq:fixed-before-absorption}
 \bra{t}^{\beta_p}\|v(t)\|_{r_f}
 +\bra{t}^{\beta_p-1}\|\bra x v(t)\|_{r_f}
 \lesssim \|\Psi_t\|_{\mh^{k,1}}
 \lesssim M_n+b_q(t).
\end{equation}
Using $|\mathcal{Z}_q G_n|\lesssim |u_n|^{p-1}|v|$
and $1/2=(p-1)/r+1/r_f$, 
we obtain
\begin{align*}
 b_q(t)&\lesssim \|u_n(t)\|_r^{p-1}\|\bra x v(t)\|_{r_f}\\
 &\lesssim (E\bra{t}^{-h})^{p-1}\bra{t}^{1-\beta_p}(M_n+b_q(t))
 =E^{p-1}\bra{t}^{1-a}(M_n+b_q(t)).
\end{align*}
Here we used Lemma \ref{lem:construct:cauchy}(1)
and $(p-1)h+\beta_p=a$.
Since $a>1$, 
taking $E$ sufficiently small allows us to absorb
the term containing $b_q(t)$ uniformly in $n$ and $t$.
This proves \eqref{tail:fixed-f2}.
Substituting this bound 
into \eqref{eq:fixed-before-absorption}
gives \eqref{tail:fixed-decay}.
\end{proof}

\subsection{Interpolation of the integrals on a half-line}
For $t\ge 0$, 
write $B_t=B_{[t,\infty)}$ and put
\[
 D_{\mathcal{Z}_q,n}(t)=B_t(\mathcal{Z}_q G_n)
 \quad\text{and}\quad
 W_j(t)=Q_j[F(u)](t).
\]
We refer to the integrals $B_t(H)$ as tails.
For now we regard $W_j(t)$ as a tempered distribution in $\xi$.
We shall estimate the integrals for $u_n$ in a stronger norm
and their differences from the limiting integrals in a weaker norm.
The identity \eqref{eq:boost-finite-faces} allows us to compare
the boost terms without estimating derivatives of $F(u)-F(u_n)$.

\begin{prop}\label{prop:tail:face}
For each $t\ge 0$ and $q\in\{0,2,3,4,5,6,7\}$,
$D_{\mathcal{Z}_q,n}(t)$ converges in $\Scp_\xi$ as $n\to\infty$
to a distribution $D_{\mathcal{Z}_q}(t)$.
Then we have for any $j=1,2,3$,
\begin{align}
 D_{\mathcal{Z}_0}(t)&=B_t(F(u)),\quad
 D_{\partial_j}(t)=i\xi_jD_{\mathcal{Z}_0}(t) \quad\text{and}\quad
 D_{L_j}(t)=-K_jD_{\mathcal{Z}_0}(t)-W_j(t),
 \label{eq:true-tail}
\end{align}
and 
\begin{align}
 A_h(t)&:=\sum_{q\in\{0,2,3,4,5,6,7\}}
 \|\bra\xi^{h-1-\gamma}D_{\mathcal{Z}_q}(t)\|_{H^{h-1}_\xi}
 \lesssim E^p \quad\text{and}\quad A_h(t)\to 0\quad(t\to\infty).
 \label{eq:tail-A}
\end{align}
\end{prop}

\begin{proof}
\smallskip\noindent
\emph{(Step 1: The high norm of the approximating tails)}
Define $X_-$ and $X_+$ by the norms
\[
 \|D\|_{X_\pm}=\|\bra\xi^{\pm 1-\gamma}D\|_{H^{\pm 1}_\xi}.
\]
For fixed $n$, 
\eqref{tail:fixed-f2} gives $\|Q_j[\mathcal{Z}_q G_n](t)\|_2\to 0$
as $t\to\infty$. 
Moreover, 
\eqref{eq:approx-sources-high} shows that
$\mathcal{Z}_q G_n,\partial_j\mathcal{Z}_q G_n,L_j\mathcal{Z}_q G_n$ belong to $Y'$. 
Their norms on
$[t,\infty)$ tend to zero 
since the time Lorentz fine index is finite.
Fix $t\ge 0$ and let $S>t$.
Applying \eqref{eq:boost-finite-faces}
with $J=[t,S]$ and $H=\mathcal{Z}_q G_n$, 
we obtain
\begin{align*}
  K_jB_{[t,S]}(\mathcal{Z}_q G_n)
  &=Q_j[\mathcal{Z}_q G_n](S)-Q_j[\mathcal{Z}_q G_n](t)
  -B_{[t,S]}(L_j\mathcal{Z}_q G_n).
\end{align*}
For $H=\mathcal{Z}_q G_n$ or $L_j\mathcal{Z}_q G_n$,
\eqref{eq:sharp-states-adjoint} gives
\begin{align*}
  \|\bra{\xi}^{-\gamma}
  (B_{[t,S]}(H)-B_t(H))\|_2
  &=\|\bra{\xi}^{-\gamma}B_{[S,\infty)}(H)\|_2
  \lesssim\|\one_{[S,\infty)}H\|_{Y'}
  \to 0
\end{align*}
as $S\to\infty$.
In particular, $B_{[t,S]}(H)\to B_t(H)$ in $\Scp_\xi$.
Since $K_j$ is continuous on $\Scp_\xi$
and $Q_j[\mathcal{Z}_q G_n](S)\to 0$ in $L^2_\xi$,
letting $S\to\infty$ gives
\begin{equation}\label{eq:halfline-boost}
 K_jD_{\mathcal{Z}_q,n}(t)
 =-B_t(L_j\mathcal{Z}_q G_n)-Q_j[\mathcal{Z}_q G_n](t)
 \quad\text{in }\Scp_\xi.
\end{equation}
For the spatial derivatives, 
we have
\[
 i\xi_jD_{\mathcal{Z}_q,n}(t)
 =B_t(\partial_j\mathcal{Z}_q G_n)
 \quad\text{in }\Scp_\xi.
\]
This follows directly from the duality representation
of $B_t$ in Subsection 6.1 and the identity
$\widehat{\partial_j H}=i\xi_j\widehat H$.
The product rule now gives
\begin{align*}
 \|D_{\mathcal{Z}_q,n}(t)\|_{X_+}
 &\lesssim\|\bra\xi^{-\gamma}D_{\mathcal{Z}_q,n}(t)\|_2
 +\sum_{j=1}^3
 \left(\|\bra\xi^{-\gamma}\xi_jD_{\mathcal{Z}_q,n}(t)\|_2
 +\|\bra\xi^{-\gamma}K_jD_{\mathcal{Z}_q,n}(t)\|_2\right).
\end{align*}
Since $\gamma>0$, Plancherel's theorem gives
\[
 \sum_{j=1}^3
 \|\bra{\xi}^{-\gamma}Q_j[\mathcal{Z}_q G_n](t)\|_2
 \le \sum_{j=1}^3\|x_j\mathcal{Z}_q G_n(t)\|_2
 =b_q(t).
\]
Thus, 
by the identities for $K_jD_{\mathcal{Z}_q,n}(t)$
and $\xi_jD_{\mathcal{Z}_q,n}(t)$ above
and \eqref{eq:sharp-states-adjoint},
we obtain
\[
 \|D_{\mathcal{Z}_q,n}(t)\|_{X_+}
 \lesssim
 \sum_{l(\alpha)\le 2}
 \|\one_{[t,\infty)}\mathcal{Z}^\alpha G_n\|_{Y'}
 +b_q(t).
\]
By \eqref{eq:approx-sources-high}, $\w\ge 1$ and \eqref{tail:fixed-f2},
this expression is bounded by $CE^{p-1}M_n$.
Each term tends to zero as $t\to\infty$ for fixed $n$.
Thus
\[
 \sup_{t\ge 0}\|D_{\mathcal{Z}_q,n}(t)\|_{X_+}
 \lesssim E^{p-1}M_n
 \quad\text{and}\quad
 \lim_{t\to\infty}\|D_{\mathcal{Z}_q,n}(t)\|_{X_+}=0.
\]

\smallskip\noindent
\emph{(Step 2: Approximation of the limiting tails)}
Define $D_{\mathcal{Z}_q}(t)$ by \eqref{eq:true-tail}
in $\Scp_\xi$.
By Lemma \ref{lem:construct:cauchy}(1), (2)
and Proposition \ref{prop:dyadic-approximation},
we have
\[
 M_{\R}(u)+M_{\R}(u_n)\lesssim E
\]
and
\[
 \sup_{t\in\R}\|u(t)-u_n(t)\|_2+\|u-u_n\|_Y
 \lesssim\|\Phi-\Phi_n\|_{\mh^{2/3}}\lesssim m_n.
\]
Since
\[
 D_{\mathcal{Z}_0}(t)-D_{\mathcal{Z}_0,n}(t)
 =B_t(F(u)-F(u_n)),
\]
it follows from \eqref{eq:sharp-states-adjoint}
and \eqref{core:raw-difference} that
\begin{align*}
 \|\bra{\xi}^{-\gamma}
 (D_{\mathcal{Z}_0}(t)-D_{\mathcal{Z}_0,n}(t))\|_2
 &\lesssim \|F(u)-F(u_n)\|_{Y'}
 \lesssim
 (M_{\R}(u)+M_{\R}(u_n))^{p-1}\|u-u_n\|_Y\\
 &\lesssim E^{p-1}m_n.
\end{align*}
Put $D=D_{\mathcal{Z}_0}(t)-D_{\mathcal{Z}_0,n}(t)$
and $A=\bra{\xi}^{-\gamma}D$.
Then
\[
 \bra{\xi}^{-1-\gamma}\xi_jD=\frac{\xi_j}{\bra{\xi}}A
 \quad\text{and}\quad
 \bra{\xi}^{-1-\gamma}K_jD
 =\partial_{\xi_j}A+\gamma\frac{\xi_j}{\bra{\xi}^2}A.
\]
Since $\|\partial_{\xi_j}A\|_{H^{-1}_\xi}\le \|A\|_2$,
we obtain
\[
 \|\xi_jD\|_{X_-}+\|K_jD\|_{X_-}
 \lesssim \|A\|_2\lesssim E^{p-1}m_n.
\]

In view of \eqref{eq:halfline-boost},
it remains to estimate $Q_j[F(u)-G_n](t)$ in $X_-$.
Since $k\le 1+\gamma$,
multiplication by $\bra{\xi}^{k-1-\gamma}$
is bounded on $H^{-1}_\xi$.
Thus \eqref{eq:one-moment-dual} gives
\begin{align*}
  \|Q_j[F(u)-G_n](t)\|_{X_-}
  &\lesssim
  \|\bra{\xi}^{-k}Q_j[F(u)-G_n](t)\|_{H^{-1}_\xi}\\
  &\lesssim
  \bra{t}^{1-\beta_p}\|F(u(t))-F(u_n(t))\|_{r_f'}.
\end{align*}
Since $1/r_f'=1/2+(p-1)/r$,
the mean value theorem and H\"older's inequality give
\[
  \|F(u(t))-F(u_n(t))\|_{r_f'}
  \lesssim
  (\|u(t)\|_r+\|u_n(t)\|_r)^{p-1}
  \|u(t)-u_n(t)\|_2.
\]
By Lemma \ref{lem:construct:cauchy}
and Proposition \ref{prop:dyadic-approximation},
we have
\[
  \|u(t)\|_r+\|u_n(t)\|_r\lesssim E\bra{t}^{-h}
  \quad\text{and}\quad
  \|u(t)-u_n(t)\|_2
  \lesssim\|\Phi-\Phi_n\|_{\mh^{2/3}}
  \lesssim m_n.
\]
Consequently, 
using the estimates at the beginning
of this step, we obtain
\begin{align*}
 \|Q_j[F(u)-G_n](t)\|_{X_-}
 &\lesssim
 \bra{t}^{1-\beta_p}(E\bra{t}^{-h})^{p-1}m_n
 =E^{p-1}m_n\bra{t}^{1-a},
\end{align*}
where we used $(p-1)h+\beta_p=a$.
By \eqref{eq:halfline-boost}
with $q=0$ and \eqref{eq:true-tail},
\[
 D_{L_j}(t)-D_{L_j,n}(t)
 =-K_jD-Q_j[F(u)-G_n](t).
\]
Combining the preceding estimates and using $a>1$,
we obtain
\[
 \sup_{t\ge 0}
 \|D_{\mathcal{Z}_q}(t)-D_{\mathcal{Z}_q,n}(t)\|_{X_-}
 \lesssim E^{p-1}m_n.
\]
Since $m_n\to 0$ as $n\to\infty$,
we obtain the asserted distributional convergence.

\smallskip\noindent
\emph{(Step 3: Interpolation and decay)}
For simplicity, 
we occasionally omit the argument $t$.
Using $D_{\mathcal{Z}_q,n}$ as an approximant in $X_+$
and recalling that $2^{-n}M_n=m_n$, 
we obtain uniformly in $t\ge 0$
\begin{equation}\label{eq:scalar-tail-sum}
 K(2^{-n},D_{\mathcal{Z}_q};X_-,X_+)
 \le\|D_{\mathcal{Z}_q}-D_{\mathcal{Z}_q,n}
 \|_{X_-}+2^{-n}\|D_{\mathcal{Z}_q,n}\|_{X_+}
 \lesssim  E^{p-1}m_n .
\end{equation}
Since $X_+\hookrightarrow X_-$, we have
\begin{align*}
  \|D_{\mathcal{Z}_q}(t)\|_{X_-}
  &\le
  \|D_{\mathcal{Z}_q}(t)-D_{\mathcal{Z}_q,n}(t)\|_{X_-}
  +\|D_{\mathcal{Z}_q,n}(t)\|_{X_-}
  \lesssim E^{p-1}m_n+\|D_{\mathcal{Z}_q,n}(t)\|_{X_+}.
\end{align*}
By Step 1, for any fixed $n$,
$\|D_{\mathcal{Z}_q,n}(t)\|_{X_+}\to 0$ as $t\to\infty$.
Hence we obtain 
\[
  \limsup_{t\to\infty}\|D_{\mathcal{Z}_q}(t)\|_{X_-}
  \lesssim E^{p-1}m_n.
\]
Letting $n\to\infty$, 
we conclude that
$D_{\mathcal{Z}_q}(t)\to 0$ in $X_-$ as $t\to\infty$.
The inverse Fourier transform maps $X_\pm$
isometrically onto $H^{\pm 1-\gamma,\pm 1}$. 
Propositions \ref{prop:dyadic-interpolation}(2) 
and \ref{prop:WS-K}
with $\theta=h/2$ therefore give
\begin{align*}
 \|\bra{\xi}^{h-1-\gamma}D_{\mathcal{Z}_q}\|_{H^{h-1}_\xi}
 &\sim \|D_{\mathcal{Z}_q}\|_{(X_-,X_+)_{h/2,2}}\\
 &\sim \braa{\sum_{n\in\Z}2^{nh}
 K(2^{-n},D_{\mathcal{Z}_q};X_-,X_+)^2}^{1/2}\\
 &\lesssim E^{p-1}\braa{\sum_{n\in\Z}2^{nh}m_n^2}^{1/2}=E^p.
\end{align*}
Since \eqref{eq:scalar-tail-sum} holds uniformly in $t\ge 0$
and $(2^{nh/2}m_n)_{n\in\Z}\in\ell^2$,
the convergence of $D_{\mathcal{Z}_q}(t)$ to zero in $X_-$
and Proposition \ref{prop:dyadic-interpolation}(2)
imply that
\[
 D_{\mathcal{Z}_q}(t)\to 0
 \quad\text{in }(X_-,X_+)_{h/2,2}
 \quad\text{as }t\to\infty.
\]
Summing over $q$ proves \eqref{eq:tail-A}.
\end{proof}

\subsection{Weighted estimates for the tails}
Proposition \ref{prop:tail:face} controls the integral terms
that arise upon differentiating $B_t(F(u))$ in $\xi$.
The remaining terms are the boundary values $W_j(t)$.
We estimate them first in $L^2_\xi$ and then in the weighted
Sobolev norms needed below.

\begin{prop}\label{prop:weighted-tails}
There exist nonnegative functions $A_+$ on $[0,\infty)$
and $A_-$ on $(-\infty,0]$ such that
\[
 \sup_{\pm t\ge 0} A_\pm(t)\lesssim E^p
 \quad\text{and}\quad
 \lim_{t\to\pm\infty} A_\pm(t)=0
\]
and
\begin{equation}\label{eq:all-time-tail-bound}
 \|\bra{\xi}^{h-\gamma}B_{I_t^\pm}(F(u))\|_{H^c_\xi}
 \lesssim A_\pm(t)+E^p\bra{t}^{c-a}
\end{equation}
for any $1\le c\le h$ and $\pm t\ge 0$.
\end{prop}

\begin{proof}
We consider $t\ge 0$ in Steps 1--4.
Our first goal is to recover one spatial moment of $\PP_tu$
from the initial data $\Phi$.
This will allow us to estimate the boundary
terms $W_j(t)$ at the full weight without assuming any weighted
regularity of $\Phi_\pm$.

\smallskip\noindent
\emph{(Step 1: Reduction to the boundary terms)}
Since $D_{\partial_j}=i\xi_jD_{\mathcal{Z}_0}$, 
we have
\[
 \bra{\xi}^{h-\gamma}D_{\mathcal{Z}_0}
 =\frac{1}{\bra{\xi}}
 \bra{\xi}^{h-1-\gamma}D_{\mathcal{Z}_0}
 -i\sum_{j=1}^3\frac{\xi_j}{\bra{\xi}}
 \bra{\xi}^{h-1-\gamma}D_{\partial_j}.
\]
Recall that multiplication by a bounded function
with bounded first derivatives is bounded on $H^b_\xi$
for any $0\le b\le 1$,
by the product rule and interpolation.
Since $\bra{\xi}^{-1}$ and $\xi_j/\bra{\xi}$
have this property and $0\le h-1<1/2$,
we obtain from \eqref{eq:tail-A} that
\[
 \|\bra{\xi}^{h-\gamma}D_{\mathcal{Z}_0}\|_{H^{h-1}_\xi}
 \lesssim A_h(t).
\]
The same bound holds with $h-\gamma$
replaced by $1-\gamma$,
since $\bra{\xi}^{1-h}$ also has this property.

For any $\ell\in \{ 1,h\}$, 
the product rule and the boost identity in
\eqref{eq:true-tail} give
\begin{align*}
 \partial_{\xi_j}(\bra{\xi}^{\ell-\gamma}D_{\mathcal{Z}_0})
 &=(\ell-\gamma)\frac{\xi_j}{\bra{\xi}^2}
      \bra{\xi}^{\ell-\gamma}D_{\mathcal{Z}_0}
   +\bra{\xi}^{\ell-1-\gamma}K_jD_{\mathcal{Z}_0}\\
 &=(\ell-\gamma)\frac{\xi_j}{\bra{\xi}^2}
      \bra{\xi}^{\ell-\gamma}D_{\mathcal{Z}_0}
   -\bra{\xi}^{\ell-1-\gamma}(D_{L_j}+W_j(t)).
\end{align*}
For $1\le c\le h$, 
the first term and the term containing
$D_{L_j}$ are bounded in $H^{c-1}_\xi$ by $CA_h(t)$,
since $c-1\le h-1$ and $\ell\le h$. 
Using
\[
 \|f\|_{H^c_\xi}\lesssim
 \|f\|_{H^{c-1}_\xi}+\sum_{j=1}^3
 \|\partial_{\xi_j}f\|_{H^{c-1}_\xi},
\]
we obtain
\begin{equation}\label{eq:two-moment-levels}
 \|\bra{\xi}^{\ell-\gamma}D_{\mathcal{Z}_0}\|_{H^c_\xi}
 \lesssim A_h(t)+\sum_{j=1}^3
 \|\bra{\xi}^{\ell-1-\gamma}W_j(t)\|_{H^{c-1}_\xi}
\end{equation}
whenever the right-hand side is finite.

\smallskip\noindent
\emph{(Step 2: Recovery of one spatial moment)}
We first estimate $W_j(t)$ in $L^2_\xi$.
For any $\rho\ge \bra{t}$,
Lemma \ref{lem:construct:cauchy}(1) gives
\[
 \|\one_{\{\bra{t}+|x|>\rho\}}u(t)\|_r
 \lesssim E\rho^{-h}.
\]
Indeed, we use the bound on $M_{\R}(u)$
for $\rho\le 5\bra{t}$
and the exterior estimate with radius $\rho-\bra{t}$
for $\rho>5\bra{t}$.
Thus,
we have for any $0\le b<h$ 
\begin{align*}
 \|(\bra{t}+|x|)^b u(t)\|_r^r
 &\le\sum_{j=0}^\infty (2^{j+1}\bra{t})^{br}
 \|\one_{\{   
 2^j \bra{t} < \bra{t}+|x| \le 2^{j+1} \bra{t}
 \}}u(t)\|_r^r\\
 &\lesssim E^r\bra{t}^{(b-h)r}\sum_{j=0}^\infty 2^{-j(h-b)r},
\end{align*}
which implies that 
\begin{equation}\label{eq:tail-weighted-u}
 \|(\bra{t}+|x|)^b u(t)\|_r\lesssim_b E\bra{t}^{b-h}.
\end{equation}

To estimate $x_jF(u(t))$,
we use a weighted version of \eqref{eq:source-product}.
Take $\theta_0=a/(ph)$ as in \eqref{eq:source-decay}.
Then
\[
 \frac{1}{2}=\frac{p(1-\theta_0)}{2}+\frac{p\theta_0}{r},
 \quad
 \frac{h}{a}p\theta_0=1
 \quad\text{and}\quad
 \frac{h}{a}<h.
\]
Since $|x_j|\le \bra{t}+|x|$,
Plancherel's theorem, H\"older's inequality
and \eqref{eq:tail-weighted-u} with $b=h/a$ yield
\begin{align*}
 \|W_j(t)\|_2
 &=\|x_jF(u(t))\|_2\\
 &\lesssim\|u(t)\|_2^{p(1-\theta_0)}
       \|(\bra{t}+|x|)^{h/a}u(t)\|_r^{p\theta_0}\\
 &\lesssim E^p\bra{t}^{(h/a-h)p\theta_0}
 =E^p\bra{t}^{1-a}.
\end{align*}
Taking $\ell=c=1$ in \eqref{eq:two-moment-levels} now gives
\[
 \|\bra{\xi}^{1-\gamma}D_{\mathcal{Z}_0}(t)\|_{H^1_\xi}
 \lesssim A_h(t)+E^p\bra{t}^{1-a}\lesssim E^p.
\]
In particular, 
the same estimate is available at $t=0$.
Subtracting the two tails cancels the contribution from
$[t,\infty)$. 
Indeed, 
by \eqref{eq:initial-profile-energy}, 
we have 
\[
 \mathcal J(\PP_tu-\Phi)
 =-\frac{i}{2} B_{[0,t]}(F(u))
 =\frac{i}{2}\bigl(
 D_{\mathcal{Z}_0}(t)-D_{\mathcal{Z}_0}(0)
 \bigr).
\]
Hence \eqref{eq:real-data-halfwave-norm} gives the first bound in
\begin{equation}\label{eq:first-profile-moment}
 \|\PP_tu-\Phi\|_{\mh^{2-\gamma,1}}\lesssim E^p
 \quad\text{and}\quad  
 \|\PP_tu\|_{\mh^{5/3,1}}\lesssim E.
\end{equation}
For the second bound we used
$\|\Phi\|_{\mh^{s,h}}\lesssim E$,
$h\ge 1$, 
$s\wedge(2-\gamma)\ge 5/3$
and the embedding
$\mh^{k,b}\hookrightarrow\mh^{5/3,1}$
for any $k\ge 5/3$ and $b\ge 1$.

\smallskip\noindent
\emph{(Step 3: Weighted estimates for the boundary terms)}
Fix $t\ge 0$. 
At this time we have
\[
 u(t)=w[\PP_tu](t)
 \quad\text{and}\quad
 \partial_j u(t)=w[\partial_j\PP_tu](t).
\]
Since $k=5\beta_p/3\le 2/3$, 
both $\bra{\xi}^{k-5/3}$ and
$\xi_j\bra{\xi}^{k-5/3}$ are bounded 
with bounded first derivatives.
Thus \eqref{eq:first-profile-moment} gives
\[
 \|\PP_tu\|_{\mh^{k,1}}+
 \sum_{j=1}^3\|\partial_j\PP_tu\|_{\mh^{k,1}}\lesssim E.
\]
Applying \eqref{eq:one-moment} 
to the two half-waves in each
free solution, we obtain
\begin{equation}\label{eq:tail-weighted-gradient}
 \|\bra{x}(u(t),\nabla_xu(t))\|_{r_f}
 =
 \|\bra{x}\braa{
 w\brac{\PP_t u}(t), \nabla_x w\brac{\PP_t u}(t)
 }\|_{r_f}
 \lesssim E\bra{t}^{1-\beta_p}.
\end{equation}

Let $1\le c\le h$, 
and put $b=c-1$ and $f=x_jF(u(t))$.
By \eqref{eq:first-profile-moment} 
and the boundedness of $U(t)$
on $\mh^{5/3}$, 
we have
\[
 u(t)\in H^{5/3}\hookrightarrow L^\infty.
\]
Since $F'$ is bounded on the range of $u(t)$,
the Sobolev chain rule and the product rule give
\[
 \nabla_x f=(\nabla_x x_j)F(u(t))+x_jF'(u(t))\nabla_xu(t)
 \quad\text{in }\mathcal D'(\R^3).
\]
Hence we obtain 
\[
 |f|+|\nabla_x f|\lesssim
 |u(t)|^{p-1}\bra{x}(|u(t)|+|\nabla_xu(t)|).
\]
Since $(2-p)h<1$, 
we have
$0\le b/(p-1)\le(h-1)/(p-1)<h$.
Using $1/2=(p-1)/r+1/r_f$, 
\eqref{eq:tail-weighted-u}
and \eqref{eq:tail-weighted-gradient}, 
we find
\begin{align}
 \|(\bra{t}+|x|)^b(f,\nabla_xf)\|_2
 &\lesssim \|(\bra{t}+|x|)^{b/(p-1)}u(t)\|_r^{p-1}
 \|\bra{x}(u(t),\nabla_xu(t))\|_{r_f}
 \notag\\
 &\lesssim E^p \bra{t}^{b-(p-1)h+1-\beta_p}
 =E^p\bra{t}^{c-a}.
 \label{eq:tail-weighted-source}
\end{align}

The constant in this estimate is uniform for $1\le c\le h$,
since the exponent in \eqref{eq:tail-weighted-u}
is at most $(h-1)/(p-1)<h$.

We next account for the phase
in $W_j(t)=e^{-it\bra{\xi}}\widehat f$.
By the product rule and $|t|\le \bra{t}$, 
we have 
\[
 \|e^{-it\bra{\xi}}\widehat g\|_{H^1_\xi}
 \lesssim \bra{t}\|\widehat g\|_2+\|\nabla_\xi\widehat g\|_2
 \lesssim \|(\bra{t}^2+|x|^2)^{1/2}g\|_2.
\]
At order zero the same map is an $L^2$ isometry.
Complex interpolation between these two estimates,
using the interpolation formula for weighted $L^2$ spaces
(see, e.g., \cite[Theorem 5.5.3]{BerghLofstrom1976}),
gives 
\[
 \|e^{-it\bra{\xi}}\widehat g\|_{H^b_\xi}
 \lesssim \|(\bra{t}^2+|x|^2)^{b/2}g\|_2
 \le \|(\bra{t}+|x|)^b g\|_2 .
\]
The constant is independent of $t$ and $b$,
since the complex interpolation formula
for weighted $L^2$ spaces holds isometrically.
Applying this estimate to $f$
and its spatial derivatives
and using \eqref{eq:tail-weighted-source},
we obtain
\[
 \|W_j(t)\|_{H^{c-1}_\xi}
 +\sum_{k'=1}^3
 \nr{e^{-it\bra{\xi}}\widehat{\partial_{k'}f}}_{H^{c-1}_\xi}
 \lesssim E^p\bra{t}^{c-a}.
\]
Since
\[
 \bra{\xi}W_j(t)=\bra{\xi}^{-1}W_j(t)
 -i\sum_{k'=1}^3\frac{\xi_{k'}}{\bra{\xi}}
 e^{-it\bra{\xi}}\widehat{\partial_{k'}f},
\]
the multiplier bounds in Step 1 give
\begin{equation}\label{eq:tail-boundary-full}
 \|\bra{\xi}W_j(t)\|_{H^{c-1}_\xi}
 \lesssim E^p\bra{t}^{c-a}.
\end{equation}

\smallskip\noindent
\emph{(Step 4: The full weight on the positive half-line)}
Since $h-2-\gamma<0$, multiplication by $\bra{\xi}^{h-2-\gamma}$
is bounded on $H^{c-1}_\xi$. Taking $\ell=h$ in
\eqref{eq:two-moment-levels} and using \eqref{eq:tail-boundary-full}
therefore gives
\begin{equation}\label{eq:all-profile-weights}
 \|\bra{\xi}^{h-\gamma}B_t(F(u))\|_{H^c_\xi}
 \lesssim A_h(t)+E^p\bra{t}^{c-a},\quad 1\le c\le h.
\end{equation}
Thus \eqref{eq:all-time-tail-bound} holds on the positive
half-line with $A_+(t)=A_h(t)$ by \eqref{eq:tail-A}.

\smallskip\noindent
\emph{(Step 5: The negative half-line)}
Write $\Phi={}^t(f,g)$ and let $\widetilde u(t,x)=u(-t,x)$.
By time reversal of \eqref{Ieq:2} and uniqueness in
Lemma \ref{lem:construct:cauchy}(1),
$\widetilde u$ is the solution with initial data $ {}^t(f,-g)$.
The change of sign in the second component is an isometry
on both spaces defining $m_n$, so it preserves $m_n$ and $E$.
For $t\le 0$, changing variables and using the reality of $F(u)$,
we find that
\begin{align*}
 B_{[-t,\infty)}(F(\widetilde u))(\xi)
 &=\int_{-\infty}^t e^{i\tp\bra{\xi}}
      \widehat{F(u)}(\tp,\xi)\,d\tp
 =\overline{B_{I_t^-}(F(u))(-\xi)}.
\end{align*}
Conjugation and reflection preserve the weighted norms in
\eqref{eq:all-time-tail-bound}.
Taking $A_-(t)$ to be the quantity $A_h(-t)$
constructed for $\widetilde u$ proves the estimate for $t\le 0$.
\end{proof}

\subsection{The weight of the scattering states 
and the limit of the profile}
We now apply Proposition \ref{prop:weighted-tails} twice.
At $t=0$ the factor $\bra{t}^{c-a}$ equals one for any $c$.
As for convergence as $t\to\pm\infty$, 
we shall need to distinguish
between $c<a$ and $c=a$.

\begin{lem}\label{lem:construct:states}
For any sufficiently small real-valued $\Phi\in\mh^{s,h}$,
the energy scattering states $\Phi_\pm$ of $u_\Phi$
belong to $\mh^{s,h}$ and satisfy
\begin{equation}\label{eq:states-weighted-bound}
 \|\mathcal N_\pm(\Phi)\|_{\mh^{1+h-\gamma,h}}
 \lesssim\|\Phi\|_{\mh^{s,h}}^p.
\end{equation}
\end{lem}

\begin{proof}
Taking $t=0$ and $c=h$ in \eqref{eq:all-time-tail-bound}
and using \eqref{eq:states-halfwave}, we have
\begin{align*}
 2\|\bra{\xi}^{h-\gamma}\mathcal J\mathcal N_\pm(\Phi)\|_{H^h_\xi}
 &=\|\bra{\xi}^{h-\gamma}B_{I_0^\pm}(F(u))\|_{H^h_\xi}\\
 &\lesssim A_\pm(0)+E^p\lesssim E^p.
\end{align*}
By \eqref{eq:real-data-halfwave-norm}
with $k=1+h-\gamma$ and $b=h$,
and Proposition \ref{prop:dyadic-approximation}, 
we obtain
\[
 \|\mathcal N_\pm(\Phi)\|_{\mh^{1+h-\gamma,h}}
 \lesssim E^p\lesssim\|\Phi\|_{\mh^{s,h}}^p.
\]
Since
\[
 1+h-\gamma-s=1-2h/3-\gamma=\kappa-\gamma>0,
\]
we have 
$\mh^{1+h-\gamma,h}\hookrightarrow\mh^{s,h}$.
It follows that 
$\Phi_\pm=\Phi+\mathcal N_\pm(\Phi)\in\mh^{s,h}$.
\end{proof}

\begin{lem}\label{lem:tail:profile}
Let $u$ be as in Lemma \ref{lem:construct:cauchy}(1)
and let $\Phi_\pm$ be its energy scattering states.
Then for any $0\le c\le h$ with $c<a$, 
we have
\[
 \PP_tu\to\Phi_\pm\quad\text{in }\mh^{s,c}
 \quad\text{as }t\to\pm\infty.
\]
If $a\le h$, 
we also have
\[
 \PP_tu\rightharpoonup\Phi_\pm\quad\text{in }\mh^{s,a}
 \quad\text{as }t\to\pm\infty.
\]
\end{lem}

\begin{proof}
For $1\le c\le h$, we apply \eqref{eq:real-data-halfwave-norm}
to the difference $\PP_tu-\Phi_\pm$.
By \eqref{eq:profile-halfwave} and \eqref{eq:all-time-tail-bound},
\begin{align*}
 \|\PP_tu-\Phi_\pm\|_{\mh^{1+h-\gamma,c}}
 &\lesssim \|\bra{\xi}^{h-\gamma}B_{I_t^\pm}(F(u))\|_{H^c_\xi}
 \lesssim A_\pm(t)+E^p\bra{t}^{c-a}.
\end{align*}
If $c<a$, 
both terms on the right tend to zero.
Since $1+h-\gamma>s$, 
this gives the asserted strong convergence
for $1\le c\le h$ with $c<a$.
In particular, we can take $c=1$ since $a>1$.
The embedding $\mh^{s,1}\hookrightarrow\mh^{s,c}$
then gives strong convergence for $0\le c<1$ as well.

Suppose that $a\le h$.
Taking $c=a$ in the same estimate gives a uniform bound
for $\PP_tu-\Phi_\pm$ in $\mh^{s,a}$ on the corresponding half-line.
Along any sequence of times tending to $\pm\infty$,
reflexivity gives a subsequence converging weakly in $\mh^{s,a}$.
Its weak limit is zero by the continuous embedding
$\mh^{s,a}\hookrightarrow\mh^s$ and the strong convergence
at $c=0$.
Thus $\PP_tu-\Phi_\pm\rightharpoonup 0$ in $\mh^{s,a}$,
which proves the second assertion.
\end{proof}

\section{Inverse maps and proof 
of Theorem \ref{thm:main:1}}\label{new:inverse}

\subsection{Stability of the scattering states at low regularity}
For small initial data $\Phi\in\mh^{s,h}$,
let $u_\Phi$ be the solution of Lemma \ref{lem:construct:cauchy}.
Recall that its scattering states are given by
\[
 \Phi_\pm=\Phi+\mathcal N_\pm(\Phi).
\]
Given $\Phi_-$, we seek the initial data $\Phi$ as a fixed point of
$\Phi\mapsto\Phi_--\mathcal N_-(\Phi)$.
The weighted estimate in Lemma \ref{lem:construct:states}
will allow us to work on a closed ball in $\mh^{s,h}$.
To obtain a contraction, we estimate differences in $\mh^{2/3}$.

\begin{prop}\label{prop:states:low}
For any sufficiently small $\rho>0$
and any $\Phi,\Psi\in B_\rho\mh^{s,h}$, we have
\[
 \|\mathcal N_\pm(\Phi)-\mathcal N_\pm(\Psi)\|_{\mh^{2/3}}
 \lesssim \rho^{p-1}\|\Phi-\Psi\|_{\mh^{2/3}}.
\]
\end{prop}

\begin{proof}
Put $H=F(u_\Phi)-F(u_\Psi)$.
By Proposition \ref{prop:core:nonlin}(2), 
we have
\[
 \|H\|_{Y'}
 \lesssim
 \braa{M_{\R}(u_\Phi)+M_{\R}(u_\Psi)}^{p-1}
 \|u_\Phi-u_\Psi\|_Y.
\]
Lemma \ref{lem:construct:cauchy}(1)
and Proposition \ref{prop:dyadic-approximation} give
\[
 M_{\R}(u_\Phi)+M_{\R}(u_\Psi)
 \lesssim \|\Phi\|_{\mh^{s,h}}+\|\Psi\|_{\mh^{s,h}}.
\]
Combining these estimates with \eqref{eq:global-low-stability},
we obtain
\[
 \|H\|_{Y'}
 \lesssim
 \braa{\|\Phi\|_{\mh^{s,h}}+\|\Psi\|_{\mh^{s,h}}}^{p-1}
 \|\Phi-\Psi\|_{\mh^{2/3}}.
\]

Let $I_+=[0,\infty)$ and $I_-=(-\infty,0]$.
By \eqref{eq:states-halfwave}, 
we have
\[
 \mathcal J\braa{\mathcal N_\pm(\Phi)-\mathcal N_\pm(\Psi)}
 =\mp\frac{i}{2} B_{I_\pm}(H).
\]
Applying \eqref{eq:real-data-halfwave-norm}
with $k=1-\gamma$ and $b=0$, 
we see from 
\eqref{eq:sharp-states-adjoint} that
\begin{align*}
 \|\mathcal N_\pm(\Phi)-\mathcal N_\pm(\Psi)\|_{\mh^{1-\gamma}}
 &\lesssim \|\bra{\xi}^{-\gamma}B_{I_\pm}(H)\|_2
 \lesssim \|\one_{I_\pm}H\|_{Y'}
 \le \|H\|_{Y'}.
\end{align*}
It follows that
\begin{equation}\label{eq:states-low-difference}
 \|\mathcal N_\pm(\Phi)-\mathcal N_\pm(\Psi)\|_{\mh^{1-\gamma}}
 \lesssim
 \braa{\|\Phi\|_{\mh^{s,h}}+\|\Psi\|_{\mh^{s,h}}}^{p-1}
 \|\Phi-\Psi\|_{\mh^{2/3}}.
\end{equation}
The desired estimate now follows from
$\mh^{1-\gamma}\hookrightarrow\mh^{2/3}$.
\end{proof}

\subsection{Recovery of the initial data from the incoming state}

\begin{lem}\label{lem:construct:inverse}
There exists $\eta>0$ such that the following assertions hold.
\begin{enumerate}[(1)]
  \item
For any $\Phi_0\in B_{2\eta}\mh^{s,h}$,
the output data $\Phi_+$ of $u_{\Phi_0}$
belongs to $B_{4\eta}\mh^{s,h}$ and satisfies 
\[
 \|\Phi_+-\Phi_0\|_{\mh^{s,h}}
 \lesssim \|\Phi_0\|_{\mh^{s,h}}^p.
\]
  \item
For any $\Phi_-\in B_\eta\mh^{s,h}$,
there exists a unique $\Phi_0\in B_{2\eta}\mh^{s,h}$
such that
\[
 \lim_{t\to-\infty}\PP_tu_{\Phi_0}=\Phi_-
 \quad\text{in }\mh^1.
\]
Moreover, 
$u_{\Phi_0}$ satisfies \eqref{Ieq:1}.
Writing $\Phi_+$ for its output data, 
we have
\[
 \|\Phi_0-\Phi_-\|_{\mh^{s,h}}
 +\|\Phi_+-\Phi_-\|_{\mh^{s,h}}
 \lesssim \|\Phi_-\|_{\mh^{s,h}}^p.
\]
\end{enumerate}
\end{lem}

\begin{proof}
\smallskip\noindent
\emph{(Step 1: Choice of the radius)}
By Lemma \ref{lem:construct:states} and the embedding
$\mh^{1+h-\gamma,h}\hookrightarrow\mh^{s,h}$, 
we have
\[
 \|\mathcal N_\pm(\Phi)\|_{\mh^{s,h}}
 \lesssim \|\Phi\|_{\mh^{s,h}}^p
\]
for all sufficiently small $\Phi\in\mh^{s,h}$.
Choose $\eta>0$ sufficiently small so that
$C(2\eta)^{p-1}\le 1/2$, 
where $C$ bounds the implicit constants
in this estimate and in Proposition \ref{prop:states:low}.
Then for any $\Phi,\Psi\in B_{2\eta}\mh^{s,h}$, 
we have
\begin{align*}
 \|\mathcal N_\pm(\Phi)\|_{\mh^{s,h}}
 &\le\frac{1}{2}\|\Phi\|_{\mh^{s,h}},\\
 \|\mathcal N_\pm(\Phi)-\mathcal N_\pm(\Psi)\|_{\mh^{2/3}}
 &\le\frac{1}{2}\|\Phi-\Psi\|_{\mh^{2/3}}.
\end{align*}
Using $\Phi_\pm=\Phi+\mathcal N_\pm(\Phi)$, 
we obtain
\begin{equation}\label{eq:nonzero-states}
 \frac{1}{2}\|\Phi\|_{\mh^{s,h}}
 \le\|\Phi_\pm\|_{\mh^{s,h}}
 \le\frac{3}{2}\|\Phi\|_{\mh^{s,h}}.
\end{equation}
In particular, 
$\|\Phi_+\|_{\mh^{s,h}}\le 3\eta$
for any $\Phi\in B_{2\eta}\mh^{s,h}$.
This proves (1).

\smallskip\noindent
\emph{(Step 2: The fixed point)}
Fix $\Phi_-\in B_\eta\mh^{s,h}$ and put
\[
 \mathcal T(\Phi)=\Phi_--\mathcal N_-(\Phi).
\]
For any $\Phi,\Psi\in B_{2\eta}\mh^{s,h}$, Step 1 gives
\begin{align*}
 \|\mathcal T(\Phi)\|_{\mh^{s,h}}
 &\le \|\Phi_-\|_{\mh^{s,h}}
 +\frac{1}{2}\|\Phi\|_{\mh^{s,h}}
 \le 2\eta,\\
 \|\mathcal T(\Phi)-\mathcal T(\Psi)\|_{\mh^{2/3}}
 &\le\frac{1}{2}\|\Phi-\Psi\|_{\mh^{2/3}}.
\end{align*}
Thus $\mathcal T$ maps $B_{2\eta}\mh^{s,h}$ into itself
and is a contraction with respect to the $\mh^{2/3}$ distance.

We verify that $B_{2\eta}\mh^{s,h}$ is complete in this distance.
Let $(\Psi_j)_j$ be a sequence in this ball
which is Cauchy in $\mh^{2/3}$, 
and let $\Psi$ be its limit
in $\mh^{2/3}$.
By reflexivity of $\mh^{s,h}$, a subsequence converges weakly
in $\mh^{s,h}$ to some $\widetilde\Psi\in B_{2\eta}\mh^{s,h}$.
The continuous embedding $\mh^{s,h}\hookrightarrow\mh^{2/3}$
implies that this subsequence also converges weakly
to $\widetilde\Psi$ in $\mh^{2/3}$.
Hence we have 
$\Psi=\widetilde\Psi\in B_{2\eta}\mh^{s,h}$,
as desired.

The contraction mapping theorem gives a unique fixed point
$\Phi_0\in B_{2\eta}\mh^{s,h}$.
The fixed point equation is equivalent to
\[
 \Phi_-=\Phi_0+\mathcal N_-(\Phi_0),
\]
which means precisely that $u_{\Phi_0}$ 
has input data $\Phi_-$.
By \eqref{eq:nonzero-states},
$\|\Phi_0\|_{\mh^{s,h}}\le 2\|\Phi_-\|_{\mh^{s,h}}$.
The identities
\[
 \Phi_0-\Phi_-=-\mathcal N_-(\Phi_0)
 \quad\text{and}\quad
 \Phi_+-\Phi_-=\mathcal N_+(\Phi_0)-\mathcal N_-(\Phi_0)
\]
and the weighted estimate in Step 1 therefore give
\begin{align*}
 \|\Phi_0-\Phi_-\|_{\mh^{s,h}}
 +\|\Phi_+-\Phi_-\|_{\mh^{s,h}}
 &\le 2\|\mathcal N_-(\Phi_0)\|_{\mh^{s,h}}
 +\|\mathcal N_+(\Phi_0)\|_{\mh^{s,h}}\\
 &\lesssim \|\Phi_0\|_{\mh^{s,h}}^p
 \lesssim \|\Phi_-\|_{\mh^{s,h}}^p.
\end{align*}

\smallskip\noindent
\emph{(Step 3: The incoming integral equation)}
Put $u=u_{\Phi_0}$.
By \eqref{eq:source-decay}, we have $F(u)\in L^1(\R;L^2)$.
Recall from \eqref{eq:initial-profile-energy} that
\[
 \PP_tu=\Phi_0+\int_0^t U(-\tp){}^t(0,F(u(\tp)))\,d\tp
 \quad\text{in }\mh^1.
\]
Subtracting the corresponding identity at $t_0<t$ gives
\[
 \PP_tu-\PP_{t_0}u
 =\int_{t_0}^t U(-\tp){}^t(0,F(u(\tp)))\,d\tp.
\]
As $t_0\to-\infty$, the integral converges in $\mh^1$
by the uniform boundedness of $U(-\tp)$ on $\mh^1$.
Since $\PP_{t_0}u\to\Phi_-$ in $\mh^1$ by Step 2, 
we conclude that
\[
 \PP_tu=\Phi_-+\int_{-\infty}^t U(-\tp){}^t(0,F(u(\tp)))\,d\tp.
\]
Applying $U(t)$ and taking the first component yields
$u=w[\Phi_-]+\Gs_-F(u)$.
This proves \eqref{Ieq:1} and completes the proof of (2).
\end{proof}

\subsection{The wave and scattering operators}

\begin{proof}[Proof of Theorem \ref{thm:main:1}]
Choose $\eta>0$ as in the proof 
of Lemma \ref{lem:construct:inverse},
small enough that
Lemma \ref{lem:tail:uniq} 
applies to all $\Phi_-\in B_\eta\mh^{s,h}$.

\smallskip\noindent
\emph{(1) The incoming wave operator.}
For any $\Phi_-\in B_\eta\mh^{s,h}$,
let $\Phi_0\in B_{2\eta}\mh^{s,h}$ be the initial data
given by Lemma \ref{lem:construct:inverse}(2).
Then $u=u_{\Phi_0}$ satisfies \eqref{Ieq:1}
and has the input data $\Phi_-$.
By Lemma \ref{lem:construct:cauchy}(1), 
we have $u\in Z(p)$.
Lemma \ref{lem:tail:uniq} now gives uniqueness
among all solutions of \eqref{Ieq:1} in $Z(p)$.
Furthermore, 
Lemma \ref{lem:tail:profile} gives
\[
 \lim_{t\to-\infty}\PP_tu=\Phi_-
 \quad\text{in }\mh^{s,c}
 \quad (0\le c\le h,\ c<a).
\]
Thus $\W(\Phi_-)=\PP_0u=\Phi_0$ is well-defined.
Its range and the estimate in (1) follow from
Lemma \ref{lem:construct:inverse}(2).

\smallskip\noindent
\emph{(2) The outgoing inverse wave operator.}
For any $\Phi_0\in B_{2\eta}\mh^{s,h}$,
Lemma \ref{lem:construct:cauchy}(1) gives a unique solution
$u=u_{\Phi_0}$ of \eqref{Ieq:2} in $C_bH^1\cap C_b^1L^2$.
By Lemma \ref{lem:tail:profile}, 
its output data $\Phi_+$ satisfies
\[
 \lim_{t\to+\infty}\PP_tu=\Phi_+
 \quad\text{in }\mh^{s,c}
 \quad (0\le c\le h,\ c<a).
\]
Taking $c=0$ gives uniqueness of $\Phi_+$.
Hence $\V(\Phi_0)=\Phi_+$ is well-defined.
Lemma \ref{lem:construct:inverse}(1) gives
$\Phi_+\in B_{4\eta}\mh^{s,h}$ 
and the asserted estimate.

\smallskip\noindent
\emph{(3) The scattering operator.}
For $\Phi_-\in B_\eta\mh^{s,h}$,
we have $\W(\Phi_-)\in B_{2\eta}\mh^{s,h}$ by (1).
Thus $\s(\Phi_-)=\V(\W(\Phi_-))$ is well-defined
and belongs to $B_{4\eta}\mh^{s,h}$ by (2).
With $\Phi_0=\W(\Phi_-)$ and $\Phi_+=\V(\Phi_0)$,
Lemma \ref{lem:construct:inverse}(2) yields
\[
 \|\s(\Phi_-)-\Phi_-\|_{\mh^{s,h}}
 =\|\Phi_+-\Phi_-\|_{\mh^{s,h}}
 \lesssim\|\Phi_-\|_{\mh^{s,h}}^p.
\]
This proves \eqref{p}.
\end{proof}

\section{Failure of strong convergence at the critical weight}
\label{sec:third-harmonic}

Let $u$ be a nonzero solution as in Theorem \ref{thm:main:2},
and let $E$ be as in Proposition \ref{prop:dyadic-approximation}
with $\Phi=\PP_0u$.
Since $a\le h$, the weak convergence follows
from Lemma \ref{lem:tail:profile}.
To prove the lower bound, we consider the increment
of the profile over a unit time interval,
\[
 \mathcal{Q}_t u=\PP_{t+1}u-\PP_tu.
\]
By \eqref{eq:initial-profile-energy}, 
we have
\[
 \mathcal J\mathcal{Q}_t u
 =-\frac{i}{2}\int_t^{t+1}
 e^{-i\tp\bra{\xi}}\widehat{F(u(\tp))}(\xi)\,d\tp.
\]
Hence \eqref{eq:source-decay} gives
\[
 \|\mathcal{Q}_t u\|_{\mh^1}
 \lesssim\int_t^{t+1}\|F(u(\tp))\|_2\,d\tp
 \lesssim E^pt^{-a}
 \quad (t\ge 1).
\]

We briefly explain why the spatial weight of order $a$
is expected to compensate for this decay.
For $|y|<1$, 
put
\[
 \phi(y)=\sqrt{1-|y|^2}.
\]
Scattering in the energy space
and the asymptotic behavior of the free solution $w[\Phi_+]$
suggest the following formal approximation
along the rays $x=ty$,
\[
 u(t,ty)\approx
 2t^{-3/2}|A(y)|\cos(t\phi(y)+\beta(y))
 \quad (t\to\infty),
\]
where $A=|A|e^{i\beta}$ 
is a nonzero complex-valued amplitude
determined by $\Phi_+$.
Thus, writing $\theta=t\phi(y)+\beta(y)$,
we have formally
\begin{align*}
 F(u(t,ty))
 &\approx\lambda 2^pt^{-3p/2}|A(y)|^p
 |\cos\theta|^{p-1}\cos\theta\\
 &=\lambda 2^pt^{-3p/2}|A(y)|^p
 \bigl(2c_1\cos\theta+2c_3\cos(3\theta)+\cdots\bigr),
\end{align*}
where $c_k$ denotes the $k$-th Fourier coefficient
of $|\cos\theta|^{p-1}\cos\theta$.

A similar Fourier series expansion of the nonlinearity
was used by Masaki and Segata
\cite{MasakiSegata2018a,MasakiSegata2018b}
in their study of modified scattering
at the critical power.
In their argument, the first harmonic gives rise
to a logarithmic phase correction.

In the present problem,
we focus on the term containing $e^{3i\theta}$.
To explain this choice, 
put
\[
 \omega_m(\xi)=\sqrt{m^2+|\xi|^2}
 \quad (m=1,3).
\]
Recall that the leading oscillatory factor
of a free Klein-Gordon half-wave of mass $m$
along the rays $x=ty$ is $e^{imt\phi(y)}$.
Thus the term containing $e^{i\theta}$ gives rise
to the oscillatory factor $e^{it\omega_1}$
in the Fourier transform of the nonlinearity.
Since $\omega_1(\xi)=\bra{\xi}$,
this factor is canceled by $e^{-it\bra{\xi}}$
in the integrand of the formula for
$\mathcal J\mathcal{Q}_t u$.

Consider now the term containing $e^{3i\theta}$.
Since $3p/2=a+3/2$, 
this term can be written as
\[
 t^{-a}\braa{
 t^{-3/2}e^{3it\phi(y)}B(y)
 },
 \quad\text{where}\quad
 B=\lambda 2^pc_3|A|^pe^{3i\beta}.
\]
The expression in parentheses has the same form
as the leading term of a free half-wave of mass three.
Moreover, we shall see that $c_3\ne 0$.
Consequently, 
we expect
\[
 \widehat{F(u(t))}
 \approx t^{-a}e^{it\omega_3}H
 +\text{remaining terms}
\]
for some nonzero amplitude $H$.

Multiplying by the factor $e^{-it\bra{\xi}}$
in the above integral representation,
we obtain formally
\[
 e^{-it\bra{\xi}}\widehat{F(u(t))}
 \approx t^{-a}e^{itd}H
 +\text{remaining terms},
\]
where
\[
 d(\xi)=\omega_3(\xi)-\omega_1(\xi).
\]
Thus the oscillation arising from the third harmonic
persists in the integrand.

Writing $\tp=t+\tau$,
we therefore expect a contribution of the form
\[
 -\frac{i}{2}t^{-a}e^{itd}H
 \int_0^1e^{i\tau d}\,d\tau
\]
to $\mathcal J\mathcal{Q}_t u$ to leading order.
Since
\[
 0<d(\xi)=\frac{8}{\omega_3(\xi)+\omega_1(\xi)}\le 2,
\]
we have
\[
 \int_0^1e^{i\tau d(\xi)}\,d\tau\ne 0
 \quad (\xi\in\R^3).
\]
In particular, 
integration over a unit interval
preserves a nonzero contribution from the third harmonic.

Observe that
\[
 \nabla_\xi e^{itd(\xi)}
 =it(\nabla_\xi d(\xi))e^{itd(\xi)}
\]
and that $\nabla_\xi d(\xi)\ne 0$ for $\xi\ne 0$.
In view of \eqref{eq:real-data-halfwave-norm},
the spatial weight of order $c$ corresponds
to differentiation of order $c$ in $\xi$.
This suggests a lower bound of order $t^{c-a}$ for
$\|\mathcal{Q}_t u\|_{\mh^{s,c}}$.

To detect this contribution,
we pair $\mathcal J\mathcal{Q}_t u$
with a test function having the same oscillatory factor,
\[
 \psi_t(\xi)=e^{itd(\xi)}\psi(\xi).
\]
Throughout this section,
the $L^2$ inner product is linear in the first argument.
In this pairing, the factor $e^{itd}$ cancels,
while each of the other Fourier modes
gives rise to an oscillatory integral.
In particular, this is the case for both the positive
and negative frequency components of the first harmonic.
For the lower bound, it suffices to show
that the remaining terms together contribute $o(t^{-a})$
to the pairing.
We need no separate estimates
of their weighted Sobolev norms.

More precisely, 
we shall show that for a suitable
$\psi\in C_c^\infty(\R^3\setminus\{0\};\C)$,
\[
 \frac{1}{2}t^{-a}
 \le |\langle\mathcal J\mathcal{Q}_t u,\psi_t\rangle|
 \lesssim_{\psi,c}
 t^{-c}\|\mathcal{Q}_t u\|_{\mh^{s,c}}
\]
for all sufficiently large $t$ and $a\le c\le h$.
Taking $c=a$ gives the desired lower bound
for positive times.

We begin with the $L^2$ asymptotics of free half-waves
of masses one and three.
For $m=1,3$, put
\[
 \xi_m(y)=-\frac{my}{\phi(y)}
 \quad (|y|<1).
\]
For any complex-valued function $b\in L^2_\xi$, define
\[
 (\mathcal T_m b)(y)=
 \begin{cases}
  e^{3\pi i/4}m^{3/2}\phi(y)^{-5/2}b(\xi_m(y))
     & (|y|<1),\\
  0 & (|y|\ge 1).
 \end{cases}
\]
We extend $\phi$ by zero outside the unit ball.
The map $y\mapsto\xi_m(y)$ is a diffeomorphism
from the open unit ball onto $\R^3$
with inverse and absolute Jacobian given by
\[
 y_m(\xi)=-\frac{\xi}{\omega_m(\xi)}
 \quad\text{and}\quad
 |\det D\xi_m(y)|=m^3\phi(y)^{-5},
\]
respectively.
Thus $\mathcal T_m$ is an isometry from $L^2_\xi$
into $L^2_y$.
Moreover, 
for any $B\in L^2_y$ vanishing almost everywhere
on $\{|y|\ge 1\}$, 
define
\[
 b(\xi)=e^{-3\pi i/4}m^{-3/2}
 \phi(y_m(\xi))^{5/2}B(y_m(\xi)).
\]
Then $b\in L^2_\xi$ and $\mathcal T_m b=B$.

For $t>0$, put
\[
 (\mathcal T_{m,t}b)(y)
 =t^{3/2}e^{-imt\phi(y)}(e^{it\omega_m}b)^\vee(ty).
\]
By Plancherel's theorem, $\mathcal T_{m,t}$ is unitary
from $L^2_\xi$ onto $L^2_y$.

\begin{prop}\label{prop:mass-asymptotics}
For any $m\in\{1,3\}$ and any $b\in L^2_\xi$, 
we have
\begin{equation}\label{eq:mass-asymptotics}
 \mathcal T_{m,t}b\to\mathcal T_m b
 \quad\text{in }L^2_y\quad\text{as }t\to\infty.
\end{equation}
\end{prop}

\begin{proof}
Since both maps are isometries, 
it suffices by density
to consider $b\in C_c^\infty(\R^3;\C)$.
Fix $y$ with $|y|<1$.
The phase $\xi\mapsto y\cdot\xi+\omega_m(\xi)-m\phi(y)$
in $(\mathcal T_{m,t}b)(y)$ vanishes at its unique critical point
$\xi_m(y)$. 
The Hessian there is positive definite with
\[
 \det\nabla_\xi^2\omega_m(\xi_m(y))
 =m^2\omega_m(\xi_m(y))^{-5}=m^{-3}\phi(y)^5.
\]
Thus the stationary phase formula
\cite[Theorem 7.7.5]{Hormander2003} gives
\[
 (\mathcal T_{m,t}b)(y)\to
 e^{3\pi i/4}m^{3/2}\phi(y)^{-5/2}b(\xi_m(y))
 =(\mathcal T_m b)(y).
\]

To prove convergence in $L^2_y$, we use the parallelogram identity
\[
 \|\mathcal T_{m,t}b-\mathcal T_m b\|_2^2
 =4\|b\|_2^2-\|\mathcal T_{m,t}b+\mathcal T_m b\|_2^2.
\]
Since $\mathcal T_m b$ vanishes outside the unit ball,
Fatou's lemma gives
\[
 \liminf_{t\to\infty}\|\mathcal T_{m,t}b+\mathcal T_m b\|_2^2
 \ge 4\int_{|y|<1}|(\mathcal T_m b)(y)|^2\,dy
 =4\|b\|_2^2.
\]
This proves \eqref{eq:mass-asymptotics}.
\end{proof}

\begin{proof}[Proof of Theorem \ref{thm:main:2}]
We first prove the lower bound as $t\to\infty$.
Since $u$ is nonzero, 
uniqueness for the Cauchy problem gives
$\PP_0u\ne 0$. 
Hence we have $\Phi_+\ne 0$ by \eqref{eq:nonzero-states}.

\smallskip\noindent
\emph{(Step 1: The leading oscillation of the nonlinearity)}
Put
\[
 b_+=\bra\xi^{-1}\mathcal J\Phi_+,
 \quad A=\mathcal T_1 b_+
 \quad\text{and}\quad A(y)=|A(y)|e^{i\beta(y)},
\]
where $\beta$ is a measurable argument of $A$,
taken to be zero wherever $A$ vanishes.
By the isometry of $\mathcal T_1$ and
\eqref{eq:real-data-halfwave-norm} with $k=b=0$,
we have $0<\|A\|_2=\|b_+\|_2<\infty$.
Since $\Phi_+$ is real-valued, 
the two half-waves
in $w[\Phi_+]$ are complex conjugates. 
Thus
\[
 t^{3/2}w[\Phi_+](t,ty)
 =2\Re\braa{e^{it\phi(y)}(\mathcal T_{1,t}b_+)(y)}.
\]
By the change of variables $x=ty$, 
energy scattering
and Proposition \ref{prop:mass-asymptotics}, 
we obtain
\begin{align*}
 &\|t^{3/2}u(t,t\,\cdot)-2|A|\cos(t\phi+\beta)\|_2
 \le \|u(t)-w[\Phi_+](t)\|_2
 +2\|\mathcal T_{1,t}b_+-A\|_2\to 0.
\end{align*}
Put $P(\theta)=|\cos\theta|^{p-1}\cos\theta$.
By the mean value theorem and H\"older's inequality, 
we have
\[
 \|F(v)-F(v')\|_{2/p}
 \lesssim(\|v\|_2+\|v'\|_2)^{p-1}\|v-v'\|_2.
\]
Applying this estimate with $v=t^{3/2}u(t,t\,\cdot)$
and $v'=2|A|\cos(t\phi+\beta)$, 
we obtain by homogeneity
\begin{equation}\label{eq:rescaled-source}
 \left\|t^{3p/2}F(u(t,t\,\cdot))
       -\lambda 2^p|A|^pP(t\phi+\beta)\right\|_{2/p}
 \to 0.
\end{equation}

Recall that
\[
 c_k=\frac{1}{2\pi}\int_0^{2\pi}P(\theta)e^{-ik\theta}\,d\theta
 \quad (k\in\mathbb Z).
\]
Since $P$ is real and even, 
we have
\[
 c_1=\frac{1}{2\pi}\int_0^{2\pi}|\cos\theta|^{p+1}\,d\theta>0.
\]
Integration by parts on $[0,\pi/2]$ gives
\[
 \int_0^{2\pi}|\cos\theta|^{p+3}\,d\theta
 =\frac{p+2}{p+3}\int_0^{2\pi}|\cos\theta|^{p+1}\,d\theta.
\]
Thus, using $\cos(3\theta)=4\cos^3\theta-3\cos\theta$, 
we obtain
\begin{equation}\label{eq:third-harmonic}
 c_3=\left(4\,\frac{p+2}{p+3}-3\right)c_1
     =\frac{p-1}{p+3}c_1>0.
\end{equation}

\smallskip\noindent
\emph{(Step 2: Isolation of the third harmonic)}
Put
\[
 H_t=t^ae^{-it\omega_3}\widehat{F(u(t))}.
\]
We shall show that $H_t$ converges weakly in $L^2_\xi$
to a nonzero function $H$.
To isolate the term with phase $3t\phi$ 
in \eqref{eq:rescaled-source},
we apply $\mathcal T_{3,t}$ to $H_t$.
Since $a+3/2=3p/2$, 
we have
\begin{align}\label{eq:rescaled-third-source}
 G_t(y):=(\mathcal T_{3,t}H_t)(y)
 =t^{3p/2}e^{-3it\phi(y)}F(u(t,ty)).
\end{align} 
By unitarity and \eqref{eq:source-decay},
\[
 \|G_t\|_2=\|H_t\|_2=t^a\|F(u(t))\|_2\lesssim E^p
 \quad (t\ge 1).
\]

We claim that
\[
 G_t\rightharpoonup B:=\lambda 2^pc_3|A|^pe^{3i\beta}
 \quad\text{in }L^2_y.
\]
Since $P$ is continuously differentiable and $2\pi$-periodic,
Parseval's identity for $P'$ 
and the Cauchy--Schwarz inequality give
\[
 \sum_{k\ne 0}|c_k|
 \le\left(\sum_{k\ne 0}\frac{1}{k^2}\right)^{1/2}
    \left(\sum_{k\ne 0}k^2|c_k|^2\right)^{1/2}<\infty.
\]
Fix $\varphi\in C_c^\infty(\R^3;\C)$.
Since $\varphi\in L^{2/(2-p)}$, 
we see from \eqref{eq:rescaled-third-source},
\eqref{eq:rescaled-source}, H\"older's inequality
and the Fourier series of $P$ that
\begin{align*}
 \langle G_t,\varphi\rangle
 &=\int_{\R^3}
 t^{3p/2}e^{-3it\phi}F(u(t,ty))
 \overline\varphi\,dy\\
 &=\lambda 2^p\int_{\R^3}
 |A|^p e^{-3it\phi}P(t\phi+\beta)\overline\varphi\,dy+o(1)\\
 &=\int_{\R^3}B\overline\varphi\,dy
 +\lambda 2^p\sum_{k\ne 3}c_k
 \int_{\R^3}e^{i(k-3)t\phi}|A|^pe^{ik\beta}
 \overline\varphi\,dy+o(1).
\end{align*}
Only the mode $k=3$ is independent of $t$.
The modes $k=1$ and $k=-1$ still oscillate with factors
$e^{-2it\phi}$ and $e^{-4it\phi}$, 
respectively.
For each $k\ne 3$, 
the integral in the sum tends to zero.
Indeed, 
its amplitude belongs 
to $L^1$ and vanishes almost everywhere
outside $\Omega=\{y:0<|y|<1\}$.
We approximate the amplitude in $L^1$ by functions in
$C_c^\infty(\Omega)$ and integrate by parts,
using $\nabla\phi=-y/\phi\ne 0$ on $\Omega$.
Since each integral is bounded in absolute value by
$\||A|^p\varphi\|_1$ and $\sum_k|c_k|<\infty$,
dominated convergence gives
\[
 \langle G_t,\varphi\rangle\to\int_{\R^3}B\overline\varphi\,dy.
\]
The uniform $L^2$ bound on $G_t$ now gives
$|\int_{\R^3}B\overline\varphi\,dy|\lesssim E^p\|\varphi\|_2$.
Thus $B\in L^2_y$, 
and density gives the claimed weak convergence.

Since $B$ vanishes almost everywhere outside the unit ball,
there is a unique $H\in L^2_\xi$ such that
\[
 \mathcal T_3H=B.
\]
Since $A\ne 0$, $\lambda\ne 0$ and $c_3>0$ by
\eqref{eq:third-harmonic}, 
we have $B\ne 0$ and hence $H\ne 0$.
For any $b\in L^2_\xi$, Proposition \ref{prop:mass-asymptotics}
gives $\mathcal T_{3,t}b\to\mathcal T_3b$ in $L^2_y$.
Since $G_t\rightharpoonup B$ in $L^2_y$, 
we obtain
\[
 \langle H_t,b\rangle
 =\langle G_t,\mathcal T_{3,t}b\rangle
 \to\langle B,\mathcal T_3b\rangle
 =\langle H,b\rangle.
\]

\smallskip\noindent
\emph{(Step 3: Averaging over a unit time interval)}
Since $d=\omega_3-\omega_1$, the definition of $H_t$ gives
\[
 e^{-it\omega_1}\widehat{F(u(t))}=t^{-a}e^{itd}H_t.
\]
Substituting this identity into the integral representation
of $\mathcal J\mathcal{Q}_t u$ and putting $\tp=t+\tau$, 
we obtain
\[
 t^ae^{-itd}\mathcal J\mathcal{Q}_t u
 =-\frac{i}{2}\int_0^1
 \left(\frac{t}{t+\tau}\right)^a e^{i\tau d}H_{t+\tau}\,d\tau.
\]
For each fixed $\tau\in[0,1]$, 
the integrand converges weakly
in $L^2_\xi$ to $e^{i\tau d}H$ by Step 2.
Its $L^2$ norm is bounded by $CE^p$ uniformly in $t\ge 1$
and $\tau\in[0,1]$.
Pairing with any $b\in L^2_\xi$ and applying dominated convergence
in $\tau$, we obtain
\begin{equation}\label{eq:increment-limit}
 t^ae^{-itd}\mathcal J\mathcal{Q}_t u
 \rightharpoonup
 -\frac{i}{2}\left(\int_0^1e^{i\tau d}\,d\tau\right)H
 \quad\text{in }L^2_\xi.
\end{equation}
Since $0<d\le 2$, 
we have
\[
 \int_0^1e^{i\tau d}\,d\tau
 =e^{id/2}\frac{\sin(d/2)}{d/2}\ne 0.
\]
Thus the weak limit in \eqref{eq:increment-limit} is nonzero.

\smallskip\noindent
\emph{(Step 4: A lower bound in the weighted Sobolev space)}
To avoid the only critical point of $d$, 
we take
$\psi\in C_c^\infty(\R^3\setminus\{0\};\C)$
as our test function.
By density, 
we can choose $\psi$ so that the inner product
of the limit in \eqref{eq:increment-limit} with $\psi$
is nonzero.
Multiplying $\psi$ by a suitable constant,
we may assume that this inner product is equal to one.
Putting $\psi_t=e^{itd}\psi$, 
we obtain
\[
 t^a\langle\mathcal J\mathcal{Q}_t u,\psi_t\rangle
 =\langle t^ae^{-itd}\mathcal J\mathcal{Q}_t u,\psi\rangle
 \to 1.
\]
We shall prove that for any $a\le c\le h$
and all sufficiently large $t$,
\begin{equation}\label{eq:increment-upper}
 \frac{1}{2}t^{-a}
 \le |\langle\mathcal J\mathcal{Q}_t u,\psi_t\rangle|
 \lesssim_{\psi,c} t^{-c}\|\mathcal{Q}_t u\|_{\mh^{s,c}}.
\end{equation}
The first inequality follows from the preceding limit.
For the second, 
recall 
from the proof of Lemma \ref{lem:tail:profile}
with $c=h$ that $\PP_tu-\Phi_+\in\mh^{1+h-\gamma,h}$
for each $t\ge 0$.
Since $1+h-\gamma>s$, 
we have $\mathcal{Q}_t u\in\mh^{s,h}$.
By duality and \eqref{eq:real-data-halfwave-norm}, 
we obtain
\begin{align*}
 |\langle\mathcal J\mathcal{Q}_t u,\psi_t\rangle|
 &\le \|\bra\xi^{s-1}\mathcal J\mathcal{Q}_t u\|_{H^c_\xi}
 \|\bra\xi^{1-s}\psi_t\|_{H^{-c}_\xi}
 \lesssim \|\mathcal{Q}_t u\|_{\mh^{s,c}}
 \|\bra\xi^{1-s}\psi_t\|_{H^{-c}_\xi}.
\end{align*}
Put $\chi=\bra\xi^{1-s}\psi$.
Since $\nabla d=\xi(\omega_3^{-1}-\omega_1^{-1})$
is nonzero on $\supp\chi$, 
we can integrate by parts twice.
More precisely, 
put
\[
 \mathcal L z=\nabla_\xi\cdot
 \left(z\frac{\nabla d}{|\nabla d|^2}\right)
 \quad (\xi\ne 0).
\]
For any $b\in\Sc$, 
we have
\[
 |\langle\chi e^{itd},b\rangle|
 =t^{-2}\left|\int_{\R^3}e^{itd}
 \mathcal L^2(\chi\overline b)\,d\xi\right|
 \lesssim_\psi t^{-2}\|b\|_{H^2_\xi}.
\]
Thus $\|\chi e^{itd}\|_{H^{-2}_\xi}\lesssim_\psi t^{-2}$.
Since $0\le c\le h<2$, 
interpolation gives
\[
 \|\bra\xi^{1-s}\psi_t\|_{H^{-c}_\xi}
 \le \|\chi\|_2^{1-c/2}\|\chi e^{itd}\|_{H^{-2}_\xi}^{c/2}
 \lesssim_{\psi,c}t^{-c}.
\]
This proves \eqref{eq:increment-upper}. 
In particular,
\[
 \liminf_{t\to\infty}t^{a-c}\|\mathcal{Q}_t u\|_{\mh^{s,c}}>0
 \quad (a\le c\le h).
\]
Taking $c=a$ gives the desired lower bound for positive times.

For negative times, 
put $v(t)=u(-t)$ and
$\mathcal R\,{}^t(f,g)={}^t(f,-g)$.
By time reversal of \eqref{Ieq:2}, 
$v$ is the solution
with initial data $\mathcal R\PP_0u\in B_{2\eta}\mh^{s,h}$.
Since $U(-t)\mathcal R=\mathcal R U(t)$, 
we have
\[
 \PP_t v=\mathcal R\PP_{-t}u
 \quad\text{and}\quad
 \mathcal{Q}_t v=-\mathcal R\mathcal{Q}_{-t-1}u.
\]
Applying the positive-time result to $v$
and using the isometry of $\mathcal R$, 
we obtain
the lower bound as $t\to-\infty$.
Finally, 
for any $c\ge a$, strong convergence in $\mh^{s,c}$
would imply that the increments tend to zero in $\mh^{s,a}$
by the embedding $\mh^{s,c}\hookrightarrow\mh^{s,a}$.
This completes the proof.
\end{proof}

\section{Optimality of the weight in the scattering estimate}
\label{sec:weight-necessity}

For the mass-subcritical nonlinear Schr\"odinger equation,
Lee \cite[Proposition 3.1 and Section 4]{Lee2021}
studied the regularity of the scattering map
by pairing the leading nonlinear term
in a small-amplitude expansion with a free solution
and exploiting the scaling properties of dilated data.
A related pairing identity was used by the author
in the study of the inverse scattering problem
for the two-dimensional nonlinear Klein-Gordon equation
\cite[Proposition 3.1]{Sasaki2025}.

Here, 
a similar argument allows us to determine
the optimal weight in the scattering estimate \eqref{p}.
We first test the scattering operator on input data
of the form $\varepsilon\,{}^t(g,0)$.
Letting $\varepsilon\downarrow 0$ with $g$ fixed
gives a necessary estimate for the free solution
$\cos(t\omega)g$.
We then take $g=g_N$, 
where
\[
 g_N(x)=N^{-3/2}f(x/N)
\]
for a fixed real-valued $f\in C_c^\infty(\R^3)$.
Although the Klein-Gordon equation lacks
the scaling invariance of the Schr\"odinger equation,
its low-frequency behavior allows us to make
\[
 \|\cos(t\omega)g_N-(\cos t)g_N\|_2
\]
arbitrarily small on a time interval
of length comparable to $N^2$.
This observation leads to the desired lower bound.

\begin{proof}[Proof of Theorem \ref{thm:main:3}]
Fix $0\le \sigma<h$.
Suppose that there exist $C>0$ and $0<\rho\le \eta$ such that
\begin{equation}\label{eq:weaker-weight-hypothesis}
 \|\s(\Phi)-\Phi\|_{\mh^{s,\sigma}}
 \le C\|\Phi\|_{\mh^{s,\sigma}}^p
 \quad\text{for all }\Phi\in B_\rho\mh^{s,h}.
\end{equation}

\smallskip\noindent
\emph{(Step 1: A necessary estimate for free solutions)}
Fix a real-valued $g\in C_c^\infty(\R^3)$ and set
\[
 \Phi_g={}^t(g,0)
 \quad\text{and}\quad
 w_g(t)=w[\Phi_g](t)=\cos(t\omega)g.
\]
For $\varepsilon>0$ sufficiently small, 
we have
$\varepsilon\Phi_g\in B_\rho\mh^{s,h}$.
Let $u_\varepsilon$ be the solution with input data
$\varepsilon\Phi_g$ given by Theorem \ref{thm:main:1}(1).
Put $v_\varepsilon=\varepsilon^{-1}u_\varepsilon$ and let
$g_\varepsilon$ denote the second component of
\[
 \varepsilon^{-p}
 \bigl(\s(\varepsilon\Phi_g)-\varepsilon\Phi_g\bigr).
\]
The hypothesis \eqref{eq:weaker-weight-hypothesis} gives
\[
 \|g_\varepsilon\|_{H^{s-1,\sigma}}\le C\|g\|_{H^{s,\sigma}}^p.
\]
We shall compute the limit of $\langle g_\varepsilon,g\rangle$.

By Theorem \ref{thm:main:1}(1),
$\|\PP_0u_\varepsilon\|_{\mh^{s,h}}\lesssim_g\varepsilon$.
Thus Proposition \ref{prop:dyadic-approximation}
and \eqref{eq:source-decay} give
\[
 \|F(v_\varepsilon(t))\|_2
 =\varepsilon^{-p}\|F(u_\varepsilon(t))\|_2
 \lesssim_g\bra t^{-a}.
\]
Dividing \eqref{eq:incoming-energy-identity} 
by $\varepsilon$,
we obtain
\[
 \PP_tv_\varepsilon-\Phi_g
 =\varepsilon^{p-1}\int_{-\infty}^t
 U(-\tp){}^t(0,F(v_\varepsilon(\tp)))\,d\tp
 \quad\text{in }\mh^1.
\]
Since $a>1$, 
applying $U(t)$ gives
\[
 \sup_{t\in\R}\|v_\varepsilon(t)-w_g(t)\|_{H^1}
 \lesssim_g\varepsilon^{p-1}.
\]
By Theorem \ref{thm:main:1}(2), (3), 
we have
$\PP_tv_\varepsilon\to\varepsilon^{-1}\s(\varepsilon\Phi_g)$
in $\mh^1$ as $t\to\infty$.
Passing to this limit in the profile identity, 
taking the second
component and dividing by $\varepsilon^{p-1}$, 
we obtain
\[
 g_\varepsilon=\int_\R\cos(t\omega)F(v_\varepsilon(t))\,dt
 \quad\text{in }L^2.
\]
By the self-adjointness of $\cos(t\omega)$, 
we have
\[
 \langle g_\varepsilon,g\rangle
 =\int_\R\langle F(v_\varepsilon(t)),w_g(t)\rangle\,dt.
\]
Since $H^1\hookrightarrow L^{2p}$, 
the continuity of $F$ from
$L^{2p}$ to $L^2$ gives $F(v_\varepsilon(t))\to F(w_g(t))$
in $L^2$ for each $t$.
Moreover, 
the integrand is bounded in absolute value by
$C_g\bra t^{-a}$ 
since $\|w_g(t)\|_2\le \|g\|_2$.
Hence dominated convergence gives
\[
 \lim_{\varepsilon\downarrow 0}\langle g_\varepsilon,g\rangle
 =\int_\R\langle F(w_g(t)),w_g(t)\rangle\,dt
 =\lambda\int_\R\|w_g(t)\|_{p+1}^{p+1}\,dt.
\]

Recall from the proof 
of Proposition \ref{prop:construct:free-weighted}
that 
$\|\bra x^\sigma v\|_{H^k}\sim_{k,\sigma}\|v\|_{H^{k,\sigma}}$.
Since $s-1\ge 0$, 
the bound on $g_\varepsilon$ gives
\begin{align*}
 |\langle g_\varepsilon,g\rangle|
 &\le \|\bra x^\sigma g_\varepsilon\|_2\|\bra x^{-\sigma}g\|_2
 \lesssim_\sigma \|g_\varepsilon\|_{H^{s-1,\sigma}}
 \|\bra x^{-\sigma}g\|_2
 \le C\|g\|_{H^{s,\sigma}}^p\|\bra x^{-\sigma}g\|_2.
\end{align*}
Here, 
$C$ is a positive constant 
independent of $g$ and $\varepsilon$.
Letting $\varepsilon\downarrow 0$ 
and using $\lambda\ne 0$, 
we obtain
\begin{equation}\label{eq:necessary-free-integral}
 \int_\R\|\cos(t\omega)g\|_{p+1}^{p+1}\,dt
 \lesssim_{\sigma,C}\|g\|_{H^{s,\sigma}}^p
      \|\bra x^{-\sigma}g\|_2.
\end{equation}
Since we took the limit for each fixed $g$, 
the admissible range
of $\varepsilon$ need not be uniform 
in the dilation parameter below.

\smallskip\noindent
\emph{(Step 2: An upper bound for dilated data)}
Both sides of \eqref{eq:necessary-free-integral} 
are homogeneous of degree $p+1$ in $g$, 
so we are free to normalize $g$ in $L^2$.
Fix a real-valued $f\in C_c^\infty(\R^3)$ with $\|f\|_2=1$
supported in $\{x:1\le |x|\le 2\}$.
For $N\ge 1$, 
put
\[
 g_N(x)=N^{-3/2}f(x/N)
 \quad\text{and}\quad 
 A_N=\{x:N\le |x|\le 2N\}.
\]
Since $\|g_N\|_2=1$ and $\supp g_N\subset A_N$,
we have $\|\bra x^{-\sigma}g_N\|_2\le N^{-\sigma}$.
For any multi-index $\alpha$ with $|\alpha|\le 3$, 
we have
\[
 \sup_{x\in A_N}|\partial_x^\alpha\bra x^\sigma|
 \lesssim_\sigma N^\sigma
 \quad\text{and}\quad 
 \|\partial_x^\alpha g_N\|_2
 =N^{-|\alpha|}\|\partial_x^\alpha f\|_2.
\]
Since $s=5h/3<3$, 
the weighted norm equivalence 
and the product rule give
\[
 \|g_N\|_{H^{s,\sigma}}
 \lesssim_\sigma \|\bra x^\sigma g_N\|_{H^s}
 \le \|\bra x^\sigma g_N\|_{H^3}
 \lesssim_{\sigma,f} N^\sigma.
\]
Applying \eqref{eq:necessary-free-integral} 
to each $g_N$ gives
\begin{equation}\label{eq:dilated-free-upper}
 \int_\R\|\cos(t\omega)g_N\|_{p+1}^{p+1}\,dt
 \lesssim_{\sigma,C,f} N^{p\sigma}N^{-\sigma}
 =N^{(p-1)\sigma}.
\end{equation}

\smallskip\noindent
\emph{(Step 3: A lower bound on the time scale $N^2$)}
We first compare $\cos(t\omega)g_N$ with $(\cos t)g_N$.
By Plancherel's theorem and $\bra{\xi}-1\le |\xi|^2/2$,
\begin{align*}
 \|\cos(t\omega)g_N-(\cos t)g_N\|_2
 &\le |t|\|(\omega-1)g_N\|_2\\
 &\le \frac{1}{2}|t|\|\Delta g_N\|_2
 =\frac{1}{2}|t|N^{-2}\|\Delta f\|_2.
\end{align*}
Choose $\delta_0>0$ so small that the left-hand side
is at most $1/4$ for $0\le t\le \delta_0 N^2$.
Put
\[
 I_N=\{t\in[0,\delta_0 N^2]:|\cos t|\ge 1/2\}.
\]
By periodicity, 
$|I_N|\gtrsim_f N^2$ for all sufficiently large $N$.
For any $t\in I_N$, 
the support and normalization of $g_N$ give
\[
 \|\cos(t\omega)g_N\|_{L^2(A_N)}
 \ge |\cos t|\|g_N\|_2-\frac{1}{4}
 \ge \frac{1}{4}.
\]
Since $|A_N|\sim N^3$, 
H\"older's inequality yields
\[
 \|\cos(t\omega)g_N\|_{p+1}^{p+1}
 \ge |A_N|^{-(p-1)/2}
       \|\cos(t\omega)g_N\|_{L^2(A_N)}^{p+1}
 \gtrsim N^{-3(p-1)/2}=N^{-a}.
\]
Integrating over $I_N$ and using \eqref{eq:dilated-free-upper},
we obtain
\[
 N^{(p-1)h}=N^{2-a}
 \lesssim_f\int_\R\|\cos(t\omega)g_N\|_{p+1}^{p+1}\,dt
 \lesssim_{\sigma,C,f} N^{(p-1)\sigma}.
\]
Letting $N\to\infty$, we conclude that $h\le\sigma$,
which contradicts $\sigma<h$.
This completes the proof.
\end{proof}

\section*{Acknowledgments}
The author used ChatGPT (OpenAI),
in particular GPT-6.2 Astra and GPT-6.3 Astra,
throughout the preparation of this paper.
In addition to assistance with English editing,
manuscript organization and literature review,
ChatGPT contributed to the development
and refinement of the mathematical arguments.
These contributions include, in particular,
the construction of solutions in Lemma \ref{lem:construct:cauchy}
and the underlying flux estimate
in Proposition \ref{prop:graph-flux}.
The author has carefully checked all the proofs
and takes full responsibility for the content of this paper.

\bib
\end{document}